\documentclass[12pt,reqno]{amsart}
\usepackage{amsmath,amsfonts,amssymb,amsthm,mathrsfs}
\usepackage{bm}
\usepackage{hyperref}
\usepackage{color}
\usepackage{enumerate}
\usepackage{esint}
\usepackage{graphicx}
\usepackage{graphics}
\usepackage{geometry}
\usepackage[all]{xy}
\usepackage{tikz}
\usepackage{tikz-cd}
\newtheorem{theorem}{Theorem}[section]
\newtheorem{lemma}[theorem]{Lemma}
\newtheorem{corollary}[theorem]{Corollary}

\newtheorem{proposition}[theorem]{Proposition}

\newtheorem{remark}[theorem]{Remark}
\theoremstyle{definition}
\newtheorem{definition}[theorem]{Definition}

\numberwithin{equation}{section}

\DeclareMathOperator{\Int}{Int}
\DeclareSymbolFont{AMSb}{U}{msb}{m}{n}
\DeclareMathSymbol{\R}{\mathalpha}{AMSb}{"52}
\DeclareMathSymbol{\Z}{\mathalpha}{AMSb}{"5A}
\DeclareMathSymbol{\D}{\mathalpha}{AMSb}{"44}
\DeclareMathSymbol{\s}{\mathalpha}{AMSb}{"53}
\DeclareMathOperator{\CAT}{CAT}
\newcommand{\fm}{\mathfrak{m}}

\newcommand{\p}{\partial}

\newcommand{\eps}{\epsilon}

\renewcommand{\phi}{\varphi}

\newcommand{\bO}{\overline{\Omega}}
\newcommand{\dT}{\mathbb{T}}

\def\co{\colon\thinspace}
\def\SS{\mathbb S}

\DeclareMathOperator{\ess}{ess}

\DeclareMathOperator{\supp}{supp}
\DeclareMathOperator{\Ric}{Ric}

\DeclareMathOperator{\Hess}{Hess}

\DeclareMathOperator{\Id}{Id}
\DeclareMathOperator{\vol}{vol}

\newcommand{\cA}{\mathcal{A}}
\newcommand{\cB}{\mathcal{B}}

\newcommand{\cF}{\mathcal{F}}

\newcommand{\cH}{\mathcal{H}}

\newcommand{\cT}{\mathcal{T}}

\newcommand{\dR}{\mathbb{R}}
\newcommand{\dZ}{\mathbb{Z}}

\newcommand{\Neg}{\mathfrak{N}}

\renewcommand{\tilde}{\widetilde}

\DeclareMathOperator{\diam}{diam}

\DeclareMathOperator{\isom}{Isom}

\newcommand{\sC}{\mathscr{C}}

\DeclareMathOperator{\inj}{Injrad}
\DeclareMathOperator{\cat}{CAT_{\it{k}}Rad}
\DeclareMathOperator{\catz}{CAT_{0}Rad}

\DeclareMathOperator{\Injrad}{Injrad}

\DeclareMathOperator{\Min}{Min}
\DeclareMathOperator{\MinVol}{MinVol}
\DeclareMathOperator{\rank}{rank}
\DeclareMathOperator{\RCD}{RCD}
\DeclareMathOperator{\CBA}{CBA}
\DeclareMathOperator{\Stab}{Stab}
\DeclareMathOperator{\Isom}{Isom}
\DeclareMathOperator{\Vol}{Vol}
\DeclareMathOperator{\thick}{thick}

\begin{document}

	\title{Nonpositive curvature, global invariants, and geometric boundedness}

	\author{Xin Qian} 
	\address{Department of Mathematics and Statistics, University of Jyv\"askyl\"a, Jyv\"askyl\"a 40100, Finland}
	\email{xin.x.qian@jyu.fi}

	\author{Ruobing Zhang}
	\address{Department of Mathematics, University of California, San Diego, California, 92093}
	\email{ruz071@ucsd.edu}

	\thanks{The first named author is partially supported by the Research Council of Finland Grant 362898. The second named author is partially supported by NSF Grants  DMS-2304818.}

	\begin{abstract}
		This paper systematically studies the structure of complete spaces with nonpositive curvature in both smooth and non-smooth settings. When the local volume is sufficiently collapsed, these spaces exhibit very rich and intriguing geometric structures.
		Most of our structural results apply in the non-compact setting, where the collapsing geometry is little explored in the literature.

		The first main theorem is a Heintze-Margulis type result for complete nonpositively curved spaces. The main assertion is that sufficient collapse everywhere necessarily provides a flat cylinder or torus in the space. Technically, this is a corollary of the existence of abelian structure that we establish for collapsing spaces. 
		
		As applications in global geometry and topology, we obtain vanishing of minimal volume and $L^2$-Betti numbers for complete nonpositively curved   spaces that are sufficiently collapsed everywhere. Due to applicability in the non-compact setting, these vanishing results are also new for smooth spaces.

		Finally, for sequences with almost nonpositive curvature and uniformly bounded diameter, we establish affine fibrations over orbifold limits. In the nonpositively curved case, the fibers are diffeomorphic to closed flat manifolds, and we prove finiteness results for the limit orbifolds and affine fibrations.


	\end{abstract}

	\maketitle

	\tableofcontents

	\maketitle
	\tableofcontents
	\section{Introduction}\label{sec:intro}

	\subsection{Background}
	
	In this paper, we systematically study structure of complete metric measure spaces with nonpositive curvature in both smooth and non-smooth settings. 
	The main theme of this paper is to 	
	explore the geometric structures and global geometric or topological invariants on such spaces when collapsing occurs.

	In the context of compact manifolds with non-positive sectional curvature, volume collapse is incompatible with strict negativity of sectional curvature. More precisely, the classical Heintze-Margulis Theorem states that every closed Riemannian $n$-manifold $(M^n ,g)$ with $-1 \leq \sec_g  < 0$ contains at least one point where the injecitivity radius has a uniform lower bound, and thus volume collapse never occurs in this situation; see \cite{BGS,gromov1978manifolds,Heintze} for details.
	This estimate serves as the foundation of {\it Thick-Thin Decomposition} of negatively curved manifolds, which plays a crucial role in geometry and topology. On the other hand, collapse of an nonpositively manifold yields a  very special geometric structure, which also has very strong rigidity. 	
	For example, every sufficiently collapsed closed orientable three-manifold with $-1\leq\sec_g\leq0$ is a graph manifold such that each building block isometrically splits off a Euclidean line or plane at the level of universal cover. Collapsing in high dimensions provides the so-called abelian structure and and Cr structure; see \cite{Bu2, Bu3, Bu4, Bu5, cao2001splittings, cao2004local}. These structures can be regarded as generalizations of graph manifolds in three dimensions; see \cite{BGS, gromov1978manifolds, Schroeder-rigidity}.	
	In this paper, we will explore these geometric structures on complete spaces, especially when the compactness of the underlying space is absent.  
	A particularly intriguing topic in this direction is to explore the connections between the local collapsing geometry and the global structure of the underlying space. We will put an emphasis on the applications in the studying global geometric invariants and structures.

	\subsection{Geometric boundedness for non-positively curved spaces}

	Our main results in this paper hold for complete (possibly non-smooth) nonpositively curved
	metric measure spaces in the synthetic sense. We fix the following notion.  
	Geometric structures and regularity of such spaces have been extensively studied in \cite{kapovitch2019weakly, kapovitch2020cd, kapovitch2022structure, HZ1}.

	\begin{definition}
		[Non-positively curved RCD space] An $\RCD(K,N)$ space $(X, d, \fm)$ is said to be {\it non-positively curved} if the metric space $(X, d)$ is $\CBA(0)$.
	\end{definition}

	By the work of Kapovitch--Kell--Ketterer
	\cite{kapovitch2022structure}, every $\RCD(K,N)$ space
	$(X,d,\fm)$ satisfying $\CBA(k)$ is a topological manifold
	possibly with boundary $\partial X$. When $\partial X=\emptyset$,
	$X$ admits a smooth structure and the Riemannian metric inducing
	$d$ is locally Lipschitz in distance charts
	\cite[Theorem~1.2]{HZ1}.
	
	The first main result of this paper is a Heintze--Margulis type injectivity
	radius estimate for complete nonpositively curved $\RCD(K,N)$
	spaces. Recall that the injectivity radius at a point $p\in X$,
	denoted by $\inj(p)$, is defined as the supremum of all $R>0$
	such that every geodesic from $p$ to a point $x\in B_R(p)$
	extends beyond $x$ as a minimizing geodesic.
	
	The Heintze--Margulis type estimate we exhibit below has a main novel feature in addition to its broad applicability in the non-smooth setting. We manage to get rid of the negativity
	of the curvature in the assumption, which is entirely new even in the smooth setting. The
	new phenomenon here is that the non-collapse comes from the absence of the isometric immersion of a flat cylinder.

	\begin{theorem}\label{t:Heintze-Margulis}
		Given $K\in\dR$ and $N\in[2,\infty)$, there exists a constant
		$i_0=i_0(K,N)>0$ such that the following holds.
		Let $(X,d,\fm)$ be a complete $\RCD(K,N)$ space of essential dimension
		$n\geq 2$, whose metric structure is $\CBA(0)$ without boundary.
		Then we have the following dichotomy:
		\begin{enumerate}
			\item There exists $p\in X$ such that $\inj(p)\geq i_0$.
			\item Precisely one of the following holds in the collapsing case:
			\begin{itemize}
				\item $\pi_1(X)$ contains a subgroup isomorphic to $\dZ^2$.
				\item A finite normal cover of $X$ is is isometric to $S^1\times W$ for a complete $\CAT(0)$ space $W$, and $X$ is diffeomorphic to a vector bundle over a circle.  			\end{itemize}
		\end{enumerate}
	\end{theorem}

	\begin{remark}
		Theorem \ref{t:Heintze-Margulis} 		does not assume the compactness of the space. Prior to our work, this type of injectivity radius estimate was unknown even in the smooth setting. On the other hand, in the smooth and compact setting, if $(M^n, g)$  satisfies $- 1 \leq \sec_g \leq 0$, due to \cite{cao2001splittings}, metric collapse 
		implies that $\pi_1(M^n)$ contains a subgroup isomorphic to $\dZ^2$.
	\end{remark}

	We also obtain the following Heintze-Margulis type injectivity radius estimate in various special  settings. 
	Recall that, given a $\CBA(0)$ space $X$, its universal cover $\widetilde{X}$ is a $\CAT(0)$ space, and its {\it flat rank} is defined as 
	\begin{align*}
		\rank_{\#}(\widetilde{X}) \equiv \sup\{ m\in \mathbb{N}_0: \dR^m \ \text{is isometrically embedded in} \ \widetilde{X}\}.
	\end{align*}

	\begin{theorem}[Generalized Heintze-Margulis type injectivity radius estimate]\label{thm:generalized-heintze-margulis}
		Given $K\in\dR$ and $N\in[2,\infty)$, there exist positive constants
		$i_0=i_0(K,N)>0$ and $v_0 = v_0 (K, N) > 0$ such that the following holds.
		Let $(X,d,\fm)$ be a complete $\RCD(K,N)$ space of essential dimension
		$n\geq 2$, whose metric structure is $\CBA(0)$ without boundary. There exists $p\in X$ such that
		$\inj(p)\geq i_0$ and $\mathcal{H}^n (B_1(p)) \geq v_0$ if any one of the following additional properties holds:
		\begin{enumerate}
			\item The universal cover $\widetilde{X}$ satisfies $\rank_{\#}(\widetilde{X}) = 1$.

			\item $X$ does not contain an isometrically immersed flat cylinder.
			
			\item $X$ is a smooth nonpositively curved  $\RCD(K,N)$ space with $\Ric_g < 0$ at one point. \label{main smoothing}

		\end{enumerate}

	\end{theorem}

	\begin{remark} The above Theorem does not assume compactness of $X$ either.  
		The compact version of item (3) is essentially due to Cao-Cheeger-Rong \cite{cao2001splittings,cao2004local} in the context of bounded curvature. We
		prove this using a different approach: the main technical ingredient is covering result provided by Theorem~\ref{thm:periodic-minset-cover}.
	\end{remark}

	For $K\in\dR$, $N\geq 2$, and $D>0$, let $\Neg(K,N,D)$ denote the class of compact non-positively curved $\RCD(K,N)$ spaces $(X,d,\fm)$ without boundary satisfying $\dim X\geq 2$, $\diam(X)\leq D$, and $\rank_{\#}(\widetilde{X})=1$ for the universal cover $\widetilde{X}$.
	By \cite[Theorem~1.2]{HZ1}, every space in $\Neg(K,N,D)$ is a differentiable manifold equipped with a locally Lipschitz Riemannian metric.
	Combining the volume lower bound in Theorem~\ref{thm:generalized-heintze-margulis}(1) with Remark~\ref{rem:compact-visibility} and Corollary~\ref{cor:compactness} yields compactness in the $C^\alpha$-Cheeger--Gromov topology.
	
	\begin{corollary}\label{t:weak-finiteness}
		For any $K\in\dR$, $N\geq 2$, and $D>0$, the class $\Neg(K,N,D)$ is $C^{\alpha}$-compact for every $\alpha\in(0,1)$. In particular, there are finitely many diffeomorphism types for the manifolds in $\Neg(K, N, D)$.
	\end{corollary}

	Finally, 
	we obtain the following quantitative estimates on the diameter for compact nonpositively curved $\RCD(K,N)$ spaces whose universal covers have flat rank one. This result is also new in the smooth setting.

	\begin{theorem}[Quantitative diameter estimate]\label{main thm:diameter and inj bounds}
		For any $K\in\R$, $N\in[4,\infty)$, and an integer $n$ with $4\leq n\leq N$, there exists a constant $C=C(K,N)>0$
		such that the following holds. Let $X$ be a compact $\RCD(K,N)$ space of essential dimension $n$,
		whose metric structure is $\CBA(0)$ without boundary. If $\rank_{\#}(\widetilde{X})=1$, then
		\begin{align}
			\diam(X)\leq
			\begin{cases}
				C\cdot \bigl(\cH^n(X)\bigr)^2, & n=4,5,\\
				C\cdot \cH^n(X), & n\geq 6.
			\end{cases}
		\end{align}
	\end{theorem}

	\begin{remark}
		For a closed Riemannian $n$-manifold $(M,g)$ with $-1\leq\sec_g<0$,
		Gromov~\cite[Section~1.2]{gromov1978manifolds} proved that
		$\diam(M)\leq C(n)\vol_g(M)^3$ for $4\leq n\leq7$ and
		$\diam(M)\leq C(n)\vol_g(M)$ for $n\geq8$. For $n=2,3$, the diameter can be arbitrarily large even when the volume is uniformly bounded
		(see~\cite[Section~5.7]{gromov1978manifolds} for $n=3$).
	\end{remark}

	\subsection{Collapsing geometry and nonpositive curvature}

	In this subsection, we will exhibit the structure of collapsing $\RCD(K,N)$ spaces with (almost) nonpositive curvature.

	The first main structural result on collapse states the existence of  	
	{\it abelian structure} on a {\it complete} nonpositively curved $\RCD(K, N)$ space which is collapsed everywhere.  
	This result is entirely new even in the smooth setting. When $X$ is compact and satisfies $-1 \leq \sec_g \leq 0$, the abelian structure is established in 	\cite[Theorem~0.3]{cao2001splittings}. We refer the readers to Definition~\ref{def:abelian-structure} for detailed formulation.

	\begin{theorem}[Abelian structures]\label{thm:rcd-abelian-local-splitting}
		Given $K\in\R$ and $N\in(1,\infty)$, there exists
		$i_0=i_0(K,N)>0$ such that the following holds.
		Let $(X,d,\fm)$ be a complete $\RCD(K,N)$ space of essential
		dimension $n\geq2$, whose metric structure is $\CBA(0)$ without boundary.
		Assume that $\inj(p)<i_0$ for every $p\in X$.
		Then $X$ admits an abelian structure.
	\end{theorem}
	
	When $X$ is smooth, the above existence of an abelian structure has a series of applications in studying global geometric and topological invariants. The next two theorems provide the vanishing of minimal volume and $L^2$-Betti numbers, respectively. 	
	
	\begin{theorem}
		[Vanishing minimal volume]	 \label{t:vanishing-minimal-volume}
		If $(M^n , g)$ is a complete nonpositively curved
		Riemannian manifold that admits an abelian structure, then
		$\MinVol(M^n)=0$. \end{theorem}

	\begin{theorem}
		[Vanishing $L^2$-cohomology] \label{t:vanishing-L2-cohomology} If $(M^n , g)$ is a complete nonpositively curved
		Riemannian manifold that admits an abelian structure, then $b_k^{(2)} (\pi_1(M)) = 0$ for all $k \geq 0$. In particular, if $M^n$ has finite topological type, then $\chi(M^n) = 0$.
	\end{theorem}

	Theorem \ref{t:vanishing-L2-cohomology} also holds in the non-smooth setting; see Theorem \ref{thm:abelian-l2-betti}. 
	Below we give a brief remark on the above vanishing results.

	\begin{remark}
		Thanks to the existence result provided by Theorem \ref{thm:rcd-abelian-local-splitting}, one can obtain vanishing minimal volume and vanishing $L^2$-Betti numbers for the smooth nonpositively curved $\RCD(K,N)$ spaces that are collapsed everywhere. \end{remark}

	The next result is concerned with the orbifold structure of collapsed limits and refined flat structure of the collapsing fibration.  We use the notion of an orbifold fibration in the sense of Fukaya and Yamaguchi~\cite{fukaya1991almost}, as recalled in
	Definition~\ref{def:smooth-orbifold-fibration}.

	\begin{theorem}[Fibration Theorem]\label{fibration} Given $K \in \dR$, $N > 1$ and $D  > 0$, let $(X_j, d_j, \fm_j)$ be a sequence of compact $\RCD(K, N)$ spaces such that $(X_j, d_j)$ is $\CBA(\eps_j)$ for some $\eps_j \to 0$ and satisfies $\partial X_j=\emptyset$ and $\diam(X_j) \leq D$. If 
		$(X_j, d_j, \fm_j)\xrightarrow{mGH}(X_{\infty}, d_{\infty}, \fm_{\infty})$, then $(X_{\infty}, d_{\infty})$ is a $C^{0,1}$-Riemannian orbifold. Moreover, for any sufficiently large $j$, the following hold: 
		\begin{enumerate}
			\item There exists an affine orbifold fibration $f_j:X_j \to X_{\infty}$ with infranilmanifold fibers, and $f_j$ is also a $\tau_j$-GH approximation, where $\tau_j\to0$.
			\item If one additionally assumes that $(X_j, d_j)$ is $\CBA(0)$, then each fiber of $f_j$ is diffeomorphic to a closed flat manifold $\R^k/\Pi$, where  $k  = \dim(X_j) - \dim(X_{\infty})$ and $\Pi$ is a Bieberbach group in $\Isom(\dR^k)$.

		\end{enumerate}
	\end{theorem}

	The general formulation 
	of collapsing \emph{singular} fibration in the context of metric measure spaces with mixed synthetic curvature bounds has been established in \cite{HZ1}.

	We denote by $\Neg^0 (K,N,D)$ the collection of all compact, non-positively curved $\RCD(K,N)$ spaces $(X,d,\fm)$ without boundary such that $\diam(X)\leq D$.

	By definition, the collection of rank-one spaces $\Neg (K,N,D)$ is a subclass of $\Neg^0 (K,N,D)$. 
	Corollary~\ref{t:weak-finiteness} already establishes $C^{\alpha}$ compactness, in particular uniformly non-collapse, for rank-one spaces in the class $\Neg (K,N,D)$. As a contrast, the spaces in the larger class 
	$\Neg^0 (K,N,D)$ allow volume collapse,
	Nevertheless, we will apply the refined structure regarding the collapsing fibration to establish 
	the following diffeomorphism finiteness result for $\Neg^0 (K,N,D)$.

	\begin{theorem}\label{t:diffeomorphism-finiteness-CBA(0)}
		Given $K\in\dR$, $N>1$ and $D>0$, there exists $Q=Q(K,N,D)>0$ such that there are at most $Q$ diffeomorphism
		types for the spaces in $\Neg^0 (K,N,D)$. Moreover, there are at most $Q$ orbifold diffeomorphism types
		for the limit orbifolds arising from sequences in $\Neg^0 (K,N,D)$.
	\end{theorem}
	
	\begin{remark}
		In fact, we obtain a stronger finiteness result than the one stated in Theorem~\ref{t:diffeomorphism-finiteness-CBA(0)}. Roughly,
		we prove in Theorem~\ref{thm:uniform-affine-finiteness} that there are only finitely many affine isomorphism types of the orbifold
		fibrations arising from such collapsing sequences.  
		In the smooth setting, diffeomorphism finiteness for closed
		$n$-manifolds with $-1 \leq \sec \leq 0$ and uniformly bounded
		diameter follows from the metric normalization 
		\cite[Theorem 1.1]{Buyalo} together with Cheeger's diffeomorphism
		finiteness theorem. 
	\end{remark}

	\subsection{Organization of the paper}

	The paper is organized as follows.\ In Section~\ref{sec:preliminaries}, we review basic notions and structural results for metric measure spaces with lower Ricci curvature bounds and upper curvature bounds.\ In Section~\ref{sec:proof1.1}, we construct minimum-set covers and abelian local splittings for packed $\CAT(0)$ spaces with Euclidean topology, then establish the stronger conclusions available under non-branching. These results give the injectivity radius estimates and structural theorems stated above.\ Section~\ref{sec:minimal-volume} applies minimum-set covers to prove vanishing of complete minimal volume and of the $L^2$-Betti numbers of the fundamental group.\ Section~\ref{s:diameter estimate} establishes a quantitative Gromov volume--diameter estimate for non-positively curved RCD spaces whose universal covers have flat rank one.

	Section~\ref{sec:fibration thm} establishes the orbifold structure of collapsed limits and proves the Fibration Theorem, including the flat-fiber conclusion in the nonpositively curved case. Subsection~\ref{sec:diffeomorphism-finiteness} proves affine fibration finiteness over a fixed base and deduces Theorem~\ref{thm:manifold-finiteness}. Subsection~\ref{subsec:limit-orbifold-finiteness} proves diffeomorphism finiteness of the limit orbifolds and uniform affine fibration finiteness over them.

	Appendix~\ref{sec:pseudo cover} develops the generalized exponential map
	and pseudo-covers of $RCD+CBA$ spaces. Appendix~\ref{sec:cheeger lemma}
	proves the generalized Cheeger lemma (Theorem~\ref{main cheeeger's lemma})
	and derives $C^{\alpha}$-compactness and diffeomorphism finiteness
	under a volume lower bound.

	\subsection{Acknowledgments}

	The authors thank Professor Xiaochun Rong for many stimulating discussions in collapsing geometry. The second named author is also grateful to Professor Shouhei Honda for the collaboration and discussions on the regularity of collapsing RCD spaces. 
	
	\medskip	
	
	\noindent {\bf The use of AI.}	The authors started this program in the spring of 2024 when the first named author was visiting Princeton University. Their motivation at the initial stage is to understand the collapsing structure of {\it non-smooth} spaces with mixed curvature bounds, especially the collapsing spaces with nonpositive curvature.  
	By that time, they proved a Heintze-Margulis type injectivity radius estimate for non-smooth RCD spaces with nonpositive curvature, and they also obtained a series of structural results for collapsing spaces with mixed curvature bounds, such as the construction of collapsing fibration (Theorem \ref{fibration}) and the strong diffeomorphism finiteness result for non-positively curved spaces (Theorem \ref{t:diffeomorphism-finiteness-CBA(0)}).

	Later on, along with the developments in a separate project of the second named author \cite{HZ1}, they also obtained a series of compactness and diffeomorphism finiteness results such as Corollary \ref{t:weak-finiteness}.  
	
	Starting the autumn of 2026, the authors started to use AI tools to sharpen the results they previously obtained, meanwhile they also discovered a series of new phenomena. AI tools 
	particularly helped them complete concrete calculations, such as in the construction of collapsing metrics in the proof of Theorem \ref{t:vanishing-minimal-volume}. In addition, AI tools discovered simplifications and sharpened the results, such as the topological arguments in the proof of Theorem \ref{thm:short-element-dichotomy} and the quantitative diameter bounds in Theorem \ref{main thm:diameter and inj bounds}.

	\section{Preliminaries}\label{sec:preliminaries}
	Unless stated otherwise, the ambient metric spaces $(X,d)$ are assumed to be complete, separable, and proper. The metric measure spaces considered in this paper are triples $(X,d,\fm)$, where $(X,d)$ is geodesic and $\fm$ is a locally finite Borel measure with $\supp \fm = X$.

	We now clarify the meaning of a geodesic metric space. Throughout this paper, a \emph{geodesic} always refers to a constant-speed \emph{minimizing} geodesic. We say that $(X,d)$ is a geodesic metric space if, for any pair of points $x,y\in X$, there exists a geodesic joining $x$ and $y$.

	\subsection{Structure of RCD(K,N) spaces}\label{s:essential}
	We assume that the reader is familiar with the basic theory of
	$\RCD(K,N)$ spaces and refer to
	\cite{lott2009ricci,sturm2006geometry,sturm2006geometry2,ambrosio2014calculus,ambrosio2014metric,erbar2015equivalence,ambrosio2019nonlinear}
	for foundational work and to \cite{ambrosio2019calculus,sturm2023metric} for surveys. Recall that for a weighted Riemannian manifold $(M^n,g,e^{-f}\vol_g)$ with smooth $f$ and $N\in(n,\infty)$, the Bakry--\'Emery Ricci tensor is given by
	\[
	\Ric_{f,N}:=\Ric_g+\Hess f-\frac{df\otimes df}{N-n},
	\]
	while for $N=n$ we require $f$ to be constant and set $\Ric_{f,n}:=\Ric_g$. When $(M^n,g,e^{-f}\vol_g)$ is complete and satisfies $\Ric_{f,N}\geq K$, it is an $\RCD(K,N)$ space; we call such spaces \emph{smooth $\RCD(K,N)$ spaces}.
	
	Below we collect the geometric and topological properties needed in the sequel, starting with non-branching. A geodesic space $X$ is called \emph{non-branching} if any two geodesics $\gamma^1,\gamma^2\colon[0,1]\to X$ that agree on $[0,t_0]$ for some $t_0\in(0,1)$ agree on all of $[0,1]$.
	\begin{theorem}[\cite{deng2020h}]\label{thm:rcd-nonbranching}
		Let $(X,d,\fm)$ be an $\RCD(K,N)$ space with
		$K\in\mathbb R$ and $N\in(1,\infty)$. Then $X$ is non-branching.
	\end{theorem}

	We also recall the stability of the $\RCD(K,N)$ condition under
	pointed measured Gromov--Hausdorff (pmGH) convergence.
	\begin{theorem}[Stability, \cite{gigli2015convergence}]\label{thm:rcd-pmgh-stability}
		Let $K\in\mathbb R$ and $N\in(1,\infty)$, and let
		$(X_i,d_i,\fm_i,p_i)$ be a sequence of pointed $\RCD(K,N)$ spaces.
		If
		\[
		(X_i,d_i,\fm_i,p_i)\xrightarrow{pmGH}(X,d,\fm,p)
		\]
		for a pointed metric measure space $(X,d,\fm,p)$, then
		$(X,d,\fm)$ is an $\RCD(K,N)$ space.
	\end{theorem}

	We now turn to tangent cones and essential dimension.
	\begin{definition}[tangent cone]
		We say that a pointed metric measure space $(Y,d_{Y},\fm_{Y},y)$ is a tangent cone of $(X,d,\fm)$ at $x$ if there exists a sequence $r_{i}\to0^{+}$ such that 
		\[(X,r_{i}^{-1}d,\fm(B_{r_{i}}(x))^{-1}\fm,x)\xrightarrow{pmGH}(Y,d_{Y},\fm_{Y},y).\]
		The collection of all tangent cones of $(X,d,\fm)$ at $x$ is denoted by $\text{Tan}_{x}(X,d,\fm)$.
	\end{definition}
	
	We are now in the position to introduce the notions of $k$-regular set and essential dimension as follows.
	\begin{definition}[$k$-regular set]
		For any integer $k\in[1,N]$, we denote by $\mathcal{R}_{k}$ the set of all points $x\in X$ such that $\text{Tan}_{x}(X,d,\fm)=\left\lbrace(\mathbb{R}^{k},d_{eucl},(\omega_{k})^{-1}\mathcal{H}^{k},0^{k})\right\rbrace$, where $\omega_{k}$ is the volume of the unit ball in $\mathbb{R}^{k}$.\ We call $\mathcal{R}_{k}$ the $k$-regular set of $X$.\ We also denote $\mathcal{R}:=\cup_{k}\mathcal{R}_{k}$.
	\end{definition}
	\indent The following result is proved by Bru\`e-Semola in \cite{brue2020constancy}.
	\begin{theorem}\label{essdim}
		Let $(X,d,\fm)$ be a non-singleton $\RCD(K,N)$ space with $K\in\mathbb{R}$ and $N\in(1,\infty)$.\ Then there exists a unique integer $k\in[1,N]$, called the essential dimension of $(X,d,\fm)$, denoted by $\dim_{\ess}(X)$, such that $\fm(X\setminus\mathcal{R}_{k})=0$.
	\end{theorem}

	We next recall some topological properties of $\RCD$ spaces.
	\begin{theorem}[\cite{wang2023rcd}]\label{t:cover}
		Let $(X,d,\fm)$ be an $\RCD(K,N)$ space with $K\in\mathbb{R}$ and $N\in(1,\infty)$.\ Then $X$ is semi-locally simply connected.\ In particular, the universal cover $\tilde{X}$ is simply connected and the fundamental group $\pi_{1}(X)$ is isomorphic to the group of deck transformations.
	\end{theorem}
	\begin{remark}\label{cover of rcd}
		Mondino--Wei \cite{mondino2019universal} endowed the universal cover
		$(\tilde{X},\tilde{d},\tilde{\fm})$ with the lifted metric measure structure.
		By the local-to-global property, it is again an $\RCD(K,N)$ space.
	\end{remark}
	We also recall the Lie group structure of isometry groups, established
	independently by Guijarro--Santos-Rodr\'iguez
	\cite[Theorem~A]{guijarro2019isometry} and Sosa \cite[Corollary~1.2]{sosa2018isometry}.
	\begin{theorem}\label{thm:rcd-isometry-lie}
		Let $(X,d,\fm)$ be an $\RCD(K,N)$ space with
		$K\in\mathbb R$ and $N\in[1,\infty)$. Then the group
		$\isom(X)$ of all isometries of $(X,d)$, endowed with the
		compact-open topology, is a Lie group.
	\end{theorem}

	A key ingredient in our proof of Theorem \ref{t:Heintze-Margulis}, as in the proof of the original Margulis-Heintze Theorem, is the Margulis Lemma.\ The original Margulis Lemma was proved by Margulis (cf.\ \cite{gromov1978manifolds}) and also independently discovered by Heintze \cite{Heintze} on manifolds with $-1\leq\sec\leq0$.\ Since then, various generalizations of the Margulis Lemma have been extensively studied (see \cite{fukaya1992fundamental,kapovitch2010nilpotency,kapovitch2011structure,xu2022margulis} for example) and it turns out to be a very important tool in the study of discrete groups acting on metric spaces.\ More recently, it has been extended to the $\RCD(K,N)$ setting in \cite{deng2023margulis}.

	In Section~\ref{sec:proof1.1}, we use the packing version of the Margulis
	lemma of Breuillard--Green--Tao \cite{breuillard2012structure}, stated in
	Theorem~\ref{t:P-GML}. The $\RCD$ Margulis lemma
	(Theorem~\ref{margulislem}) below will be used in later sections.

	Recall that a group is called \emph{virtually nilpotent} if it contains a nilpotent subgroup of finite index. For a nilpotent group $G$, we say that an ordered generating set $\{\gamma_1, \dots, \gamma_n\} \subset G$ is a \emph{nilpotent basis of length $n$} if for all $i,j \in \{1, \dots, n\}$, one has
	$[\gamma_i, \gamma_j] \in \langle \gamma_1, \dots, \gamma_{i-1} \rangle$.

	\begin{theorem}[Generalized Margulis Lemma, \cite{deng2023margulis}]\label{margulislem}
		For $K \in \mathbb{R}$ and $N \in (1,\infty)$, there exist constants $\mu(K,N)>0$ and $C(K,N)>0$ such that the following holds. If $(X,d,\fm,p)$ is a pointed $\RCD(K,N)$ space with $\dim_{\ess}(X)=n$, then the group
		\[
		\Gamma_{\mu}(p) := \mathrm{Image}\big[ \pi_1(B_\mu(p),p) \to \pi_1(X,p) \big]
		\]
		contains a nilpotent subgroup $G$ of index at most $C$. Moreover, $G$ admits a nilpotent basis of length at most $n$.
	\end{theorem}

	\subsection{Upper curvature bounds for metric spaces}\label{CAT and CBA}
	We assume that the reader is familiar with the notions of metric spaces with upper curvature bounds. More precisely, the notions we need are $\CAT(k)$ and locally $\CAT(k)$ (i.e.\ $\CBA(k)$) spaces. A $\CBA(k)$ space is often called an Alexandrov space with curvature $\le k$, and we will say that it is negatively curved if $k<0$. We refer to \cite{burago2001course,bridson2013metric,alexander2019alexandrov} for the basics of the theory.

	We first recall that a space $X$ is called geodesically complete (or locally geodesically complete) if every \emph{local} geodesic can be extended to a \emph{local} geodesic defined on $\mathbb{R}$ (or beyond its endpoints). A \emph{local} geodesic is a curve $\sigma\colon I\to X$, defined on an interval $I$, such that for any $t\in I$, the restriction of $\sigma$ to a small neighborhood of $t$ is a geodesic.

	We denote by $\pi_k$ the diameter of the simply connected space form $M_k^2$ with constant curvature $k$. More precisely,
	\[
	\pi_k=
	\begin{cases}
		\pi/\sqrt{k}, & k>0,\\
		\infty, & k\le 0.
	\end{cases}
	\]
	Note that in a $\CAT(k)$ space, local geodesics of length $<\pi_k$ are geodesics. In particular, every local geodesic in a $\CAT(0)$ space is a geodesic.

	We distinguish the cut injectivity radius from the uniqueness injectivity radius and the $\CAT(k)$-radius
	\cite{nagano2002sphere,nagano2002volume}.

	\begin{definition}\label{def:injectivity-radii}
		Let $x$ be a point in a geodesic space $X$. We use the conventions
		$\inf\emptyset=\infty$ and $\sup\emptyset=0$ for the radii below.
		\begin{enumerate}[(i)]
			\item \emph{Cut injectivity radius.}
			The \emph{cut locus} $\operatorname{Cut}(x)$ consists of all points
			$y\in X\setminus\{x\}$ such that $d(x,y)+d(y,z)>d(x,z)$ for every
			$z\in X\setminus\{y\}$. We define
			\[
			\inj(x):=d(x,\operatorname{Cut}(x)).
			\]
			Thus $y\notin\operatorname{Cut}(x)$ if and only if one,
			and hence every, geodesic from $x$ to $y$ admits a
			minimizing extension beyond $y$.

			\item \emph{Uniqueness injectivity radius.}
			We set
			\[
			\inj_{\mathrm{uni}}(x):=\sup\{R>0:
			\text{each }y\in B_R(x)\text{ is joined to }x
			\text{ by a unique geodesic}\}.
			\]

			\item \emph{$\CAT(k)$-radius.} If $X$ is $\CBA(k)$, we define
			\[
			\cat(x):=\sup\{0<R\leq\pi_k/2:
			\bar B_R(x)\text{ is }\CAT(k)\},
			\]
			where $\bar B_R(x)$ is endowed with its intrinsic length metric.
			When $k=0$, we also write $\catz(x)$.
		\end{enumerate}
		For each radius $\rho$ above and any subset $A\subset X$, we write $\rho(A):=\inf_{x\in A}\rho(x)$.
	\end{definition}

	On a non-branching space, we have the following comparison for two injectivity radii.

	\begin{lemma}\label{lem:nonbranching-injectivity-radii}
		Let $X$ be a non-branching geodesic space. Then for every $x\in X$,
		\[
		\inj(x)\leq\inj_{\mathrm{uni}}(x).
		\]
	\end{lemma}
	\begin{proof}
		Fix $x\in X$. Suppose $\gamma_i\colon[0,\ell]\to X$ ($i=1,2$) are two
		distinct geodesics from $x$ to $y\notin\operatorname{Cut}(x)$, where
		$\ell=d(x,y)$. Then $\gamma_1$ extends to a geodesic
		$\bar\gamma_1\colon[0,\ell+\epsilon]\to X$ for some $\epsilon>0$.
		Concatenating $\gamma_2$ with $\bar\gamma_1|_{[\ell,\ell+\epsilon]}$ then produces a second geodesic from $x$ to $\bar\gamma_1(\ell+\epsilon)$ that branches from $\bar\gamma_1$ at $y$, a contradiction.
		Hence $\inj(x)\leq\inj_{\mathrm{uni}}(x)$.
	\end{proof}

	For spaces with an upper curvature bound, we also use the following
	radial criterion of Alexander and Bishop \cite[Theorem~4.3]{MR1384880}.

	\begin{lemma}[Alexander--Bishop]\label{radial lemma}
		Let $X$ be a $\CBA(k)$ space, $p\in X$, and
		$0<r\leq\pi_k/2$.
		Suppose that each point of $B_r(p)$ is joined to $p$ by a unique
		geodesic, depending continuously on its endpoint.
		Then $B_r(p)$, equipped with its intrinsic length metric,
		is $\CAT(k)$.
	\end{lemma}

	\begin{lemma}
		\label{lem:comparison-three-radii}
		Let $X$ be a proper, geodesically complete
		$\CBA(k)$ space. For $x\in X$, let $\ell(x)$ be the infimum
		of the lengths of nontrivial local geodesic loops at $x$. Then the following hold:
		\begin{enumerate}
			\item
			$\cat(x)=\min\{\pi_k/2,\inj_{\mathrm{uni}}(x)\}$.

			\item
			$\min\{\inj_{\mathrm{uni}}(x),\pi_k\}
			=\min\{\ell(x)/2,\pi_k\}$.

			\item
			$\min\{\inj_{\mathrm{uni}}(x),\pi_k\}
			\leq\inj(x)$.
		\end{enumerate}
		Furthermore, if $X$ is non-branching, then
		\begin{align}\label{eq:inj}
			\min\{\inj(x),\pi_k\}
			=\min\{\inj_{\mathrm{uni}}(x),\pi_k\}.
		\end{align}
		In this case, all three radii coincide when $k\leq0$.
	\end{lemma}

	\begin{proof}
		Fix $x\in X$. Let $I=\inj_{\mathrm{uni}}(x)$ and $b=\min\{I,\pi_k\}$.

		(1) Properness ensures that unique minimizing geodesics
		vary continuously with their endpoints. Lemma~\ref{radial lemma} therefore implies that
		\[
		\cat(x)\geq\min\{\pi_k/2,I\}.
		\]
		The converse inequality is immediate from the definition, and this proves (1).

		(2) The no-conjugate-points theorem
		\cite[Theorem~3]{alexander1990hadamard}
		rules out conjugate points along local geodesics of length
		less than $\pi_k$. If a local geodesic loop at $x$ has length
		$L<2\pi_k$, applying
		\cite[Corollary~4.12]{mader2023injectivity}
		to its two halves gives $I\leq L/2$.
		Thus, $\ell(x)\geq2b$.
		When $I\geq\pi_k$, (2) follows immediately. Otherwise,
		Klingenberg's lemma \cite[Lemma~4.10]{mader2023injectivity},
		together with the absence of conjugate points before $\pi_k$,
		yields a local geodesic loop at $x$ of length $2I$.
		Hence $\ell(x)\leq2I$, and (2) follows.

		(3) By \cite[Corollary~4.11]{mader2023injectivity}
		and the absence of conjugate points before $\pi_k$,
		every local geodesic from $x$ of length less than $b$
		is minimizing. Given a minimizing segment from $x$ of
		length less than $b$, geodesic completeness lets us extend
		it slightly while keeping its length below $b$. The extension
		is therefore still minimizing. It follows that
		$B_b(x)\cap\operatorname{Cut}(x)=\emptyset$, which proves (3).

		If $X$ is non-branching, (3) and Lemma~\ref{lem:nonbranching-injectivity-radii}
		give $b\leq\inj(x)\leq I$. Taking minima with $\pi_k$
		yields \eqref{eq:inj}. When $k\leq0$, (1) and \eqref{eq:inj}
		give equality of all three radii.
	\end{proof}

	\begin{remark}\label{rem:injectivity-radius-notation}
		If $0<2r<\cat(x)$, then $\bar B_r(x)$ is geodesically convex
		in $X$, and its intrinsic and restricted ambient metrics agree.
		Indeed, choose $R>2r$ such that $\bar B_R(x)$ is intrinsically
		$\CAT(k)$. For every ambient geodesic $\gamma$ joining $y,z\in\bar B_r(x)$, 
		it stays in $B_R(x)$ and therefore minimizes intrinsically in $\bar B_R(x)$. By
		convexity of the concentric $r$-ball (see \cite[Proposition II.1.4(3)]{bridson2013metric}), $\gamma$ stays in $\bar B_r(x)$.
		Hence the intrinsic metric of $\bar B_r(x)$ agrees with the restricted ambient metric.
	\end{remark}

	We next recall the definition of directions and tangent spaces on $\CBA(k)$ spaces.

	\begin{definition}\label{def tangent cone}
		Let $X$ be a $\CBA(k)$ space and let $p\in X$. We say that two unit-speed geodesics starting at $p$ define the same direction if the angle between them is zero. This defines an equivalence relation, and the angle induces a metric on the set $S_pX$ of equivalence classes. The completion $\Sigma_pX$ of $S_pX$ is called the \emph{space of directions} at $p$. The Euclidean cone $C(\Sigma_pX)=:T_pX$ is called the \emph{tangent space} at $p$.
	\end{definition}

	We recall Berestovskii's description of spaces of directions
	\cite{berestovskii2002busemann} in the formulation of
	Caprace and Monod \cite[Theorem~7.8]{caprace2009structure}.

	\begin{theorem}\label{thm:berestovskii-directions}
		Let $X$ be a nontrivial proper $\CAT(0)$ space that is geodesically
		complete and non-branching. For every $p\in X$, $S_pX=\Sigma_pX$ is
		isometric to a standard sphere $\mathbb S^{d-1}$ for some integer
		$d\geq1$. In particular, $T_pX$ is isometric to $\mathbb R^d$.
	\end{theorem}

	\begin{theorem}[Andreev, {\cite[Main Theorem]{andreev2015busemann}}] \label{thm:andreev-euclidean-topology}
		Every proper, geodesically complete, non-branching $\CAT(0)$ space
		is homeomorphic to $\mathbb R^d$ for some integer $d\geq0$.
	\end{theorem}

	For a $\CBA(k)$ space $X$, Nagano established a volume comparison theorem
	of G\"unther type \cite[Proposition~6.1]{nagano2002volume}.
	By \cite[Corollary~11.6]{lytchak2019geodesically}, it can be formulated as follows.

	\begin{theorem}\label{volumecompare}
		Let $X$ be a geodesically complete $\CBA(k)$ space and let $x\in X$
		satisfy $\dim_{\mathrm{top}}(T_xX)=n$.
		Then for every $r\in (0,\cat(x)]$, we have
		\[
		\mathcal{H}^n(B_r(x)) \ge \omega_k^n(r),
		\]
		where $\omega_k^n(r)$ denotes the volume of a geodesic ball of radius $r$
		in the $n$-dimensional space form $M_k^n$ of constant curvature $k$.
	\end{theorem}

	For a metric space with curvature $\le k$, most known results are local. However, the additional assumption $k\le 0$ leads to strong conclusions about the global structure of the space. The following Cartan--Hadamard theorem was proved by Alexander and Bishop in \cite{alexander1990hadamard} (see also \cite{bridson2013metric}).

	\begin{theorem}[Cartan--Hadamard Theorem]\label{Hadamard}
		Let $k\le 0$ and let $X$ be a simply connected $\CBA(k)$ space. Then $X$ is a $\CAT(k)$ space.
	\end{theorem}

	By Theorem~\ref{Hadamard}, if $X$ is a $\CBA(k)$ space with $k\leq0$, then its universal cover $\tilde X$, equipped with the lifted length metric, is a $\CAT(k)$ space.

	We call a map $f:P\to X$ an \emph{isometric immersion} if it is an
	isometric embedding on a neighborhood of each point of $P$. The following
	proposition describes how such maps lift to the universal covers.

	\begin{proposition}[{\cite[Proposition~II.4.14]{bridson2013metric}}]
		\label{prop:isometric-immersion}
		Let $f:P\to X$ be an isometric immersion between $\CBA(0)$ length spaces.
		Then $f_*:\pi_1(P)\to\pi_1(X)$ is injective, and every lift
		$\tilde f:\tilde P\to\tilde X$ between the universal covers is an
		isometric embedding.
	\end{proposition}

	We now review some basic properties of $\CAT(0)$ spaces. See \cite{burago2001course,bridson2013metric} for further details.

	\begin{definition}
		A function $f:X\to\mathbb{R}$ is said to be convex if for any geodesic $c:[a,b]\to X$, the function $t\mapsto f(c(t))$ defined on $[a,b]$ is convex.
	\end{definition}

	\begin{proposition}\label{convex}
		Let $(X,d)$ be $\CAT(0)$. Then, given any pair of geodesics $\alpha:[a,b]\to X$ and $\beta:[a,b]\to X$, the function $h(t):=d(\alpha(t),\beta(t))$ is convex on $[a,b]$.
	\end{proposition}

	\begin{corollary}\label{displacement}
		Let $(X,d)$ be $\CAT(0)$ and let $i:X\to X$ be an isometry of $X$. Then the displacement function $\delta(x):=d(x,i(x))$ is convex.
	\end{corollary}

	Recall that a (geodesic) line in $X$ is a unit speed geodesic $\sigma:\mathbb{R}\to X$, and a ray is a unit speed geodesic $\sigma:\mathbb{R}_{+}\to X$. Two lines (or rays) $\sigma_1$ and $\sigma_2$ are said to be parallel (or asymptotic) if there exists a constant $K>0$ such that $d(\sigma_1(t),\sigma_2(t))\le K$ for all $t\in\mathbb{R}$ (or $t\in\mathbb{R}_{+}$).

	Finally, we review the definition of the ideal boundary of a $\CAT(0)$ space $X$.

	\begin{definition}
		We say that two rays $c(t)$ and $c'(t)$ in a $\CAT(0)$ space $X$ are equivalent if and only if they are parallel. The \emph{ideal boundary} of $X$, denoted by $X(\infty)$, is the set of equivalence classes of rays in $X$. The equivalence class of a ray $c(t)$ is denoted by $c(\infty)$. For a line $c:\mathbb R\to X$, $c(-\infty)$ denotes the equivalence class of the ray $t\mapsto c(-t)$, $t\geq0$.
	\end{definition}

	\begin{definition}\label{visibility}
		A $\CAT(0)$ space $Y$ is called a \emph{visibility space} if every
		pair of distinct points $\xi,\eta\in Y(\infty)$ is joined
		by a geodesic line with endpoints $\xi$ and $\eta$.
	\end{definition}

	Every proper Gromov-hyperbolic $\CAT(0)$ space is a visibility space;
	in particular, this holds for proper $\CAT(\kappa)$ spaces with
	$\kappa<0$; see \cite[Chapter~III.H]{bridson2013metric}.

	\begin{remark}\label{rem:compact-visibility}
		Let $X$ be a compact $\CBA(0)$ length space.
		By \cite[Theorems~II.9.33 and~III.H.1.5]{bridson2013metric}, $\widetilde X$ contains no isometrically embedded Euclidean plane if and only if it is a visibility space, which in turn is equivalent to $\widetilde X$ being Gromov hyperbolic.
		By the \v{S}varc--Milnor lemma \cite[Proposition~I.8.19]{bridson2013metric}, this is also equivalent to $\pi_1(X)$ being word hyperbolic.
		Moreover, if $\widetilde X$ contains a geodesic line, these conditions are equivalent to $\rank_{\#}(\widetilde X)=1$.
	\end{remark}

	\subsection{Isometries of CAT(0) spaces}

	Let $\gamma$ be an isometry of a $\CAT(0)$ space $(X,d)$. Its
	\emph{displacement function} and \emph{translation length} are
	\[
	\delta_\gamma(x):=d(x,\gamma x),\qquad
	\tau(\gamma):=\inf_{x\in X}\delta_\gamma(x),
	\]
	and its minimum set is
	\[
	\Min(\gamma):=\{x\in X:\delta_\gamma(x)=\tau(\gamma)\}.
	\]
	The function $\delta_\gamma$ is convex by Corollary~\ref{displacement}
	and is $\gamma$-invariant. For any isometry $\alpha$ of $X$, one has
	\[
	\tau(\alpha\gamma\alpha^{-1})=\tau(\gamma),\qquad
	\Min(\alpha\gamma\alpha^{-1})=\alpha\Min(\gamma).
	\]
	We now recall the standard classification of isometries of $X$ (cf.\ \cite{bridson2013metric}):
	\begin{itemize}
		\item An isometry $\gamma$ is called \emph{elliptic} if it fixes a point in $X$.
		\item An isometry $\gamma$ is called \emph{hyperbolic} if $\delta_\gamma$ attains a strictly positive minimum.
		\item An isometry $\gamma$ is called \emph{parabolic} if $\delta_\gamma$ does not attain its infimum.
	\end{itemize}
	If $\gamma$ is elliptic or hyperbolic, it is called \emph{semi-simple}. Below, we review some basic properties of isometries on $\CAT(0)$ spaces. See \cite{bridson2013metric} for further details.

	\begin{proposition}[Circumcenters and fixed points, {\cite[II.2.7 and II.2.8(1)]{bridson2013metric}}]
		\label{prop:cat0-circumcenter}
		Let $X$ be a complete $\CAT(0)$ space. Then:
		\begin{enumerate}
			\item Every nonempty bounded subset $A\subset X$ has a unique
			\emph{circumcenter} $c_A$, which is fixed by every isometry
			of $X$ preserving $A$.
			\item A group acting by isometries on $X$ has a common fixed point
			if and only if it has a bounded orbit. In particular, every finite
			group acting by isometries on $X$ has a common fixed point.
		\end{enumerate}
	\end{proposition}

	\begin{theorem}\label{hyperbolic}
		Let $X$ be a complete $\CAT(0)$ space.
		\begin{itemize}
			\item[(1)]
			An isometry $\gamma$ of $X$ is hyperbolic if and only if there exists a geodesic line $c:\mathbb{R}\to X$ which
			is invariant under $\gamma$ and on which $\gamma$ acts by a non-trivial translation, namely $\gamma(c(t))=c(t+a)$ for some $a>0$. The set $c(\mathbb{R})$ is called an axis of $\gamma$.
			\item[(2)]
			For any integer $m\geq 1$, an isometry $\gamma$ is hyperbolic if and only if $\gamma^{m}$ is hyperbolic. In this case, $\tau(\gamma^m)=m\tau(\gamma)$.
			\item[(3)]
			Let $\gamma$ be a hyperbolic isometry. The axes of $\gamma$ are parallel to each other and their union is $\Min(\gamma)$. Moreover, $\Min(\gamma)$ is isometric to a product $Y\times\mathbb{R}$.
			\item[(4)]
			Let $\gamma$ be a hyperbolic isometry. Every isometry $\alpha$ that commutes with $\gamma$ leaves $\Min(\gamma)=Y\times\mathbb{R}$ invariant, and its restriction to $Y\times\mathbb{R}$ is of the form $(\alpha_{1},\alpha_{2})$, where $\alpha_{1}$ is an isometry of $Y$ and $\alpha_{2}$ is a translation of $\mathbb{R}$.
		\end{itemize}
	\end{theorem}

	On a proper $\CAT(0)$ space $X$, an isometry $\gamma$ is parabolic if and only if $\gamma^m$ is parabolic for any integer $m\geq1$; see \cite{bridson2013metric}.

	\begin{theorem}[Flat Torus Theorem, {\cite[Theorem~II.7.1]{bridson2013metric}}]
		\label{t:flat-torus-theorem}
		Let $A$ be a free abelian group of rank $r$, acting properly by semisimple isometries on a complete $\CAT(0)$ space $X$. Then $\Min(A):=\bigcap_{a\in A}\Min(a)$ is a nonempty closed convex subset of $X$ and splits isometrically as $Z\times\R^r$. Furthermore, the group $A$ acts trivially on $Z$ and as a full lattice of translations on $\R^r$, and every isometry of $X$ that normalizes $A$ preserves this splitting.
	\end{theorem}
	
	Let $Y$ be a proper $\CAT(0)$ space, and let
	$F=\{\xi_-,\xi_+\}\subset Y(\infty)$ be the pair of endpoints of a
	geodesic line in $Y$. The \emph{parallel set} $P(F)$ is the union of
	all geodesic lines with these endpoints.
	
	\begin{theorem}[Parallel-set splitting, {\cite[Theorem~II.2.14]{bridson2013metric}}]
		\label{thm:parallel-set-splitting}
		The parallel set $P(F)$ is a closed convex subset of $Y$ and
		splits isometrically as
		\begin{equation}
			P(F)=C_F\times\mathbb R,
		\end{equation}
		where $C_F$ is a proper $\CAT(0)$ space. Under this splitting,
		the geodesic lines joining $\xi_-$ to $\xi_+$ are precisely the
		fibers $\{c\}\times\mathbb R$ for $c\in C_F$.
	\end{theorem}

	\subsection{Structure of spaces with mixed curvature bounds}\label{s:CD+CBA}

	We recall the structure theory of spaces with lower Ricci bounds and
	upper curvature bounds, developed in
	\cite{kapovitch2019weakly,kapovitch2020cd,kapovitch2022structure}.
	We begin with the following result of Kapovitch--Ketterer
	\cite{kapovitch2020cd}.

	\begin{theorem}\label{CD+CBA implies RCD}
		Let $(X,d,\fm)$ satisfy $\mathrm{CD}(K,N)$ and $\CBA(k)$ for $1\le N<\infty$ and $K,k\in \mathbb{R}$. Then $X$ is infinitesimally Hilbertian. In particular, $(X,d,\fm)$ satisfies $\RCD(K,N)$.
	\end{theorem}

	Thus $\mathrm{CD}(K,N)$ and $\RCD(K,N)$ are equivalent under the $\CBA(k)$ assumption. The following theorem combines
	\cite[Theorem~1.1 and Proposition~3.13]{kapovitch2022structure} with \cite[Theorem~1.2]{HZ1}.

	\begin{theorem}\label{rcd-cba-reg}
		Let $(X,d,\fm)$ satisfy $\RCD(K,N)$ and $\CBA(k)$ for $1\le N<\infty$ and $K,k\in \mathbb{R}$. Then $X$ is a topological $n$-manifold with boundary $\partial X$, where $n=\dim_{\ess}(X)$ is the essential dimension of $X$. Furthermore, the following properties hold:
		\begin{enumerate}
			\item $\Int X$, the manifold interior of $X$, is equal to $\mathcal{R}_n$, and $\mathcal{R}_j=\emptyset$ for $j\ne n$. In particular, $\mathcal{R}=\mathcal{R}_n$.
			\item $\mathcal{R}$ is geodesically convex.
			\item $\mathcal{R}$ is locally geodesically complete.
			\item $\mathcal R$ admits a smooth structure, and the Riemannian
			metric $g_X$ inducing the restricted distance on $\mathcal R$
			is locally Lipschitz in distance charts.
			\item For any $p\in\mathcal{R}$, $\Sigma_pX=\SS^{n-1}$ and $T_pX=\R^{n}$.
		\end{enumerate}
	\end{theorem}

	Here a \emph{distance chart} is a local coordinate map whose components
	are distance functions to suitably chosen points of $X$.
	The local Lipschitz regularity in \textup{(4)} is due to
	Honda and the second named author \cite{HZ1}, strengthening the
	$C^0\cap\mathrm{BV}_{\mathrm{loc}}$ regularity established by Kapovitch--Kell--Ketterer \cite{kapovitch2022structure}.

	Throughout the paper, we denote by $\dim_{\ess}(X) \equiv n$ the essential dimension of an $\RCD(K, N)$ space $X$. Let $(X, d, \fm)$ be an $\RCD (K, N)$ space whose metric structure is $\CBA(\kappa)$ without boundary. Thanks to \cite{HZ1}, the Lipschitz regularity of the induced Riemannian metric of $X$ provides the following local estimate for geodesics.

	\begin{lemma}\label{l:axis-regularity}
		Let $(X,d,\fm)$ be an $\RCD(K, N)$ space with $\dim_{\ess}(X) = n$ whose metric structure is
		$\CBA(k)$ 
		without boundary. Fix a distance chart $\Phi: V \to \dR^n$ and an open subset
		$U\subset V$. Then every unit-speed geodesic $\gamma :I\to U$ on an open
		interval $I \subset \dR$ satisfies the $C^{1,1}$-estimate
		\begin{align}
			\Phi \circ \gamma\in C^{1,1}_{loc}(I),
			\quad  \|(\Phi\circ \gamma)''\|_{L^{\infty}(I)}\leq C_U,
		\end{align}
		where $C_U>0$ is a constant depending only on $n$ and the Lipschitz bounds of $g_X$ on $U$.
	\end{lemma}

	\begin{proof} Given the Lipschitz regularity of the metric, the argument here is elementary. 
		Let us denote $\hat{\gamma} \equiv \Phi\circ \gamma$, $G \equiv (g_{ij})_{1\le i,j\le n}$ in $U$,
		and let $p(t) \equiv G(\hat{\gamma}(t)) \hat{\gamma}'(t) $, where $g_X = (g_{ij})$ is the induced Riemannian metric on $X$. 
		For any open interval $J\subset I$, $\hat{\gamma}|_{\overline J}$ minimizes the energy
		\begin{align}
			E_J(u)=\frac{1}{2} \int_J u'(t)^T G(u(t)) u'(t) dt
		\end{align}
		among  all absolutely continuous curves $u:\overline J\to\Phi(U)$ with the same endpoints.
		Then for $\zeta\in C_c^\infty(J;\R^n)$ and sufficiently small $|h|$, the Lipschitz bound for $G$ gives
		\begin{align}
			0\le E_J(\hat{\gamma} + h\zeta)-E_J(\hat{\gamma})\leq h\int_J p\cdot\zeta'(t) dt +C|h|\int_J|\zeta| dt+ O_{\zeta}(h^2).
		\end{align}
		Dividing by $|h|$ and letting $h\to0$ from both sides, we obtain
		\begin{align}
			\left|\int_J p\cdot \zeta'(t) dt\right|
			\le C\int_J|\zeta| dt.
		\end{align}
		Thus $p\in W^{1,\infty}(J)$ with $\| p'\|_{L^\infty(J)}\le C$.
		Since $G^{-1}\circ \hat{\gamma}$ is Lipschitz, the identity $\hat{\gamma}' =G(\hat{\gamma})^{-1}p$
		gives $\hat{\gamma}\in C^{1,1}(J)$ and $\|\hat{\gamma}'' \|_{L^\infty(J)}\le C_U$.
		These bounds depend only on $n$ and the Lipschitz bounds of the Riemannian metric $g_X$
		on $U$, so the estimate holds on $I$.
	\end{proof}

	We conclude with an equivariant version of the smoothing theorem obtained by Honda and
	the second named author \cite{HZ1}.

	\begin{theorem}\label{thm:hz-smoothing}
		Let $(X,d,\fm)$ be a boundaryless $\RCD(K,N)\cap\CBA(k)$ space,
		where $K,k\in\R$ and $N\in[1,\infty)$, and let $g_X$ be the
		Riemannian metric inducing $d$. Then for every $\delta>0$, there
		exists a complete smooth Riemannian metric $g_\delta$ on $X$ such that
		$e^{-\delta}g_X\leq g_\delta\leq e^\delta g_X$ and, for each $j\in\Z_{\geq0}$,
		\begin{gather*}
			\sup_X\bigl|\nabla^j\operatorname{Rm}_{g_\delta}\bigr|
			\leq C_j(K,N,k,\delta)<\infty.
		\end{gather*}
		Moreover, if a finite group $\Phi$ acts smoothly on $(X,d,\fm)$ by
		measure-preserving isometries, then $g_\delta$ can be chosen to be
		$\Phi$-invariant.
	\end{theorem}

	\begin{proof}
		The first assertion is due to \cite[Corollary~5.6]{HZ1}.
		In their construction \cite[proof of Theorem~5.3]{HZ1}, we include all
		$\Phi$-translates of the chosen charts. The resulting metric $g_\delta$
		is $\Phi$-invariant because both the local smoothing at a fixed scale
		\cite[Proposition~5.4]{petersen1999controlled} and Abresch's smoothing
		\cite{abresch1988smoothing} preserve isometries.
	\end{proof}

	\section{Collapsing, abelian structures, and global invariants}

	\label{sec:proof1.1}

	In this section,	we will prove a series of structural results for metric measure spaces with nonpositive curvature in both smooth and non-smooth settings.

	Using the minimum-set cover in Theorem~\ref{thm:periodic-minset-cover},
	we prove the short-element dichotomy in
	Theorem~\ref{thm:short-element-dichotomy} and derive its geometric and
	group-theoretic consequences. Under non-branching, we obtain stable abelian
	structures in Theorem~\ref{thm:nonbranching-abelian-structure} and sharpen
	the group-theoretic dichotomy in Theorem~\ref{thm:nonbranching-thin-cyclic}.
	Finally, we apply these results to $\RCD$ spaces and smooth manifolds,
	proving the corresponding main theorems stated in Section~\ref{sec:intro}.

	For an integer $P_0\geq1$, a metric space $Y$ is called \emph{$P_0$-packed} if every ball $B_4(y)$ can be covered by at most
	$P_0$ balls of radius $1$. Under this packing condition, the Generalized Margulis Lemma takes the following form; see
	\cite[corollaries~11.2 and~11.17]{breuillard2012structure}.

	\begin{theorem}[Generalized Margulis lemma]
		\label{t:P-GML}
		For every integer $P_0\geq1$, there exists
		$\mu=\mu(P_0)>0$ such that the following holds.
		Let $(Y,d)$ be a proper $P_0$-packed metric space, and suppose that
		$\Gamma$ acts properly discontinuously on $Y$ by isometries.
		Then, for every $y\in Y$, the group
		\begin{align}
			\Gamma_\mu(y) \equiv \left\langle
			\gamma\in\Gamma:d(y,\gamma y)\leq\mu
			\right\rangle
		\end{align}
		is virtually nilpotent.
		Moreover, if $\Gamma$ is torsion-free, $\Gamma_\mu(y)$ contains a normal
		nilpotent subgroup of index at most $I(P_0)$, where
		$I(P_0)\in\mathbb N$ depends only on $P_0$.
	\end{theorem}

	For each $P_0$, fix a Margulis constant $\mu(P_0)$ given by
	Theorem~\ref{t:P-GML}.
	Throughout the rest of this section, we work in the following setting.
	
	\medskip
	\noindent\textbf{Hypothesis:}
	$Y$ is a proper, geodesically complete $\CAT(0)$ space, and $\Gamma$ acts freely and properly
	discontinuously on $Y$ by isometries. We equip $X=Y/\Gamma$ with the
	quotient metric and denote the quotient map by $\pi:Y\to X$.

	The quotient $X$ is a geodesically complete $\CBA(0)$ space, so Lemma~\ref{lem:comparison-three-radii} implies that
	\begin{equation}\label{eq:visibility-cover-radii}
		\frac12\inf_{\gamma\in\Gamma\setminus\{e\}} d(y,\gamma y)
		\leq \inj(\pi(y)).
	\end{equation}
	Equality holds if $X$ is non-branching. Since the action is free, $\Gamma$ is torsion-free by Proposition~\ref{prop:cat0-circumcenter}(2).

	\subsection{Covering by minimum sets}\label{subsec:minimum-set-covers}
	\label{subsec:proper-convex-covers}
	In this subsection, we will construct a locally finite cover of $Y$ consisting of minimum sets of hyperbolic elements.
	
	We first introduce the
	following notion. A \emph{proper homotopy to infinity} on a space $C$ is a proper
	continuous map
	\begin{align}
		F:C\times[0,\infty)\longrightarrow C
	\end{align}
	such that $F(x,0)=x$ for every $x\in C$.

	\begin{lemma}\label{lem:proper-ray-contraction}
		Let $C$ be a nonempty closed convex subset of $Y$, and suppose that $C$
		admits a proper homotopy to infinity.
		Then $C$ is unbounded. Moreover, for every $o\in Y$ and $r>0$, there exists $R>r$
		such that the inclusion
		\begin{align}
			C\setminus\overline{B_R(o)}\longrightarrow C\setminus\overline{B_r(o)}
		\end{align}
		is null-homotopic.
	\end{lemma}

	\begin{proof}
		Let $F: C\times [0,\infty)\to C$ be a proper homotopy to infinity.
		If $C$ were compact, its inverse image would be the noncompact space
		$C\times[0,\infty)$, contradicting properness.

		Put $K=C\cap\overline{B_r(o)}$. If $K=\emptyset$, any geodesic contraction
		of $C$ proves the claim. Otherwise, $F^{-1}(K)$ is compact. Choose $T>0$
		larger than all the time coordinates of $F^{-1}(K)$, and choose $R>r$
		so that the projection of $F^{-1}(K)$ to $C$ lies in $\overline{B_R(o)}$.
		It follows that
		\begin{align}
			F_t(C\setminus\overline{B_R(o)})\cap K=\emptyset
			\quad(0\leq t\leq T),
			\qquad F_T(C)\cap K=\emptyset.
		\end{align}
		
		Fix $p\in C$, and let $h_s(x)$ be the point at parameter $s\in[0,1]$
		on the segment from $x$ to $p$. For any $x\in C\setminus\overline{B_R(o)}$,
		the homotopy $F_t(x)$ deforms $x$ to $F_T(x)$ while avoiding $K$.
		Concatenating it with $F_T(h_s(x))$ gives a contraction to $F_T(p)$
		which also avoids $K$, proving that the inclusion in $C\setminus K$ is null-homotopic.
	\end{proof}
	
	The lemma below provides commutativity properties for parabolic elements in a virtually nilpotent group.
	
	\begin{lemma}\label{lem:nilpotent-parabolic-center}
		Let $H\leq\Gamma$ be a nontrivial virtually nilpotent subgroup.
		\begin{enumerate}
			\item If $H$ has a parabolic element, then there exists a finite-index normal
			nilpotent subgroup $G\triangleleft H$ that contains a parabolic element $z \in Z(G)$. Moreover,
			the $H$-conjugacy class of $z$ is finite and consists of commuting
			parabolic elements.
			\item If $H$ contains no parabolic element, then every
			finite-index nilpotent subgroup of $H$ is abelian.
		\end{enumerate}
	\end{lemma}

	\begin{proof}
		Choose a finite-index normal nilpotent subgroup $G\lhd H$.
		For (1), first suppose that $G$ has nilpotency step $c\geq2$. Choose $u\in G$ and $v$
		in its $(c-1)$-th factor in the lower central series such that
		$e\ne z=[u,v]\in Z(G)$. Since $uv=zvu$, we have
		\begin{align}
			z^{k^2}=[u^k,v^k],\qquad
			\delta_{z^{k^2}}(x)\leq2k\bigl(\delta_u(x)+\delta_v(x)\bigr).
		\end{align}
		If $z$ were hyperbolic, then $\delta_{z^{k^2}}(x)\geq k^2\tau(z)$,
		which gives a contradiction as $k\to\infty$. Hence $z$ is parabolic.
		If $G$ is abelian and $H$ contains a parabolic element $\gamma$, a positive power
		of $\gamma$ lies in $G=Z(G)$ and remains parabolic.

		In either case, we obtain a parabolic element $z\in Z(G)$.
		Since $Z(G)$ is normal in $H$ and conjugation by $G$ fixes $z$,
		its $H$-conjugacy class is finite and contained in $Z(G)$.
		Parabolicity is preserved under conjugation. This proves (1).

		If the group $H$ does not contain any parabolic element, the same  argument
		implies that every finite-index nilpotent subgroup must be abelian. This completes the proof of (2).
	\end{proof}

	For $\epsilon>0$, we define the $\epsilon$-displacement set of $\gamma$ by
	\begin{equation}\label{eq:strict-negative-displacement-sets}
		D_\gamma(\eps) \equiv \{y\in Y:\delta_\gamma(y)\leq\eps\},
		\qquad\gamma\in\Gamma\setminus\{e\}.
	\end{equation}
	By Corollary~\ref{displacement}, these sets are closed and convex. 
	Moreover, the family is locally finite. In fact, if \begin{align}
		D_\gamma(\eps) \cap \bar B_R(x_0) \neq \emptyset \ \text{for some} \ x_0 \in Y, \label{e:intersection-small-displacements}
	\end{align}
	then $d(\gamma \cdot x_0, x_0) \leq 2R +\epsilon$.
	By the properness of the $\Gamma$-action, we conclude that there are only finitely many such $\gamma$ satisfying \eqref{e:intersection-small-displacements}.

	Recall that for a closed convex subset $C$ inside a $\CAT(0)$ space,
	the nearest-point projection $P_C$ is a $1$-Lipschitz mapping and it is constant along
	each segment $\overline{x P_Cx}$.
	If an isometry $\gamma$ preserves $C$, uniqueness of projection gives
	$P_C\gamma=\gamma P_C$, and thus
	\begin{equation}\label{eq:projection-displacement}
		d(\gamma\cdot P_Cx, P_Cx)\leq d(\gamma \cdot x, x).
	\end{equation}

	\begin{lemma}[Parabolic intersections]\label{lem:parabolic-proper-homotopy}
		Let $H\leq\Gamma$ a virtually nilpotent subgroup generated by the elements $\gamma_1,\ldots,\gamma_m$.
		If $H$ contains a parabolic element and
		$C \equiv \bigcap_{i=1}^mD_{\gamma_i}(\eps)\ne\emptyset$, then $C$ admits a
		proper homotopy to infinity.
	\end{lemma}

	\begin{proof}
		Let $\{z_1,\ldots,z_k\}$ be the $H$-conjugacy class from
		Lemma~\ref{lem:nilpotent-parabolic-center}\textup{(1)}, consisting of pairwise commuting parabolic elements.
		Then $\varphi := \sum_{j=1}^k \delta_{z_j}$ is a continuous, convex, nonnegative, $H$-invariant function.
		Letting $L_j$ denote the word length of $z_j$ in $\{\gamma_i^{\pm 1}\}$, the triangle inequality gives $\delta_{z_j}(x) \leq L_j\eps$ for all $x \in C$.
		In particular, $A := \sup_C \varphi \leq \eps \sum_{j=1}^k L_j < \infty$.
		
		We claim that $\varphi$ does not attain its infimum on $Y$.
		Indeed, suppose $\varphi$ attains a minimum at some $x\in Y$. Since $z_1$ is parabolic, we can pick
		$a\in(\tau(z_1),\delta_{z_1}(x))$ and project $x$ onto
		$E:=\{\delta_{z_1}\leq a\}$.
		Because the $z_j$ commute pairwise, \eqref{eq:projection-displacement} implies that this projection
		does not increase any $\delta_{z_j}$ while strictly decreasing $\delta_{z_1}$, a contradiction.
		
		For $t>0$, define
		\begin{equation}\label{eq:parabolic-resolvent}
			J_t(x) := \mathop{\mathrm{argmin}}_{y\in Y}
			\left(\varphi(y)+\frac{d(x,y)^2}{2t}\right),\qquad J_0(x) := x.
		\end{equation}
		Since $Y$ is proper, the continuous coercive function $y\mapsto \varphi(y)+\frac{d(x,y)^2}{2t}$ attains its minimum, and the minimizer is unique by strict convexity.
		
		Fix $x\in Y$ and $t>0$, and put $y := J_t(x)$ and $F := \{\varphi\leq\varphi(y)\}$. Then $y = P_F x$, as any point in $F$ strictly closer to $x$ would violate the minimality of $y$. Since $F$ is $H$-invariant, we have
		\[
		\delta_{\gamma_i}(J_t(x)) = \delta_{\gamma_i}(P_F x) \leq \delta_{\gamma_i}(x)
		\]
		for every $i$, which implies $J_t(C)\subset C$.
		
		For $x\in C$, comparing $J_t(x)$ with $x$ in~\eqref{eq:parabolic-resolvent} and using $\varphi\geq 0$ gives
		\begin{equation}\label{eq:resolvent-distance-bound}
			d(x,J_t(x))^2 \leq 2t\varphi(x) \leq 2At.
		\end{equation}
		Similarly, given $x\in C$, $t>0$, and $z\in Y$, write $y := J_t(x)$. By the minimality of $y$, the triangle inequality, and~\eqref{eq:resolvent-distance-bound}, we obtain
		\begin{equation}\label{eq:resolvent-variational-bound}
			\begin{aligned}
				\varphi(y)-\varphi(z) &\leq \frac{d(x,z)^2-d(x,y)^2}{2t}\\
				&\leq \frac{d(x,y)}{t}\,d(y,z)+\frac{d(y,z)^2}{2t}
				\leq \sqrt{\frac{2A}{t}}\,d(y,z)+\frac{d(y,z)^2}{2t}.
			\end{aligned}
		\end{equation}
		
		Define $J\colon C\times [0,\infty)\to C$ by $J(x,t) := J_t(x)$.
		To see that $J$ is continuous, take a sequence $(x_j,t_j)\to(x,t)$ and set $y_j := J_{t_j}(x_j)$.
		If $t>0$, then \eqref{eq:resolvent-distance-bound} together with the properness of $Y$ implies that $(y_j)$ lies in a compact subset of $Y$.
		Any subsequential limit of $(y_j)$ minimizes $y\mapsto\varphi(y)+\frac{d(x,y)^2}{2t}$, so by uniqueness of the minimizer we must have $y_j\to J_t(x)$.
		If $t=0$, then \eqref{eq:resolvent-distance-bound} directly gives $d(x_j,y_j)\to 0$, and hence $y_j\to x=J_0(x)$.
		
		It remains to show that $J$ is proper.
		Fix a nonempty compact set $K \subset C$. Since $\varphi$ does not attain its infimum, we can choose $z \in Y$ with $\varphi(z) < \min_K \varphi$.
		Now take any $(x,t) \in J^{-1}(K)$ with $t>0$. Since $J_t(x) \in K$, the distance $d(J_t(x),z)$ is uniformly bounded, while $\varphi(J_t(x)) - \varphi(z) \geq \min_K \varphi - \varphi(z) > 0$.
		By \eqref{eq:resolvent-variational-bound}, $t$ is uniformly bounded on $J^{-1}(K)$, and \eqref{eq:resolvent-distance-bound} then bounds $d(x,K)$ as well.
		As $J$ is continuous and $Y$ is proper, $J^{-1}(K)$ is compact, completing the proof.
	\end{proof}

	\begin{lemma}[Proper projection]\label{lem:proper-minset-projection}
		Let $H=\langle\gamma_1,\ldots,\gamma_k\rangle\leq\Gamma$ and
		$C=\bigcap_{i=1}^kD_{\gamma_i}(\eps)\ne\emptyset$.
		Suppose that $A\leq H$ has a nonempty $H$-invariant minimum set
		$M \equiv \Min(A)=\bigcap_{a\in A}\Min(a)$.
		Then the nearest-point projection restricts to a proper retraction
		$P:C\to C\cap M$, and the geodesic homotopy from
		$\operatorname{id}_C$ to $P$ is proper.
	\end{lemma}

	\begin{proof}
		By \eqref{eq:projection-displacement}, $P_M(C)\subseteq C\cap M$.
		If $P:=P_M|_C$ were not proper, there would be points $x_j\in C$
		escaping every compact set with $P(x_j)\to p\in C\cap M$.
		After passing to a subsequence, the segments from $P(x_j)$ to
		$x_j$ converge locally uniformly to a unit-speed ray
		$c:[0,\infty)\to C$ satisfying $c(0)=p$ and $P(c(t))=p$.
		
		For every $a\in A$ of word length $L$ in $\{\gamma_i^{\pm1}\}$,
		we have $\delta_a\leq L\eps$ on $C$. The function $\delta_a\circ c$ is
		convex and bounded above. It is minimized at $0$, so it is constant.
		Thus $c\subseteq M$, contradicting $P(c(t))=p$.

		Let $F:C\times[0,1]\to C$ be the geodesic homotopy to $P$.
		Since $P(F(x,t))=P(x)$, for every compact $K\subset C$ we have
		$F^{-1}(K)\subseteq P^{-1}(P(K))\times[0,1]$.
		Properness of $P$ therefore implies properness of $F$.
	\end{proof}

	Let us denote by
	\begin{align}
		m \equiv I(P_0)!\ , \quad \text{where}\ I(P_0) \ \text{is the index bound in
			Theorem~\ref{t:P-GML}}.
	\end{align}
	When $Y$ is $P_0$-packed, the $m$th power of every element of a Margulis group lies in the normal nilpotent subgroup.

	In the following theorem, we will show that the entire space $Y$ can be covered by the minimum sets of the hyperbolic elements with sufficiently small displacements. This cover will play a central role in constructing the abelian structure.
	
	\begin{theorem}[Covering by minimum sets]\label{thm:periodic-minset-cover}
		Let $0<\eps\leq\mu(P_0)$. Suppose that $Y$ is $P_0$-packed and homeomorphic to $\mathbb R^n$,
		and $\inj(x)<\eps/2$ for every $x\in X$. Then the minimum sets of all hyperbolic elements in 
		\begin{align}
			\mathcal{H}_{m \cdot \epsilon}(\Gamma) \equiv \{ \gamma \in \Gamma: \gamma \ \text{is hyperbolic and}\ \tau(\gamma)\leq m \cdot \epsilon 	\}
		\end{align}
		provide a locally finite cover of $Y$, i.e., 
		$Y= \bigcup_{\gamma\in \mathcal{H}_{m \cdot \epsilon
			}(\Gamma)}\Min(\gamma)$.
	\end{theorem}

	\begin{proof} Notice that the uniform collapse assumption implies that $Y$ can be covered by the $\epsilon$-displacement sets of $\gamma\in \Gamma\setminus\{e\}$, i.e., 
		\begin{align}
			Y = \bigcup\limits_{\gamma \in \Gamma \setminus \{e\}} \Int ( D_{\gamma} (\epsilon) ), \label{e:cover-by-small-displacement-sets}
		\end{align} 
		where $D_{\gamma} (\epsilon)$ is the set defined in \eqref{eq:strict-negative-displacement-sets}.
		The theorem states that $Y$ can be covered by the minimum sets of the {\it hyperbolic elements} that have small displacements.
		We will prove it by contradiction. 	Suppose that there exists a point $q\in Y$ outside the union $\bigcup_{g\in \mathcal{H}_{m \cdot \epsilon
			}(\Gamma)}\Min(g)$ of the minimum sets of the {\it short} hyperbolic elements. By assumption, $Y$ is homeomorphic to $\dR^n$. 
		In the proof, we will  choose a large closed subset $\cB$ that is homeomorphic to a closed Euclidean ball in $\dR^n$.  
		The main strategy of the proof is to produce a retraction $\mathscr{R}$ from $\cB$  onto its boundary $\p \cB \overset{\text{homeo}}{\approx} S^{n - 1}$. This would contradict the basic fact in topology. 
		
		\medskip	
		
		Since the construction of the retraction $\mathscr{R}$ is a bit involved,  
		before the technical part, we first outline the key steps. The main part of the construction is to obtain a continuous map
		$f: \cB\to Y\setminus\{q\}$ that satisfies $f|_{\p\cB} = \Id_{\p \cB}$. Once $f$ is constructed, the desired retraction $\mathscr{R}: \cB \to \p \cB$ will be given by the composition $\mathscr{R} \equiv \varpi \circ f: \cB \to \p \cB$, where $\varpi: Y \setminus \{q\} \to \p \cB$ is the radial projection induced from the homeomorphism $\Phi: Y \to \dR^n$. To construct $f$, we will make a sufficiently fine triangulation $\mathscr{T}$ of the pair $(\cB, \p \cB)$ in the following sense.
		By \eqref{e:cover-by-small-displacement-sets}, it is straightforward to see that $\cB$ can be also covered by the open sets $\Int(D_{\gamma}(\epsilon))$ for $\gamma \in \Gamma \setminus \{e\}$. It follows that, by the Lebesgue's number lemma, one can make a triangulation $\mathscr{T}$ such that every simplex $\sigma \in \mathscr{T}$ is completely contained in an open set $\Int(D_{\gamma_{\sigma}}(\epsilon))$ for some element $\gamma_{\sigma} \in \mathscr{T}$.
		
		To start with, we require $f|_{\p \cB} = \Id_{\cB}$. 	
		Then in the interior of $\cB$, the map $f$ will be constructed simplex by simplex, and the process will be completed by induction on the dimension of the simplices. 		 
		Let $\tau \in  \mathscr{T}$ be a $k$-simplex, and suppose the map $u= f|_{\p \tau}$ is already defined on the boundary $\p \tau$. The crucial induction step   
		is to extend $u$ to the entire simplex $\tau$.	It suffices to construct a
		null-homotopy
		\begin{align}
			H:\partial\tau\times[0,1]\to Y\setminus\{q\},
			\qquad
			H(x,0)=u(x),\quad H(x,1)=y_\tau \in Y \setminus \{q\}.
		\end{align}
		Indeed, observe that $\tau$ is homeomorphic to a topological cone $(\partial\tau \times [0,1]) / (\p \tau \times \{1\})$.  
		Since $H$ is constant on $\p \tau \times \{1\}$, it descends to a
		continuous extension of $u$ over $\tau$.

		The construction of the null homotopy requires two major technical ingredients, which will be established in the proof: 
		\begin{itemize}
			\item(Local contractions that avoid $q$)  As $\sigma \subset \Int(D_{\gamma_{\sigma}} (\epsilon))$, the construction depending on whether $\gamma_{\sigma}$ is parabolic or not. In these two cases, the construction is given by Lemma \ref{lem:parabolic-proper-homotopy} and \ref{lem:proper-minset-projection}, respectively.
			
			\item(Compatibility on common faces) Note that two simplices $\tau_1$ and $\tau_2$ may share the same boundary. One needs to establish certain
			compatibility property to guarantee that extensions
			over adjacent simplices agree on their common faces. 	 		\end{itemize}

		\medskip

		We now start the construction. Throughout the proof, let $J$ range over the finite nonempty subsets of
		$\Gamma\setminus\{e\}$ for which
		\begin{align}
			C_J \equiv \bigcap_{\gamma\in J}D_\gamma(\eps)\neq \emptyset.
		\end{align}
		We consider such intersections $C_J$ in order to control overlaps of the displacement sets $D_{\gamma}(\epsilon)$ during the extension
		argument. We will work with the group $\langle J \rangle$ generated by $J$ that determines the local
		construction of the null-homotopy on the intersection $C_J$. The specific construction depends on whether parabolic elements appear.

		Let us denote $H_J \equiv \langle J\rangle$.
		For any $y\in C_J$, by definition, we have $H_J\leq\Gamma_\mu(y)$.
		The Generalized Margulis Lemma (Theorem \ref{t:P-GML}) implies that $H_J$ has a   normal nilpotent subgroup $N_J$ that satisfies $[H_J : N_J] \leq I(P_0)$.

		We also need some preliminary notations. 
		If $H_J=\langle J\rangle$ contains no parabolic element, then we
		define
		\begin{align}
			A_J \equiv \langle h^m:h\in H_J\rangle, \quad M_J \equiv \operatorname{Min}(A_J),
			\quad m=I(P_0)!.
		\end{align}
		By Lemma \ref{lem:nilpotent-parabolic-center}(2), the nilpotent subgroup $N_J \lhd H_J$ must be abelian.
		Since $[H_J, N_J] \leq I(P_0)$, we have 		
		$A_J \leq N_J$, and $A_J$ is a nontrivial free abelian normal subgroup
		of $H_J$, consisting of semisimple elements.
		By Theorem \ref{t:flat-torus-theorem}, the minimum set $M_J $ is non-empty, which is
		$H_J$-invariant by normality.
		Next, given a finite subset $J \subset \Gamma$, we define   
		\begin{align}
			K_J
			\equiv 
			\begin{cases}
				\emptyset, & H_J \ \text{contains a parabolic element}
				\\
				C_J\cap M_J, & H_J \ \text{consists of hyperbolic elements}.
			\end{cases}
		\end{align}

		\medskip
		
		The following claim is 
		the  precise form of the local construction on $C_J$ needed for the
		extension argument,
		and its proof will be postponed to the end.

		\medskip

		{\bf Claim.} For each finite set $J \subset \Gamma$ and for each $r > 0$,  	\begin{align}
			E_J(r) \equiv K_J\cup\left(C_J\setminus\overline{B_r(q)}\right) \neq \emptyset.
		\end{align}
		Moreover, there exists some $R \in (r, \infty)$, independent of $J$, such that the inclusion $E_J(R)\hookrightarrow E_J(r)$ is null-homotopic for $J \subset \Gamma$.
		
		\medskip

		\medskip

		By the claim, 
		one can inductively choose a sequence of scales $0<R_0<\ldots<R_n$ such that every inclusion
		$E_J(R_{i+1})\hookrightarrow E_J(R_i)$ is null-homotopic.
		By assumption, there is a homeomorphism 
		\begin{align}
			\Phi :Y\to\mathbb R^n \quad \text{with} \quad \Phi (q)=0. \label{e: homeomorphic-to-R^n}	
		\end{align}
		We take
		$\cB \equiv \Phi^{-1}(\overline{B_T(0)})$ for some large $T > 0$ such that $\overline{B_{R_n}(q)} \subset \Int(\cB)$.
		Since $Y$ admits an open cover \eqref{e:cover-by-small-displacement-sets} by $\epsilon$-displacement sets, by Lebesgue's number lemma, we can choose a
		finite triangulation $\mathscr{T}$ of the pair $(\cB,\partial \cB)$ such that every
		$n$-simplex $\sigma \in \mathscr{T}$ lies in the open set $\Int ( D_{\gamma_\sigma}(\eps) )$ for some element $\gamma_{\sigma} \in \Gamma \setminus \{e\}$.		
		
		For each simplex $\tau$, we define a subset   $J_{\tau} \subset \Gamma \setminus \{e\}$ by 
		\begin{align}J_{\tau} \equiv 
			\{\gamma_\sigma:\tau\subseteq\sigma \in \mathscr{T},\ \dim\sigma=n\}. \label{e:J-tau}\end{align}
		Then $\tau  \subset D_{\gamma}(\eps)$ for every $\gamma \in J_{\tau}$, and thus $\tau \subset \bigcap\limits_{\gamma \in J_{\tau}} D_{\gamma}(\epsilon) = C_{J_\tau}$. Moreover, for every face $\tau'\subseteq\tau$,
		we have $J_{\tau} \subseteq J_{\tau'}$ and $E_{J_{\tau'}}(r)\subseteq E_{J_\tau}(r)$.
		
		\medskip
		
		In the following, we will construct a retraction  $\mathscr{R}: \cB \to \p \cB$, and thus the desired contradiction arises. 
		As explained in the outline, the main part is to construct a continuous map $f: \cB \to Y \setminus \{q\}$ that satisfies $f|_{\p \cB} =\Id_{\p \cB}$,
		which will be completed by induction.
		
		We start with the identity map $f|_{\p \cB} =\Id_{\p \cB}$ on $\p \cB$. For any vertex $v \in \Int(\cB)$ of the triangulation $\mathscr{T}$, 
		let $J_v \subset \Gamma \setminus\{e\}$ be the finite set defined by \eqref{e:J-tau}. 
		We will construct the map $f$   that satisfies \begin{equation}\label{eq:simplex-map}
			f(\tau)\subseteq E_{J_\tau}(R_{n-\dim\tau})
			\qquad\text{for every simplex }\tau\in\mathscr T,
		\end{equation}
		by induction on the $\dim(\tau)$ for $\tau \in \mathscr{T}$.

		The base step of induction is  to choose an arbitrary point
		$f(v)\in E_{J_v}(R_n)$ for each interior vertex $v$. Next, for any boundary $d$-simplex $\tau\subseteq\partial\cB$, we have $\tau\subseteq C_{J_\tau}$. Moreover, since $\overline{B_{R_{n-d}}(q)} \subseteq\Int(\cB)$, 		\begin{align}
			f(\tau)=\tau
			\subseteq C_{J_\tau}\setminus\overline{B_{R_{n-d}}(q)}
			\subseteq E_{J_\tau}(R_{n-d}).
		\end{align}
		Hence \eqref{eq:simplex-map} holds for all simplices on $\partial\cB$ and   all vertices in $\mathscr{T}$.
		
		Now suppose $1\leq k\leq n$ and $f$ has been defined on the $(k-1)$-skeleton satisfying \eqref{eq:simplex-map}. The induction step is to construct an extension of $f$ over a $k$-simplex from the boundary map. 
		For any $k$-simplex $\tau\not\subseteq\partial\cB$ and for each $(k-1)$-face $\sigma \subset \tau$,
		\begin{align}
			f(\sigma)\subseteq E_{J_\sigma}(R_{n-k+1})
			\subseteq E_{J_\tau}(R_{n-k+1}),
		\end{align}
		which implies $u \equiv f(\partial\tau)\subseteq E_{J_{\tau}}(R_{n-k+1}) \subset E_{J_{\tau}} (R_{n - k})$. We emphasize that, in this construction,  the domain of the boundary map $u$ lies in the domain used for constructing the extension map over $\tau$ in the induction step. This compatibility property also provides the major technical reason of using the intersection $C_J$ of $\epsilon$-displacement sets.

		Next, because the inclusion $E_{J_\tau}(R_{n-k+1})\hookrightarrow E_{J_\tau}(R_{n-k})$ is null-homotopic by our choice of radii, we obtain the following null-homotopy
		\begin{align}
			H : \p \tau \times [0,1] \to E_{J_\tau}(R_{n-k}) , \quad H(x,0)=u(x),\quad H(x,1)=y_\tau \in E_{J_\tau}(R_{n-k}) , 
		\end{align}
		where the point $y_{\tau}$ is independent of $x \in \p \tau$. In particular, $H$ is constant on $\p\tau \times \{1\}$.		
		Since the $k$-simplex $\tau$ is homeomorphic to the cone $(\partial\tau \times [0,1]) / (\partial\tau \times \{1\})$, $H$ descends to a continuous map $\overline{H}: \tau \to E_{J_\tau}(R_{n-k})$, which is the desired extension of $u = f|_{\p \tau}$. 
		Since these extensions agree on common faces, they glue together to a continuous map on the $k$-skeleton.
		By induction on $k$, we obtain the desired map $f$ on $\cB$.

		\medskip
		
		With the above construction of $f: \cB \to Y \setminus \{q\}$, we are ready to complete the construction of the retraction $\mathscr{R}: \cB \to \p \cB$.
		Let us denote by $\varpi: Y \setminus \{q\} \to \p \cB$ 
		the radial projection induced from the homeomorphism $\Phi: Y \to \dR^n$ as in \eqref{e: homeomorphic-to-R^n}.
		Since $f|_{\p \cB} = \Id_{\p \cB}$, the composition $\mathscr{R}\equiv \varpi\circ f: \cB \to \p \cB$ gives a
		retraction of the ball $\cB$ onto its boundary, and thus the desired contradiction arises. Therefore, the minimum sets 
		of the hyperbolic elements in $\mathcal{H}_{m \cdot \epsilon}(\Gamma)$ gives a cover of $Y$.

		\medskip
		
		We next prove the local finiteness of this minimum-set cover. For any hyperbolic element $\gamma \in \mathcal{H}_{m \cdot \epsilon} (\Gamma)$, if $\Min(\gamma) \cap \overline{B_{r_0}(x_0)} \neq \emptyset$ for some point $x_0 \in Y$ and $r_0 > 0$, then 
		\begin{align}
			d(\gamma\cdot x_0, x_0)\leq 2r_0 + m\epsilon.
		\end{align}
		Since the $\Gamma$-action is proper,  the  cover by the above minimum sets is locally finite.    
		\medskip
		
		At the end, we complete the proof of the claim.

		{\it Proof of the Claim.}
		We first prove that, for any $J \subset \Gamma$,
		there exists some $R_J \in (r, \infty)$,   such that the inclusion $E_J(R_J)\hookrightarrow E_J(r)$ is null-homotopic. After completing this step, we will then remove the dependence of $R_J$ on $J$.  
		
		In establishing the first step, there are two cases to analyze, depending on whether $H_J$ contains a parabolic element. 
		
		First, when $H_J$ contains a parabolic element, we take $K_J=\emptyset$.
		By Lemma~\ref{lem:parabolic-proper-homotopy}, $C_J$ admits
		a proper homotopy to infinity.
		Lemma~\ref{lem:proper-ray-contraction} then implies that
		$C_J$ is unbounded and that the required null-homotopy does exist.
		
		We next consider the case in which $H_J$ contains no parabolic element. 		By Lemma~\ref{lem:proper-minset-projection}, projection onto the minimum set $M_J$
		restricts to a proper retraction
		\begin{align}
			P_J: C_J \longrightarrow  C_J\cap M_J.
		\end{align}
		By definition, the set $K_J \equiv C_J\cap M_J$ is non-empty and convex. The geodesic homotopy
		$F_J:C_J\times[0,1]\to C_J$ from $\mathrm{id}_{C_J}$ to $P_J$ is also proper.
		One can see that $q\not\in K_J$. In fact, notice that
		$K_J \subseteq M_J \subseteq\Min(\gamma^m)$ because $\gamma^m \in A_J$.
		Moreover, any element $\gamma\in J$ is hyperbolic and satisfies
		$\tau(\gamma^m)=m\tau(\gamma)\leq m\eps$. Therefore, $q \not\in K_J$.
		Properness of the homotopy allows us, for each $r>0$, to choose $R_J>r$ such that
		\begin{align}
			F_J\bigl((C_J\setminus\overline{ B_{R_J}(q)} )\times[0,1]\bigr)
			\subseteq C_J\setminus\overline{B_r(q)}.
		\end{align}
		Since $F_J$ fixes $K_J$ pointwise, its restriction to
		$E_J(R_J)\times[0,1]$ deforms the inclusion
		$E_J(R_J)\hookrightarrow E_J(r)$ to a map with image in $K_J$.
		Contracting the convex set $K_J$ to a point proves that this inclusion
		is null-homotopic.

		We next show that for each fixed $r>0$, there exists some larger radius $R>r$, independent of $J$, such that the inclusion $E_J(R)\hookrightarrow E_J(r)$ is null-homotopic for every $J$. In fact, by the properness of the $\Gamma$-action, only finitely many $\epsilon$-displacement
		sets $D_{\gamma}(\epsilon)$ meet $\overline{B_r(q)}$. Then there are finitely many index sets $J$ such that $C_J \cap \overline{B_r(q)} \neq \emptyset$.
		One can choose $R>r$ larger than their corresponding radii $R_J$.
		For these $J$, the previously constructed null-homotopy
		restricts to $E_J(R)$, since
		$E_J(R)\subseteq E_J(R_J)$. 
		For every remaining $J$, observe that $E_J(r)=C_J$, which is convex,
		so the inclusion $E_J(R)\hookrightarrow E_J(r)$ is 
		null-homotopic for any $R > r$. Therefore, one can choose a large $R > r$, independent of $J$ such that $E_J(R)\hookrightarrow E_J(r)$ is null-homotopic. This completes the proof of the claim.
	\end{proof}

	Let $m=I(P_0)!$ be the integer chosen as above.  For $\eps>0$, we define a subgroup $H_{\epsilon} \leq  \Gamma$, generated by the elements in
	\begin{align}
		S_{\epsilon} \equiv \left\{g \in \mathcal{H}_{m \cdot \epsilon} (\Gamma): \Int ( \Min(g) )\ne\emptyset\right\}.	
	\end{align}
	Note that for any $g\in \mathcal{H}_{m\cdot \epsilon}(\Gamma)$ and any $\gamma \in \Gamma$, we have
	$\gamma g \gamma^{-1} \in \mathcal{H}_{m\cdot \epsilon}(\Gamma)$.
	Therefore, $H_{\epsilon}$ is a normal subgroup of $\Gamma$.

	The next theorem provides a structural result for $\Gamma$ when the quotient space $X \equiv Y/\Gamma$ is sufficiently collapsed everywhere.

	\begin{theorem}\label{thm:short-element-dichotomy}
		Given $n \geq 2$ and $P_0 > 0$, let $Y$ be a $P_0$-packed $\CAT(0)$ space that is homeomorphic to $\mathbb R^n$. Assume that $\Injrad (x)<\epsilon/2$ for every $x\in X = Y/\Gamma$, where $\epsilon \in (0, \frac{\mu(P_0)}{m}]$.	Then precisely one of the following holds:
		\begin{enumerate}[(1)]
			\item There is an isometric immersion $\iota :(\mathbb T^2,g_T)\to X$
			of a flat torus $\dT^2$ into $X$  such that
			$\diam_{g_T} (\mathbb T^2)\leq m^2\eps$ and the induced homomorphism $\iota_*: \pi_1(\dT^2) \to \Gamma$ is injective with image in $H_\epsilon$.  			
			\item The group $H_{\epsilon}$ is infinite cyclic, and its generator $\alpha$ satisfies $\tau(\alpha) \in (0,  m \cdot \epsilon]$ and $\Min(\alpha)=Y$. 
			In this case, $Y$ admits a $\Gamma$-invariant
			isometric splitting $Y=W\times\mathbb R$, where $W$ is a proper and complete
			$\CAT(0)$ space.
		\end{enumerate}
	\end{theorem}
	
	\begin{proof}
		Let us consider the collection of the minimum sets $\Min(\gamma)$, $\gamma \in S_{\epsilon}$ that have non-empty interior. By Theorem \ref{thm:periodic-minset-cover} and the local finiteness property of the cover, these minimum sets still cover $Y$.
		
		Let $\gamma_1, \gamma_2\in S_{\epsilon}$ and $p\in\Min(\gamma_1)\cap\Min(\gamma_2)$.
		Since $\delta_{\gamma_1}(p),\delta_{\gamma_2}(p)\leq m\eps\leq\mu(P_0)$,
		by Theorem \ref{t:P-GML},  		the group $\langle \gamma_1 , \gamma_2 \rangle$ contains a normal nilpotent subgroup $N$ of index at most $I(P_0)$.
		Therefore, the hyperbolic elements $\gamma_1^m$ and $\gamma_2^m$ must be contained in $N$, and thus  they are contained in the center $Z(N)$ of $N$ by \cite[Lemma~7.4]{BGS}. This implies that $A_{\gamma_1 , \gamma_2}\equiv\langle \gamma_1^m, \gamma_2^m\rangle$
		is free abelian with $\rank(A_{\gamma_1, \gamma_2}) \leq 2$. There are two cases to analyze.
		
		First, if $\rank ( A_{\gamma_1, \gamma_2} ) = 2$, by Theorem \ref{t:flat-torus-theorem},
		$\Min(A_{\gamma_1, \gamma_2})$ isometrically splits off a Euclidean plane such that $\dR^2 / A_{\gamma_1, \gamma_2}$ is a flat torus. Then covering map $\pi: Y/A_{\gamma_1, \gamma_2} \to Y/\Gamma$ induces the desired isometric immersion 
		$\iota: \dR^2 / A_{\gamma_1, \gamma_2} \to  Y / \Gamma$.   By triangle inequality, we have
		$\diam_{g_T}(\mathbb T^2)\leq\frac{\tau(\gamma_1^m)+\tau(\gamma_2^m)}2\leq m^2\eps$.
		This completes the proof of item (1).
		
		Next, we consider the case $\rank(A_{g,h})=1$ for all $g,h\in S_\eps$ with $\Min(g)\cap\Min(h)\ne\emptyset$.
		Let us denote $g\sim h$ if $g^p=h^q$ for some nonzero integers $p,q$.
		This is an equivalence relation on $S_\eps$, and intersecting minimum
		sets correspond to equivalent elements. The unions of minimum sets
		over distinct equivalence classes are disjoint and both closed and open,
		by local finiteness. Connectedness therefore puts all elements of $S_\eps$
		in one class. All their axes have the same pair of endpoints at infinity.
		Since these parallel axes cover $Y$, Theorem~\ref{thm:parallel-set-splitting}
		gives $Y=W\times\mathbb R$.

		In this splitting, each $g\in S_\eps$ acts by
		$g(w,t)=(u_g(w),t+c_g)$, where $u_g\in \Isom(W)$ and $|c_g|=\tau(g)$. It follows that $\Min(g)=\operatorname{Fix}(u_g)\times \R$, and the isometry \begin{align}
			U_g(w,t) \equiv (u_g(w),t)
		\end{align} has fixed point set $\Min(g)$. In particular, we have $\Int(\operatorname{Fix}(U_g))\neq\varnothing$.

		Fix $g\in S_\eps$ and choose $y\in\Int(\Min(g))$. For any $R>0$, local finiteness gives finitely many $h_1,\ldots,h_k\in S_\eps$ whose minimum sets cover $\overline{B_R(y)}$. For each $i$, the relation $g\sim h_i$ gives $g^{a_i}=h_i^{b_i}$ for some integers $a_i>0$ and $b_i\ne0$.
		On the $W$-factor, we thus have $u_g^{a_i}=u_{h_i}^{b_i}$. In particular, $U_g^{a_i}$ fixes $\Min(h_i)$ pointwise. Let $L$ be the least common multiple of the $a_i$. Then $U_g^L$ fixes $B_R(y)$ pointwise. 
		
		Since $U_g$ fixes $y$, the restriction $T:=U_g|_{B_R(y)}$
		is an isometry of $B_R(y)$. It has a finite order $K$ which divides $L$. If $K>1$, let $p$ be a prime divisor of $K$. Then $T^{K/p}$ has order $p$ and fixes a neighborhood of $y$ pointwise. Since $B_R(y)$ is a connected topological manifold, Newman's theorem~\cite[Theorem~2.7.5]{tao2014hilbert} implies that
		$T^{K/p}$ is the identity, a contradiction. Hence $K=1$ and
		$U_g$ is the identity on $B_R(y)$. Since $R>0$ was arbitrary,
		$U_g=\operatorname{id}_Y$ and $g(w,t)=(w,t+c_g)$. Therefore, any element in $S_\eps$ acts on $Y=W\times\R$ by pure translation on the $\R$-factor. 
		
		Since $H_\eps=\langle S_\eps\rangle$ acts properly by translations on the $\mathbb R$-factor, it is infinite cyclic. Let $\alpha$ be a generator. Then $\alpha$ is hyperbolic with $\Min(\alpha)=Y$.
		Moreover, every $g\in S_\eps$ is a nonzero power of $\alpha$, hence $\tau(\alpha)\leq\tau(g)\leq m\eps$. Since $H_\eps$ is normal in $\Gamma$, Theorem~\ref{t:flat-torus-theorem} implies that the splitting
		$Y=\Min(\alpha)=W\times\mathbb R$ is $\Gamma$-invariant.
	\end{proof}
	
	The following corollary follows immediately from Theorem \ref{thm:short-element-dichotomy}.
	
	\begin{corollary}\label{cor:short-torus-or-circle-cover}
		Under the hypotheses of Theorem~\ref{thm:short-element-dichotomy},
		at least one of the following holds:
		\begin{enumerate}[(1)]
			\item $X$ admits an isometric immersion of a flat
			$2$-torus $(\mathbb T^2,g_T)$ with $\diam(\mathbb T^2,g_T)\leq m^2\eps$.
			\item $X$ admits a normal cover that is isometric to $W\times S^1_\ell$,
			where $W$ is a proper and geodesically complete $\CAT(0)$ space
			and $0<\ell\leq m\eps$.
		\end{enumerate}
		In either case, there exist an isometric embedding $F:\mathbb R^2\to Y$
		and an element $\gamma\in\Gamma$ such that $\gamma\cdot F(u,v)=F(u,v+\ell)$
		for all $(u,v)\in\mathbb R^2$, where $\ell=\tau(\gamma)\in (0, m^2\epsilon]$.
	\end{corollary}

	\begin{proposition}\label{prop:thin-quotient-dichotomy}
		Under the hypotheses of Theorem~\ref{thm:short-element-dichotomy},
		exactly one of the following holds:
		\begin{enumerate}[(1)]
			\item $\Gamma$ contains a subgroup isomorphic to $\mathbb Z^2$;
			\item every nontrivial finitely generated subgroup of $\Gamma$ is
			infinite cyclic with a hyperbolic generator, and $Y$ admits the
			$\Gamma$-invariant splitting $W\times\mathbb R$ as in
			Theorem~\ref{thm:short-element-dichotomy}(2).
		\end{enumerate}
		In the second case, every $g\in\Gamma\setminus\{e\}$ acts by
		$g(w,t)=(u_g(w),t+c_g)$,
		where $u_g$ is a finite-order isometry of $W$ and $c_g\neq 0$.
	\end{proposition}
	
	\begin{proof}
		Suppose that $\Gamma$ contains no $\mathbb Z^2$.
		By Proposition~\ref{prop:isometric-immersion}, the flat torus immersion in
		Theorem~\ref{thm:short-element-dichotomy}(1) would give a subgroup of
		$\Gamma$ isomorphic to $\mathbb Z^2$. The second alternative therefore provides
		a $\Gamma$-invariant splitting $Y=W\times\mathbb R$ and a normal subgroup
		$H_\eps=\langle\alpha\rangle\lhd\Gamma$, where $\alpha(w,t)=(w,t+\ell)$
		and $0<\ell=\tau(\alpha)\leq m\eps$.
		
		Let $g\in\Gamma\setminus\{e\}$. Normality implies
		$g\alpha g^{-1}=\alpha^{\pm1}$, and thus $g^2$ commutes with $\alpha$.
		The group $\langle\alpha,g^2\rangle$ is torsion-free abelian and
		contains no $\mathbb Z^2$, hence is infinite cyclic. Therefore there
		exist nonzero integers $r,s$ such that $g^{2r}=\alpha^s$, which implies that
		$g$ is hyperbolic by Theorem~\ref{hyperbolic}(2).
		Since $g^{2r}=\alpha^s$ translates the $\mathbb R$-factor by $s\ell\ne0$,
		$g$ cannot act on $\mathbb R$ by a reflection. Consequently,
		\begin{align}
			g(w,t)=(u_g(w),t+c_g),\qquad
			c_g\ne0,\qquad u_g^{2r}=\operatorname{id}_W.
		\end{align}
		Then the translation map
		\begin{equation}
			\beta \colon \Gamma \to (\mathbb{R},+),
			\qquad \beta(g) = c_g,
		\end{equation}
		is an injective homomorphism, so $\Gamma$ is torsion-free and abelian.
		Since $\Gamma$ contains no copy of $\mathbb{Z}^2$, every nontrivial finitely generated subgroup is infinite cyclic and generated by a hyperbolic element.
	\end{proof}
	
	To sharpen Proposition~\ref{prop:thin-quotient-dichotomy} in the non-branching case, we will need the following fixed-point lemma.
	
	\begin{lemma}\label{lem:nonbranching-euclidean-topology}
		Let $G$ be a group acting by isometries on a proper, geodesically complete, non-branching $\CAT(0)$ space $W$. If every finitely generated subgroup	of $G$ fixes a point in $W$, then $G$ has a global fixed point in $W$.
	\end{lemma}
	
	\begin{proof}
		For each finitely generated subgroup $H\leq G$, its fixed-point set
		$F_H:=\operatorname{Fix}(H)$ is nonempty, closed and convex.
		Any nonconstant geodesic segment in $F_H$ extends uniquely to a line
		in $W$, and non-branching forces $H$ to fix this line pointwise.
		Hence $F_H$ is geodesically complete. By Theorem~\ref{thm:andreev-euclidean-topology},
		$F_H$ is homeomorphic to $\mathbb R^{d_H}$ for some $d_H\geq0$.
		Choose $H_0$ with $d_{H_0}$ minimal. For each $g\in G$, the nonempty
		closed subset $F_{\langle H_0,g\rangle}\subseteq F_{H_0}$ has dimension
		$d_{H_0}$ by minimality. Invariance of domain implies that it is open
		in $F_{H_0}$, so connectedness gives $F_{\langle H_0,g\rangle}=F_{H_0}$.
		Thus $G$ fixes $F_{H_0}$ pointwise.
	\end{proof}

	\begin{theorem}\label{thm:nonbranching-thin-cyclic}
		Suppose that $Y$ is $P_0$-packed and non-branching, with $\dim_{\mathrm{top}} Y\geq2$.
		Assume that $0<\eps\leq\mu(P_0)/m$.
		Then at least one of the following holds.
		\begin{enumerate}[(1)]
			\item There exists $x\in X$ such that $\inj_X(x)\geq\eps/2$.
			\item $\Gamma$ contains a subgroup isomorphic to $\mathbb Z^2$.
			\item $\Gamma$ is infinite cyclic with a hyperbolic generator, and
			$X$ admits a finite normal cover $W\times S^1_\ell$,
			where $W$ is a proper, geodesically complete $\CAT(0)$ space and
			$0<\ell\leq m\eps$.
		\end{enumerate}
	\end{theorem}

	\begin{proof}
		Suppose that (1) and (2) both fail.
		By Theorem~\ref{thm:andreev-euclidean-topology}, $Y$ is homeomorphic
		to $\mathbb R^n$ with $n=\dim_{\mathrm{top}} Y\geq2$.
		By Proposition~\ref{prop:thin-quotient-dichotomy}(2), each nontrivial
		finitely generated subgroup of $\Gamma$ is cyclic, and its generator
		acts on the factor $W$ of $Y=W\times\mathbb R$ by a finite-order isometry.
		Thus every finitely generated subgroup of $\Gamma$ fixes a point in $W$
		by Proposition~\ref{prop:cat0-circumcenter}(2). As $Y$ is non-branching, so is $W$.
		Applying Lemma~\ref{lem:nonbranching-euclidean-topology} to the
		$\Gamma$-action on $W$, we obtain a common fixed point $w\in W$.
		Thus $\Gamma$ preserves the line $\{w\}\times\mathbb R$.
		Since $\Gamma$ acts freely and properly on this line by translations,
		$\Gamma\cong\mathbb Z$. Its generator is hyperbolic by
		Proposition~\ref{prop:thin-quotient-dichotomy}.
		
		Also, the nontrivial subgroup $H_\eps=\langle\alpha\rangle$ has finite index
		in $\Gamma\cong\mathbb Z$. Thus the normal cover $Y/H_\eps=W\times S^1_\ell$
		from Corollary~\ref{cor:short-torus-or-circle-cover} has finite degree,
		with $\ell=\tau(\alpha)\leq m\eps$.
	\end{proof}

	\begin{corollary}\label{cor:nonbranching-thin-vector-bundle}
		In the case (3) of Theorem~\ref{thm:nonbranching-thin-cyclic},
		$X$ is homeomorphic to the total space of a vector bundle over $S^1$.
	\end{corollary}
	
	\begin{proof}
		Write $\Gamma = \langle g \rangle$, and let $\langle g^d \rangle$ be the subgroup corresponding to the finite cover in Theorem~\ref{thm:nonbranching-thin-cyclic}(3). On $Y = W \times \mathbb{R}$, $g^d$ acts trivially on $W$ and by translation on $\mathbb{R}$.
		Since $g$ commutes with $g^d$, we have $g(w,t) = (u(w), t+c)$ for some isometry $u$ of $W$ with $u^d = \mathrm{id}$ and some $c \neq 0$.
		By Proposition~\ref{prop:cat0-circumcenter}(2), $u$ fixes a point $w_0 \in W$,
		and by Theorem~\ref{thm:berestovskii-directions}, the tangent cone $T_{w_0}W$ is Euclidean.
		Since every direction at $w_0$ gives rise to a unique geodesic ray, the logarithm map
		$L = \log_{w_0} \colon W \to T_{w_0}W$ maps each closed ball around $w_0$ bijectively
		onto the corresponding Euclidean ball; as $L$ is $1$-Lipschitz and closed balls in $W$
		are compact, $L$ is a homeomorphism.
		Finally, $u$ induces an orthogonal map $A$ on $T_{w_0}W$, and
		$L\circ u=A\circ L$. It follows that
		\begin{align}
			X\cong_{\mathrm{homeo}} (T_{w_0}W\times\mathbb R)/ \langle(v,t)\mapsto(Av,t+c)\rangle,
		\end{align}
		which is the total space of a vector bundle over
		$\mathbb R/c\mathbb Z\cong S^1$.
	\end{proof}

	\begin{corollary}[A short flat torus in the compact case]\label{cor:compact-short-flat-torus}
		Under the hypotheses of Theorem~\ref{thm:short-element-dichotomy}, suppose that $X$ is compact.
		Then $X$ admits an isometric immersion of a flat $2$-torus
		$(\mathbb T^2,g_T)$ whose intrinsic injectivity radius satisfies
		\[
		\inj(\mathbb T^2,g_T)\leq\frac{m^2\eps}{2}.
		\]
	\end{corollary}

	\begin{proof}
		In the first case of Theorem~\ref{thm:short-element-dichotomy}, the torus constructed in its proof has a
		nonzero lattice vector of length $\tau(g^m)\leq m^2\eps$, with $g\in S_\eps$.
		The injectivity radius of a flat torus is half the length of its shortest
		nonzero lattice vector, which gives the stated bound.

		In the second case the normal subgroup $H_\eps=\langle\alpha\rangle$ has infinite index,
		since $Y/H_\eps=W\times S^1_{\tau(\alpha)}$ is noncompact for $n\geq2$.
		Since $\Gamma$ acts properly and cocompactly on $Y$ by isometries, it is finitely
		generated and each of its elements is semisimple
		by \cite[Propositions~I.8.19 and~II.6.10(2)]{bridson2013metric}.
		By \cite[Theorem~II.7.1(5)]{bridson2013metric}, a finite-index subgroup of $\Gamma$
		splits as $H_\eps\times B$, with $B$ infinite and torsion-free.
		For any $b\in B\setminus\{e\}$, Theorem~\ref{t:flat-torus-theorem} applied to
		$\langle\alpha,b\rangle\cong\mathbb Z^2$ gives the required immersion with
		$\inj(\mathbb T^2,g_T)\leq\tau(\alpha)/2\leq m\eps/2$.
	\end{proof}

	\subsection{Abelian structure and collapsing geometry}\label{subsec:nonbranching-thin-quotients}
	
	In this subsection, we additionally assume that the $\CAT(0)$ space $Y$ is non-branching. This leads to {\it stable abelian structures}
	for collapsed quotients.

	First, we introduce the definition of abelian structure. The formulation of abelian structure in the compact and smooth setting is originally due to 	\cite{cao2001splittings}.

	\begin{definition}[Abelian structure]\label{def:abelian-structure}
		An \emph{abelian structure} on $X=Y/\Gamma$ is a conjugacy-invariant
		family $\mathcal{A}\subseteq\Gamma$ of hyperbolic elements
		with uniformly bounded translation lengths satisfying the following conditions:
		\begin{enumerate}[(1)]
			\item Each $\Min(\gamma)$, $\gamma \in\mathcal{A}$, has nonempty interior;
			\item $Y=\bigcup\limits_{\gamma \in\mathcal{A}}\Min(\gamma)$;
			\item For all $\gamma_1, \gamma_2\in\mathcal{A}$, if $\Min( \gamma_1 )\cap\Min( \gamma_2 )\ne\emptyset$, then $\gamma_1 \gamma_2 = \gamma_2 \gamma_1$.
		\end{enumerate}
		An abelian structure is called \emph{stable} if $\Min(\gamma^j)=\Min(\gamma)$
		for every $\gamma \in \mathcal{A}$ and every $j\geq1$.
	\end{definition}

	In the {\it smooth} nonpositively curved setting, the nonempty-interior condition
	implies stability by \cite[proposition 5.1]{cao2001splittings}.
	In our nonsmooth setting, the stability property follows from the non-branching property of the space. For this, we have the following lemma.

	\begin{lemma}\label{lem:nonbranching-minset-stability}
		Suppose that $Y$ is non-branching. If $\gamma\in\Gamma$ is a hyperbolic
		isometry of $Y$ with $\Int(\Min(\gamma))\neq \emptyset$, then
		$\Min(\gamma^j)=\Min(\gamma)$ and $C_\Gamma(\gamma^j)=C_\Gamma(\gamma)$ for every integer $j\geq1$.
	\end{lemma}
	
	\begin{proof}
		To begin with, one can directly check that $\Min(\gamma) \subseteq  \Min(\gamma^j)$ for any   $j \geq 1$.
		So the main part is to prove the converse direction.

		First, we will characterize the action of $\gamma$ on $\Min(\gamma^j)$ for any fixed $j\geq 1$. 
		Since $\gamma^j$ is a hyperbolic element in $\Gamma$,  
		the minimum set $\Min(\gamma^j)$ admits an isometric splitting 		\begin{align}
			\Min(\gamma^j)=D_j\times \dR.
		\end{align}	
		Moreover, $\gamma$
		preserves the splitting of $\Min(\gamma^j)$, and
		the restriction $\gamma|_{\Min(\gamma^j)}$ is determined by an isometry $h_j: D_j \to D_j$ and an $\dR$-translation $t \mapsto t + \tau(\gamma)$. Then for every point $(w, t) \in \Min(\gamma^j) = D_j \times \dR$, 
		\begin{align}
			\delta_{\gamma} ((w,t))^2 = d_Y ((w, t) , \gamma \cdot (w, t))^2 = d_{D_j} (h_j \cdot w, w)^2 +   (\tau(\gamma))^2. 	
		\end{align}
		Therefore, $(w, t) \in \Min (\gamma)$ if and only if $\delta_{\gamma} ((w,t)) = \tau(\gamma)$, or equivalently, $h_j$ fixes $w$.

		To complete the proof of $\Min(\gamma^j) \subseteq \Min(\gamma)$, let us consider 
		the isometry $\varphi  = (h_j,\Id_{\dR})$ of $\Min(\gamma^j)$. It suffices to prove that $\varphi (x) = x$ for any $x \in \Min(\gamma^j)$.
		First, for the minimum set $\Min(\gamma) = D \times \dR$, since the restriction 
		$\gamma|_D$
		acts as the identity, 
		the isometry $\varphi$ 
		fixes every point of $\Min( \gamma )$. 
		Therefore, for any $y\in\Int ( \Min(\gamma) ) \neq \emptyset$,  a sufficiently small ball $B_{\epsilon} (y)$ is contained in $\Int ( \Min(\gamma) )$, and thus $\varphi(q) = q$ for every $q \in  B_{\epsilon}(y)$.	  
		Let us denote by $\sigma:[0,1] \to Y$ the segment connecting  
		$y$ and $x$ such that $\sigma(0) = y$ and $\sigma(1) = x$. 
		Then $\varphi(\sigma|_{[0,\epsilon)}) = \sigma|_{[0,\epsilon)}$, and thus non-branching   
		property implies that $\varphi (\sigma) = \sigma$. In particular, $\varphi (x) = x$.
		Therefore, $\Min(\gamma^j)=
		\Min(\gamma)$.

		Next, we will prove that $C_\Gamma(\gamma) =  C_\Gamma(\gamma^j)$.
		The inclusion $C_\Gamma(\gamma)\subseteq C_\Gamma(\gamma^j)$ is immediate.
		For the converse direction, let $h \in C_\Gamma(\gamma^j)$ and let $x\in\Min(\gamma)$.
		Since $h$ preserves $\Min(\gamma^j)$ and $\Min(\gamma^j)=\Min(\gamma)$, 
		\begin{align}
			d ((\gamma h)\cdot x, h\cdot x)
			= d ( (h \gamma) \cdot x, h \cdot x) = \ell, \label{e:equal-distance}
		\end{align}
		where $\ell \equiv \tau (\gamma)$. On the other hand, the two points 
		$(\gamma h)\cdot x$ and  $(h \gamma)\cdot x$ both 
		lie on the segment 
		$\beta: [0, j \ell] \to Y$ with $\beta (0) = h\cdot x$ and $\beta (j\ell) = (\gamma^jh)\cdot x = (h \gamma^j)\cdot x$. Then \eqref{e:equal-distance} implies $(h \gamma)\cdot x=(\gamma h)\cdot x$. By assumption, the $\Gamma$-action is free, and thus $h \gamma = \gamma h$.
	\end{proof}
	
	In particular, every abelian structure on $X$ is stable if $Y$ is non-branching.

	\begin{theorem}\label{thm:nonbranching-abelian-structure}
		Let $Y$ be non-branching and $P_0$-packed.
		If $\inj_X(x)<\mu(P_0)/(2m)$ for every $x\in X=Y/\Gamma$,
		then $X$ admits a stable abelian structure.
	\end{theorem}
	
	\begin{proof}
		By Theorem~\ref{thm:andreev-euclidean-topology}, $Y$ is homeomorphic
		to a Euclidean space. Applying Theorem~\ref{thm:periodic-minset-cover} with
		$\eps=\mu(P_0)/m$ gives a locally finite cover of $Y$ by the minimum
		sets of all hyperbolic $g$ with $\tau(g)\leq\mu(P_0)$.
		Let $\mathcal A$ consist of those elements whose minimum sets have
		nonempty interior. Then $\mathcal A$ is conjugacy-invariant.
		By local finiteness, the minimum sets of elements in $\mathcal A$ still cover $Y$.
		Lemma~\ref{lem:nonbranching-minset-stability} gives
		$\Min(\gamma^j)=\Min(\gamma)$ for all $\gamma\in\mathcal{A}$ and $j\geq1$.
		
		To prove commutativity, let $p\in\Min(\gamma_1)\cap\Min(\gamma_2)$
		for $\gamma_1, \gamma_2 \in\mathcal{A}$.
		By the displacement bound $\delta_{\gamma_1}(p)\leq\mu(P_0)$ and $\delta_{\gamma_2}(p)\leq\mu(P_0)$, the group
		$\langle \gamma_1 , \gamma_2 \rangle\leq\Gamma_\mu(p)$ has a normal nilpotent subgroup
		$N$ of index at most $I(P_0)$.
		Since $(\gamma_1)^m$ and $(\gamma_2)^m$ are hyperbolic elements in the nilpotent group $N$, they
		are both contained in the center $Z(N)$; see
		\cite[lemma 7.4]{BGS}. Therefore, $(\gamma_1)^m  \cdot   (\gamma_2)^m = (\gamma_2)^m \cdot   (\gamma_1)^m$.  Applying Lemma~\ref{lem:nonbranching-minset-stability}
		first to $\gamma_1$ and then to $\gamma_2$, we obtain
		\begin{align}
			\gamma_2^m\in C_\Gamma(\gamma_1^m)=C_\Gamma(\gamma_1) \quad \text{and} \quad
			\gamma_1 \in C_\Gamma(\gamma_2^m)=C_\Gamma(\gamma_2).
		\end{align}
		Therefore, $\gamma_1 \gamma_2 = \gamma_2 \gamma_1$.
	\end{proof}

	\subsection{Applications to RCD spaces and smooth manifolds}\label{subsec:thick-point-applications}

	We prove the injectivity radius estimates and structural results stated in Section~\ref{sec:intro}.
	Let $(X,d,\fm)$ be a boundaryless $\RCD(K,N)\cap\CBA(0)$ space of
	essential dimension $n$, and equip $Y=\widetilde X$ with the lifted
	metric measure structure.
	Then $Y$ is a proper, geodesically complete $\RCD(K,N)\cap\CAT(0)$ space. By Theorems~\ref{thm:rcd-nonbranching} and~\ref{thm:andreev-euclidean-topology}, $Y$ is non-branching and hence homeomorphic to $\mathbb{R}^n$. Moreover, the deck group $\Gamma=\pi_1(X)$ acts freely and properly on $Y$, and Bishop--Gromov volume comparison implies that $Y$ is $P_0$-packed for some constant $P_0=P_0(K,N)$. Setting
	\begin{equation}
		i_0(K,N) := \frac{\mu(P_0)}{2m} > 0,
	\end{equation}
	it follows from Theorem~\ref{thm:nonbranching-abelian-structure} that if $\inj(x)<i_0(K,N)$ for all $x\in X$, then $X$ admits an abelian structure. This completes the proof of Theorem~\ref{thm:rcd-abelian-local-splitting}.
	
	In the $\RCD(K,N)$ case, the homeomorphism in Corollary~\ref{cor:nonbranching-thin-vector-bundle} improves to a diffeomorphism.
	
	\begin{corollary}\label{cor:thin-rcd-vector-bundle}
		Assume $n\geq 2$ and $\inj(x)<i_0(K,N)$ for all $x\in X$. If $\pi_1(X)$ contains no subgroup isomorphic to $\mathbb{Z}^2$, then $X$ is diffeomorphic to the total space of a rank-$(n-1)$ vector bundle over $S^1$.
	\end{corollary}
	
	\begin{proof}
		Theorem~\ref{thm:nonbranching-thin-cyclic} with $\eps=2i_0(K,N)$ shows that $\pi_1(X)=\langle\alpha\rangle\cong\mathbb{Z}$ for a hyperbolic isometry $\alpha$. The conclusion now follows from Proposition~\ref{prop:cyclic-rcd-vector-bundle}.
	\end{proof}
	
	We are now ready to prove Theorems~\ref{t:Heintze-Margulis} and \ref{thm:generalized-heintze-margulis}.
	
	\begin{proof}[Proof of Theorem~\ref{t:Heintze-Margulis}]
		Suppose that $\inj(x)<i_0(K,N)$ for every $x\in X$ and that $\pi_1(X)$ contains no subgroup isomorphic to $\mathbb Z^2$.
		By Theorem~\ref{thm:nonbranching-thin-cyclic} with $\eps=2i_0(K,N)$,
		$\pi_1(X)\cong\mathbb Z$ and $X$ has a finite normal cover isometric to $W\times S^1_\ell$.
		In particular, Corollary~\ref{cor:thin-rcd-vector-bundle}
		gives the asserted diffeomorphism.
	\end{proof}

	\begin{proof}[Proof of Theorem~\ref{thm:generalized-heintze-margulis}]
		Suppose $\inj(x)<i_0(K,N)$ for all $x\in X$, and set $\eps=2i_0(K,N)$.
		By Corollary~\ref{cor:short-torus-or-circle-cover}, $Y$ contains a Euclidean plane
		on which a deck transformation acts by a nonzero translation. Quotienting this plane
		by the translation yields an isometrically immersed flat cylinder in $X$, ruling out both (1) and (2).
		
		In case (3), equipped with the lifted smooth metric, $Y$ is a Hadamard manifold.
		Theorem~\ref{thm:periodic-minset-cover} then gives a locally finite cover of $Y$ by closed minimum sets
		$\Min(\gamma)=B_\gamma\times\mathbb R$.

		By local finiteness, the interiors of the minimum sets have dense union.
		Thus the lifted Ricci tensor is negative definite at some
		$p\in\Int_Y\Min(\gamma)$. The $\mathbb R$-factor gives a nonzero vector
		$T\in T_pY$ with $\Ric(T,T)=0$, a contradiction.

		Thus in each case there is a point $p\in X$ with $\catz(p)=\inj(p)\geq i_0(K,N)$.
		Since $T_pX=\mathbb R^n$ by Theorem~\ref{rcd-cba-reg}, Theorem~\ref{volumecompare}
		with $r=\min\{1,i_0(K,N)\}$ gives $\mathcal H^n(B_1(p))\geq v_0(K,N)>0$,
		using $2\leq n\leq N$.
	\end{proof}

	\begin{remark}\label{rem:heintze-margulis-noncompact}
		Theorem~\ref{thm:generalized-heintze-margulis}(3) extends the Heintze--Margulis type estimate
		of \cite[Corollary 0.7]{cao2001splittings} without assuming compactness.
	\end{remark}

	On a boundaryless $\RCD(K,N)\cap\CBA(0)$ space $X$, the Riemannian metric $g_X$ inducing $d$
	is locally Lipschitz in distance coordinates by Theorem~\ref{rcd-cba-reg}(4).
	In these coordinates, the flat immersions obtained from Corollaries~\ref{cor:short-torus-or-circle-cover}
	and~\ref{cor:compact-short-flat-torus} are $C^{1,1}_{\mathrm{loc}}$.

	\begin{corollary}[Flat immersions in nonpositively curved RCD spaces]
		\label{cor:rcd-flat-immersions}
		Let $(X,d,\fm)$ be a complete $\RCD(K,N)$ space of essential dimension
		$n\geq2$, whose metric structure is $\CBA(0)$ without boundary, and let
		$i_0=i_0(K,N)$ be as above. If $\inj(p)<i_0$ for every $p\in X$, there is a
		$C^{1,1}_{\mathrm{loc}}$ isometric immersion
		\begin{align}
			f:\mathbb R\times(\mathbb R/\ell\mathbb Z)\longrightarrow X
		\end{align}
		with $0<\ell\leq C i_0$, where $C=C(K,N)$.
		If $X$ is compact, there is also such an immersion
		$(\mathbb T^2,g_{\mathrm{flat}})\to X$ with $\inj(\mathbb T^2,g_{\mathrm{flat}})\leq C i_0$.
	\end{corollary}

	\begin{proof}
		With $\eps=2i_0$, Corollary~\ref{cor:short-torus-or-circle-cover} gives the cylinder immersion
		and Corollary~\ref{cor:compact-short-flat-torus} gives the torus immersion when $X$ is compact.
		We prove regularity for the cylinder immersion $f$. The same argument applies to the torus.

		Fix a sufficiently small distance coordinate subchart $\Phi:U\to\R^n$.
		By Lemma~\ref{l:axis-regularity}, there exists $C_U<\infty$ such that
		every unit-speed geodesic $c:I\to U$ satisfies
		\begin{equation}\label{eq:local-geodesic-variation}
			\|(\Phi\circ c)''\|_{L^\infty(I)}\le C_U.
		\end{equation}
		Choose a flat coordinate chart
		$\chi:V\to\Omega\subset\mathbb R^2$ on the cylinder such that
		$\Omega$ is a Euclidean ball, $f(V)\subset U$, and
		$f|_V$ is an isometric embedding.
		Set $\psi:=\Phi\circ f\circ\chi^{-1}: \Omega\to \Phi(U)$.
		Applying \eqref{eq:local-geodesic-variation} to the images of unit-speed straight segments in $\Omega$, and integrating twice implies that whenever $[z-h,z+h]\subset\Omega$,
		\begin{align}
			|\psi(z+h)+\psi(z-h)-2\psi(z)|\le C_U|h|^2.
		\end{align}
		Thus each component of $\psi$ is locally semiconvex and semiconcave.
		It follows that $f$ is a $C^{1,1}_{\mathrm{loc}}$ map.
	\end{proof}

	If the ambient Riemannian manifold is smooth, then these immersions are also smooth.

	\begin{corollary}[Flat immersions in nonpositively curved manifolds]
		\label{cor:smooth-flat-immersions}
		Let $(M^n,g)$ be a complete Riemannian manifold with $\sec_g\leq0$ and $n\geq2$,
		whose Riemannian universal cover is $P_0$-packed. Then there are positive constants
		$i_0=i_0(P_0)$ and $C=C(P_0)$ such that if $\inj_g(p)<i_0$ for every $p\in M$, then
		for some $0<\ell\leq C i_0$ there is a smooth isometric immersion
		\begin{align}
			f:\mathbb R\times(\mathbb R/\ell\mathbb Z)\longrightarrow M.
		\end{align}
		If $M$ is compact, there is also such an immersion
		$(\mathbb T^2,g_{\mathrm{flat}})\to M$ with $\inj(\mathbb T^2,g_{\mathrm{flat}})\leq C i_0$.
	\end{corollary}

	\begin{proof}
		Choose $i_0=\mu(P_0)/(2m)$.
		Applying Corollaries~\ref{cor:short-torus-or-circle-cover} and~\ref{cor:compact-short-flat-torus}
		to the Hadamard cover $Y=\widetilde M$ with $\eps=2i_0$ gives the isometric immersions.

		In either case, Proposition~\ref{prop:isometric-immersion} shows that the lift
		between the universal covers is an isometric embedding $F:\mathbb R^2\to Y$.
		By Rademacher's theorem, $F$ is differentiable at some $q\in\mathbb R^2$.
		For each $v\in\mathbb R^2$, the curve $t\mapsto F(q+tv)$ is the geodesic
		starting at $F(q)$ with initial velocity $dF_q(v)$. Thus
		\begin{align}
			F(q+v)=\exp_{F(q)}\!\bigl(dF_q(v)\bigr)\qquad(v\in\mathbb R^2).
		\end{align}
		The right-hand side is smooth in $v$, so $F$ and the induced immersion are smooth.
	\end{proof}

	\section{Applications of abelian structure}\label{sec:minimal-volume}
	
	In this section, we will exhibit two applications of the abelian structures constructed in Section \ref{sec:proof1.1}.
	In Section \ref{subsec:abelian-minimal-volume}, we use the cover associated with an abelian structure to establish  in Theorem \ref{thm:smooth-abelian-minvol} the vanishing of minimal volume for complete nonpositively curved Riemannian manifolds.
	In Section \ref{subsec:abelian-l2-betti}, we prove that the fundamental group of a complete $\CBA(0)$ space admitting an abelian structure has vanishing $L^2$-Betti numbers in all degrees; see Theorem \ref{thm:abelian-l2-betti}.

	\subsection{Minimal volume}\label{subsec:abelian-minimal-volume}
	
	Throughout this subsection, $(M^n,g)$ is a complete nonpositively curved
	Riemannian manifold admitting an abelian structure in the sense
	of Definition~\ref{def:abelian-structure}.
	In this setting, stability of the abelian structure follows from the nonempty-interior condition by
	Lemma~\ref{lem:nonbranching-minset-stability}.
	
	For a smooth manifold $M^n$, its {\it minimal volume} is defined by \begin{align}
		\MinVol( M^n ) \equiv 
		\inf\left\{
		\Vol_g (M^n):
		g \text{ is a complete   metric with} \ 
		|\sec_g|\leq 1
		\right\}.	
	\end{align}

	The main result of this subsection is as follows.
	
	\begin{theorem}[Vanishing minimal volume] \label{thm:smooth-abelian-minvol} If $(M^n,g)$ is a complete nonpositively curved Riemannian manifold that admits an abelian structure,  then $\MinVol(M^n)=0$.
	\end{theorem}

	Recall that Theorem \ref{thm:rcd-abelian-local-splitting} provides the existence of abelian structure on a complete smooth  nonpositively curved $\RCD (K, N)$ space that is sufficiently collapsed everywhere.  	
	Then the following corollary of Theorem \ref{thm:smooth-abelian-minvol} is immediate. 
	
	\begin{corollary}\label{c:RCD-vanishing-minimal-volume}
		Given $K\in\mathbb R$ and $N\geq n\geq2$, there exists $i_0=i_0(K,N)>0$ such that the following holds. Let $(M^n,g,\mathfrak m)$ be a complete smooth nonpositively curved $\mathrm{RCD}(K,N)$ space. If $\inj_g(p)<i_0$ for every $p\in M$, then $\MinVol(M^n)=0$.
	\end{corollary}

	The main feature of Theorem \ref{thm:smooth-abelian-minvol} and Corollary \ref{c:RCD-vanishing-minimal-volume} is that these results do not assume the {\it compactness} or {\it volume finiteness} of the underlying space.
	This is entirely new even for complete collapsed spaces 	that have bounded nonpositive curvature. 
	We prove the vanishing of minimal volume by constructing a continuous family of collapsing metrics, which relies on the existence of the abelian structure.

	As a comparison,
	the vanishing of minimal volume in the compact case follows from \cite[Theorems 0.4 and 0.5]{cao2001splittings}. 
	Their proof mainly follows from the construction of collapsing metrics in \cite{cheeger1986collapsing} for injective $F$-structures, the existence of which in the compact case was proved in 
	\cite[Theorems 0.4]{cao2001splittings}. 
	We observe that the abelian structure is sufficient for constructing a continuous family of collapsing metrics, and thus the construction is valid in the non-compact setting.

	In this section, we fix an abelian structure $\mathcal S$ on $M=Y/\Gamma$, where
	$\pi: Y \to M$ is the universal covering map and $\Gamma \equiv \pi_1(M)$. Let $L<\infty$ satisfy
	$\tau(\gamma)\leq L$ for all $\gamma\in\mathcal S$. Recall that, by the definition of abelian structure,  the minimum sets $\{\Min(\gamma):\gamma\in\mathcal S\}$
	gives a locally finite cover of $Y$.
	Below, we will also use $g$ for the lifted metric on $Y$.

	\subsubsection{Outline of the construction}

	Before the technical proof, here we outline the construction of the continuous family of collapsing metrics on $M = Y/\Gamma$. Let us start with a toy model and consider the product $N\times\dR$ with metric \begin{align}g=g_\perp+ds^2, \label{e:product-metric-g}\end{align} where $(N^{n-1},g_\perp)$ is a Riemannian manifold. For $t>0$, we define the normalization 
	\begin{align}
		\label{e:model-normalization}	h=g_\perp+e^{-12 n  t}ds^2 \quad \text{and} \quad  \widehat h=e^{10t}h. 
	\end{align}
	Then we have that
	\begin{align}\begin{split}
			\sec_{\widehat h} &= e^{-10t}\sec_h,\\
			d\vol_{\widehat h} &= e^{5 n  t}\,d\vol_h = e^{- n  t}\,d\vol_g,
		\end{split}
	\end{align}
	and thus both the curvature and the volume density of $\widehat{h}$ become arbitrarily small when the parameter $t$ is sufficiently large.

	In our actual case, the key point is to appropriately {\it scale down} the metric along the direction of the {\it flats} provided by the abelian structure $\mathcal{S}$. 
	To make this more precise, we will first show that $M$ can be covered by mutually disjoint {\it flat leaves}; see Lemma \ref{lem:minvol-compact-leaves}.   The replacement of the
	constant $t$ as in \eqref{e:model-normalization} will be given by a smooth $\Gamma$-invariant function $\lambda$ on the universal cover $Y=\widetilde M$ that is constant on each flat $F_p$ (and still denote the induced function on $M$ by $\lambda$). For any fixed integer $J\geq 1$, a main construction is due to Lemma~\ref{lem:minvol-basic-functions}, which enables us to choose such a function $\lambda$ that satisfies 
	$|\nabla^j\lambda|\leq C_J(n) \cdot \lambda^{j+1}$ for $1\leq j\leq J$.
	
	To determine the direction of scaling-down, on each minimum set $\Min(\gamma)$ for $\gamma\in\mathcal{S}$, we replace the coordinate vector field $\partial_s$ in \eqref{e:product-metric-g} by the parallel unit vector field
	$V_{\gamma}$ which is in the translation direction given by the element $\gamma$. In Lemma~\ref{lem:minvol-displacement-fields},  we will show that $\nabla V_\gamma$ and $V_\gamma(\lambda)$ vanish to all orders on $\Min(\gamma)$, and by Taylor's theorem, one can  control
	them in a neighborhood. To localize the scaling-down along the vector field $V_\gamma$, we take
	the smooth cutoff function  $f_{\gamma}$ from Lemma~\ref{lem:minvol-cutoff-estimates}:
	$f_\gamma = 1$ on $\Min(\gamma)$, while $V_{\gamma'} (f_\gamma)$ is
	small wherever $f_{\gamma},f_{\gamma'}>0$ for $\gamma, \gamma' \in \mathcal{S}$.
	
	To describe the scaling-down, we fix a  point $p\in Y$ and take $t \equiv \lambda(p)$. Since one can always find an element $\gamma \in \mathcal{S}$ such that $p\in\Min(\gamma)$,     
	scaling-down the metric along $V_\gamma(p)$ leads to the dilation of the volume
	density by $e^{-6nt}$. Moreover, the remaining vector fields cannot increase the volume density. For the rescaled metric $\widehat h=e^{10\lambda}h$, we thus obtain the bound
	$d\vol_{\widehat h}\leq e^{-n\lambda}\,d\vol_g$. We can choose the function $\lambda$ so that the total integral 
	$\int_M e^{-n\lambda}\,d\vol_g$ is arbitrarily small.

	Regarding the curvature, by   the conformal transformation  formula, we have
	\begin{equation}
		\bigl|\sec_{\widehat h}(\sigma)-e^{-10\lambda}\sec_h(\sigma)\bigr|
		\leq C_n e^{-10\lambda}\bigl(|\nabla_h^2\lambda|_h+|d\lambda|_h^2\bigr)
		\label{eq:minvol-conformal-curvature}
	\end{equation}
	for every two-plane $\sigma$.
	In the proof of Lemma~\ref{lem:minvol-metric-estimate}, we will  obtain the curvature bound
	\begin{equation*}
		|\operatorname{Rm}_h|_h+|\nabla_h^2\lambda|_h+|d\lambda|_h^2
		\leq P(t)e^{8t}
	\end{equation*}
	for a polynomial $P$ depending only on the dimension $n$; see \eqref{eq:minvol-metric-curvature}. Substituting this into
	\eqref{eq:minvol-conformal-curvature} gives $|\sec_{\widehat h}|\leq 1$ once
	$t$ is sufficiently large, as $P(t)e^{-2t}\to 0$.

	\bigskip

	In the following, we will make some technical preparations.

	\subsubsection{Flat leaves and displacement vector fields}
	
	For $p\in Y$, we denote
	\[
	\mathcal S_p \equiv \{\gamma\in\mathcal S:p\in\Min(\gamma)\},\qquad
	A_p \equiv \langle \mathcal S_p\rangle,\qquad r(p) \equiv \rank ( A_p ).
	\]
	The generators in $\mathcal S_p$ commute by Definition~\ref{def:abelian-structure},
	so $A_p\cong\mathbb Z^{r(p)}$. Therefore,
	\begin{align}
		p\in\bigcap_{\gamma\in\mathcal S_p}\Min(\gamma)=\Min(A_p).	
	\end{align}  By Theorem~\ref{t:flat-torus-theorem}, the minimum set $\Min(A_p)$ admits an isometric splitting
	\begin{align}
		\Min(A_p) \equiv Z_p\times\mathbb R^{r(p)},
	\end{align}
	where the group $A_p$ acts trivially on $Z_p$ and as a full lattice of translations on $\mathbb R^{r(p)}$.
	Thus the convex hull $F_p \equiv \operatorname{conv}_Y(A_p\cdot p)$ is a Euclidean $r(p)$-dimensional flat
	through $p$.
	The projection $\mathcal L_p \equiv \pi(F_p)$, under the universal cover $\pi: Y \to M$, is called a \emph{flat leaf}.
	We notice that the flat leaves give a cover of $M$, i.e., $M=\bigcup_{p\in Y}\mathcal L_p$.

	For any flat $F\subset Y$, we denote by
	$\Gamma_F \equiv \{\gamma\in\Gamma:\gamma F=F\}$   its stabilizer.
	For $p \in Y$, since the stabilizer $\Gamma_{F_p}$ acts freely and properly on the flat $F_p$ and contains
	the abelian lattice $A_p$, the quotient $F_p/\Gamma_{F_p}$ is a compact flat
	manifold. Therefore, the restriction $\pi|_{F_p}$ induces a natural immersion
	$F_p/\Gamma_{F_p}\to M$ with image $\mathcal L_p$.

	The next lemma shows that the flat leaves in the cover $M=\bigcup_{p\in Y}\mathcal L_p$ are mutually disjoint.

	\begin{lemma}\label{lem:minvol-compact-leaves}
		If $\mathcal L_p\cap\mathcal L_q\ne\varnothing$, then $\mathcal L_p=\mathcal L_q$.
		Moreover, each $\mathcal L_p$ is a compact embedded flat submanifold of $M$
		with intrinsic diameter at most $nL$.
	\end{lemma}
	
	\begin{proof}
		We first show that $\mathcal S_q=\mathcal S_p$ and $F_q=F_p$
		for every $q\in F_p$. The inclusion $\mathcal S_p\subseteq\mathcal S_q$ is immediate,
		since $F_p\subseteq\Min(\gamma)$ for every $\gamma\in\mathcal S_p$.
		Conversely, for any $\eta\in\mathcal S_q$, the abelian structure implies that $\eta$ commutes with $A_p$.
		Thus $\Min(\eta)\cap F_p$ is a closed convex $A_p$-invariant set containing $q$, and therefore contains $\operatorname{conv}_Y(A_p\cdot q)=F_p$.
		In particular, $p\in\Min(\eta)$, which proves
		$\mathcal S_q\subseteq\mathcal S_p$.
		Thus $\mathcal S_q=\mathcal S_p$, and consequently $F_q=F_p$.
		
		Conjugacy invariance of $\mathcal S$ gives $F_{\gamma p}=\gamma F_p$.
		Now suppose $\mathcal L_p\cap\mathcal L_q\ne\varnothing$.
		Choose $x\in F_p$ and $y\in F_q$ with $\pi(x)=\pi(y)$, and write $y=\gamma x$ for some $\gamma\in\Gamma$. Then
		\begin{align}
			F_q=F_y=F_{\gamma x}=\gamma F_x=\gamma F_p.
		\end{align}
		Taking projections gives $\mathcal L_q=\mathcal L_p$.
		When $q=p$, the same argument gives $\gamma\in\Gamma_{F_p}$,
		proving that the natural immersion $F_p/\Gamma_{F_p}\to M$ is injective.
		Since $F_p/\Gamma_{F_p}$ is compact, this immersion is an embedding with image $\mathcal L_p$.
		
		To bound the intrinsic diameter of $\mathcal L_p$, choose $r(p)$ elements
		of $\mathcal S_p$ with linearly independent translation vectors,
		each of length at most $L$.
		The parallelepiped spanned by these vectors projects onto $\mathcal L_p$
		and has diameter at most $r(p)L\le nL$.
	\end{proof}
	
	For a point $p \in Y$, a flat leaf $\mathcal L=\mathcal L_p$, and $\epsilon>0$, we take the $\epsilon$-tubular neighborhood $T_\epsilon(\mathcal L) \equiv \{x\in M:d(x,\mathcal L)<\epsilon\}$. We will show that 
	$T_\epsilon(\mathcal L)$ precisely consists of flat leaves.

	\begin{lemma}\label{lem:minvol-leaf-tubes}
		For each $\mathcal L$, there exists a number $\epsilon(\mathcal L)\in(0,1]$
		such that $d(\cdot,\mathcal L)$ is constant on every flat leaf
		intersecting $T_{\epsilon(\mathcal L)}(\mathcal L)$.
		In particular, $T_{\epsilon(\mathcal L)}(\mathcal L)$ is a union of flat leaves.
	\end{lemma}
	
	\begin{proof}
		Fix a flat leaf $\mathcal L=\mathcal L_p$, and set $F=F_p$.
		By the proof of Lemma~\ref{lem:minvol-compact-leaves},
		$\mathcal S_q=\mathcal S_p$ for every $q\in F$.
		Thus $F$ is disjoint from
		\begin{align}
			X_F:=\bigcup_{\gamma\in\mathcal S\setminus\mathcal S_p}\Min(\gamma).
		\end{align}
		Notice that the set $X_F$ is closed and $A_p$-invariant.
		Since $F/A_p$ is compact, $d(F,X_F)>0$. Any other lift of $\mathcal L$ has the form $\gamma F$ for some $\gamma\in\Gamma$.
		Conjugacy invariance of $\mathcal S$ gives $X_{\gamma F}=\gamma X_F$, so $d(F,X_F)$ is independent of the chosen lift $F$.
		
		Choose $\epsilon(\mathcal L)\in(0,1]$ smaller than both $d(F,X_F)$ and
		the normal injectivity radius of $\mathcal L$, and set
		$U_F:=\{y\in Y:d(y,F)<\epsilon(\mathcal L)\}$.
		The projection $\pi$ identifies $U_F/\Gamma_F$ with
		$T_{\epsilon(\mathcal L)}(\mathcal L)$. In particular,
		\begin{equation}\label{eq:minvol-tube-distance}
			d(\pi (y),\mathcal L)=d(y,F)\qquad(y\in U_F).
		\end{equation}
		
		Fix $z\in U_F$. Since $U_F\cap X_F=\varnothing$, we have
		$\mathcal S_z\subseteq\mathcal S_p$ and hence $A_z\leq A_p$.
		In particular, $A_z$ preserves $F$.
		The function $d(\cdot,F)|_{F_z}$ is convex and $A_z$-invariant.
		Since $F_z/A_z$ is compact, $d(\cdot,F)|_{F_z}$ is bounded,
		and therefore constant. It follows that $F_z\subseteq U_F$.
		
		By \eqref{eq:minvol-tube-distance}, $d(\cdot,\mathcal L)$ is constant on each leaf $\mathcal L_z$ with $z\in U_F$.
		By Lemma~\ref{lem:minvol-compact-leaves}, every flat leaf $\mathcal L_q$ with $\mathcal L_q\cap T_{\epsilon(\mathcal L)}(\mathcal L)\ne\varnothing$ coincides with
		one of these leaves, completing the proof.
	\end{proof}
	
	A function on $M = Y / \Gamma$ is called \emph{basic} if it is constant on every flat leaf. We use the same term for a function on the universal cover $Y$ that is constant on every flat $F_p$.

	\begin{lemma}\label{lem:minvol-basic-functions}
		Let $a:M\to[1,\infty)$ be continuous and let $J\geq1$ be an integer.
		Then there exists a smooth proper basic function $\lambda\geq a$ such that
		\[
		|\nabla^j\lambda|\leq C_J\lambda^{j+1},
		\qquad 1\leq j\leq J,
		\]
		where $C_J$ depends only on $J$ and $n$.
	\end{lemma}
	
	\begin{proof}
		Let $\beta\in C^\infty(\mathbb R,[0,1])$ be a cutoff function with $\beta=1$ on $(-\infty,1/4]$ and $\beta=0$ on $[1,\infty)$.
		For each flat leaf $\mathcal L$, take $\epsilon(\mathcal L)\in(0,1]$ smaller than the normal injectivity radius of $\mathcal L$ so that Lemma~\ref{lem:minvol-leaf-tubes} applies, and define
		\[
		\psi_{\mathcal L}(x):=\beta\bigl(d(x,\mathcal L)^2/\epsilon(\mathcal L)^2\bigr).
		\]
		Then $\psi_{\mathcal L}$ is smooth and basic, equals $1$ on $T_{\epsilon(\mathcal L)/2}(\mathcal L)$, and is supported in $\{x\in M:d(x,\mathcal L)\leq\epsilon(\mathcal L)\}$. In particular, $\operatorname{supp}\psi_{\mathcal L}$ is compact and has diameter at most $nL+2$ by Lemma~\ref{lem:minvol-compact-leaves} and $\epsilon(\mathcal L)\leq 1$.
		
		Fix $o\in M$. For each $k\geq 0$, cover the compact annulus
		\[
		\mathcal A_k:=\{x\in M:k\leq d(o,x)\leq k+1\}
		\]
		by finitely many tubes $T_{\epsilon(\mathcal L)/2}(\mathcal L)$ meeting $\mathcal A_k$, and let $\phi_k$ be the sum of the corresponding functions $\psi_{\mathcal L}$. Then $\phi_k\geq 1$ on $\mathcal A_k$. Since the support of each summand meets $\mathcal A_k$ and has diameter at most $nL+2$, any $\operatorname{supp}\phi_k$ intersecting $\bar B_R(o)$ must satisfy $k\leq R+nL+2$; hence the family $\{\phi_k\}$ is locally finite. Moreover, because the annuli $\mathcal A_k$ cover $M$, the sum $\sum_\ell\phi_\ell$ is everywhere positive, so
		\[
		\theta_k:=\frac{\phi_k}{\sum_\ell\phi_\ell}
		\]
		forms a locally finite smooth basic partition of unity with compact supports.
		
		Set $b(x) := \min\{a(x)^{-1}, (1+d(o,x))^{-1}\}$. Since $b$ is positive and continuous while each $\theta_k$ is compactly supported, we can pick constants $c_k > 0$ so that
		\[
		c_k \leq \inf_{\operatorname{supp}\theta_k} b
		\qquad\text{and}\qquad
		c_k \sup_M |\nabla^j\theta_k| \leq 2^{-k-1} \quad (1 \leq j \leq J).
		\]
		The function $u := \sum_k c_k\theta_k$ is then smooth and basic, with $0 < u \leq b \leq 1$ and $|\nabla^j u| \leq 1$ for all $1 \leq j \leq J$.
		Put $\lambda:=u^{-1}$. Then $\lambda$ is smooth and basic, and
		\[
		\lambda(x)\geq\max\{a(x),1+d(o,x)\},
		\]
		so $\lambda$ is proper. Finally, since $|\nabla^j u|\leq 1$ and $\lambda\geq 1$, differentiating $\lambda=u^{-1}$ gives $|\nabla^j\lambda|\leq C_J\lambda^{j+1}$ for all $1\leq j\leq J$.
	\end{proof}
	
	For $\gamma\in\mathcal S$ and $p\in Y$, we define the displacement vector fields:
	\begin{align}
		V_\gamma(p) \equiv \frac{\exp_p^{-1}(\gamma p)}{\tau(\gamma)},
		\qquad
		V_\gamma^-(p) \equiv \frac{\exp_p^{-1}(\gamma^{-1}p)}{\tau(\gamma)},	
	\end{align}
	where $\tau(\gamma)$ is the translation length of $\gamma$.
	The vector fields $V_\gamma$ are smooth, with $\alpha_*V_\gamma = V_{\alpha\gamma\alpha^{-1}}$ for $\alpha\in\Gamma$ and $|V_\gamma|=1$ on $\Min(\gamma)$. Let $b_\gamma(\cdot) := d(\cdot,\Min(\gamma))$ denote the distance to the minimum set $\Min(\gamma)\subset Y$.
	
	\begin{lemma}\label{lem:minvol-displacement-fields}
		Let $\gamma\in\mathcal S$. For any smooth basic function $u$ on $Y$, the fields $\nabla V_\gamma$, $V_\gamma+V_\gamma^-$, and $V_\gamma u$ vanish to all orders on $\Min(\gamma)$. Moreover, if $\delta\in\mathcal S$ commutes with $\gamma$, then
		$|V_\delta b_\gamma|\leq|V_\delta+V_\delta^-|$ almost everywhere on $Y$.
	\end{lemma}
	
	\begin{proof}
		On $\Min(\gamma)$, $V_\gamma$ is tangent to the axes of $\gamma$ and satisfies $V_\gamma^- = -V_\gamma$. By the splitting in Theorem~\ref{hyperbolic}(3), we also have $V_\gamma u = 0$ on $\Min(\gamma)$ and $\nabla V_\gamma = 0$ on $\Int\Min(\gamma)$. Consequently, $\nabla V_\gamma$, $V_\gamma + V_\gamma^-$, and $V_\gamma u$ vanish together with all their covariant derivatives on $\Int\Min(\gamma)$. Since $\Min(\gamma)$ is closed and convex with nonempty interior, we have $\Min(\gamma) = \overline{\Int\Min(\gamma)}$, so by smoothness they vanish on all of $\Min(\gamma)$.
		
		If $\gamma$ and $\delta$ commute, then $\delta$ preserves $\Min(\gamma)$,
		so $b_\gamma(\delta^{\pm1}p)=b_\gamma(p)$.
		Since $b_\gamma$ is $1$-Lipschitz, it is differentiable almost everywhere
		with $|db_\gamma|\leq1$.
		At such points, convexity along the segments from $p$ to $\delta^{\pm1}p$
		gives $db_\gamma(V_\delta)\leq0$ and $db_\gamma(V_\delta^-)\leq0$. Thus
		\begin{align}
			0\geq db_\gamma(V_\delta)
			\geq db_\gamma(V_\delta+V_\delta^-)
			\geq-|V_\delta+V_\delta^-|,
		\end{align}
		which implies $|V_\delta (b_\gamma) |\leq|V_\delta+V_\delta^-|$ almost everywhere on $Y$.
	\end{proof}

	The technical lemma below   provides refined estimates on the smooth basic function $\lambda$ and the displacement vector field $V_{\gamma}$.

	\begin{lemma}\label{lem:minvol-cutoff-estimates}\label{lem:minvol-directional-cutoff-estimates}
		Let $a:M\to[1,\infty)$ be continuous.
		Then there exist a smooth proper basic function $\lambda\geq a$ and
		smooth functions $f_\gamma:Y\to[0,1]$, $\gamma\in\mathcal S$, with the
		following properties. We identify $\lambda$ with its lift to $Y$.
		\begin{enumerate}[(1)]
			\item The function $\lambda$ satisfies
			\[
			|d\lambda|+|\nabla^2\lambda|\leq e^\lambda,
			\qquad |\operatorname{Rm}_g|\leq\lambda.
			\]
			
			\item The family $\{f_\gamma\}$ is locally finite, with
			$f_\gamma\equiv 1$ on $\Min(\gamma)$. Moreover, for any $\alpha\in\Gamma$ and $\gamma\in\mathcal S$,
			$f_{\alpha\gamma\alpha^{-1}}\circ\alpha=f_\gamma$.
			
			\item For every $p\in Y$, let
			$I(p):=\{\gamma\in\mathcal S:f_\gamma(p)>0\}$. Then $1\leq |I(p)|\leq\lambda(p)$, and
			\[
			|V_\gamma(p)|\leq\lambda(p), \quad \forall\gamma\in I(p).
			\]
			
			\item For every $p\in Y$ and $\gamma\in\mathcal S$,
			\[
			|\nabla^j f_\gamma|(p)\leq e^{(j+1)\lambda(p)},
			\qquad j=1,2.
			\]
			Moreover, if $f_\gamma(p)=0$, then $df_\gamma(p)=\nabla^2f_\gamma(p)=0$.
			
			\item At every $p\in Y$, we have
			\[
			|\nabla V_\delta|+|\nabla^2V_\delta|+|V_\delta\lambda|+|d(V_\delta\lambda)|
			+|V_\delta f_\gamma|+|d(V_\delta f_\gamma)|\leq e^{-A_0\cdot \lambda(p)}
			\]
			for all $\gamma,\delta\in I(p)$.
		\end{enumerate}
		Here $A_0=A_0(n)$ is a sufficiently large constant to be chosen in the proof of
		Lemma~\ref{lem:minvol-metric-estimate}.

	\end{lemma}
	
	\begin{proof}
		Fix an integer $J>2A_0+16$ and a sufficiently large constant
		$\lambda_0$, depending only on $n$ and $J$.
		We first choose a continuous function $H_0:M\to[1,\infty)$ such that,
		for every $p\in Y$:
		\begin{enumerate}[(a)]
			\item At most $H_0(\pi(p))$ elements $\gamma\in\mathcal S$ satisfy
			$\Min(\gamma)\cap B_1(p)\ne\varnothing$.
			For each such $\gamma$ and $0\leq j\leq J+2$,
			$|\nabla^jV_\gamma|+|\nabla^jV_\gamma^-|\leq H_0(\pi(p))$ on $B_1(p)$.
			
			\item We have $|\operatorname{Rm}_g|\leq H_0(\pi(p))$ on $B_1(p)$.
			The function $(y,z)\mapsto d(y,z)^2$ satisfies
			$|\nabla^j(d^2)|\leq H_0(\pi(p))$ on $B_1(p)\times B_1(p)$ for $1\leq j\leq3$.
			
			\item The elements $\gamma\in\mathcal S$ whose minimum sets meet
			$B_{H_0(\pi(p))^{-1}}(p)$ commute.
		\end{enumerate}
		By smoothness and the local finiteness of $\{\Min(\gamma)\}_{\gamma\in\mathcal S}$, the bounds in (a) and (b) can be chosen uniformly near each point.
		For (c), fix $p\in Y$ and choose $\epsilon>0$ so that $B_{2\epsilon}(p)$ meets only minimum sets containing $p$.
		For every $q\in B_\epsilon(p)$, the elements whose minimum sets
		meet $B_\epsilon(q)$ therefore commute, so $H_0(\pi(q))\geq\epsilon^{-1}$ ensures (c). These local bounds can be chosen $\Gamma$-invariant, and a partition of unity on $M$ yields $H_0$.
		
		Lemma~\ref{lem:minvol-basic-functions} provides a smooth proper basic
		function $\lambda$ with
		\begin{equation}\label{eq:minvol-scale}
			\lambda\geq\max\{a,2H_0+\lambda_0\},\qquad
			|\nabla^j\lambda|\leq C_J\lambda^{j+1}
			\quad(1\leq j\leq J+2).
		\end{equation}
		By (b), $|\operatorname{Rm}_g|\leq\lambda$. For $\lambda_0$ sufficiently large,
		$|d\lambda|+|\nabla^2\lambda|\leq e^\lambda$, proving (1).
		
		We next prove (2) and (3).
		Set $\rho=e^{-\lambda}$. Fix $p\in Y$ and write
		$t=\lambda(p)$ and $r=e^{-t}$.
		Take $\lambda_0$ sufficiently large that
		$20C_J(t+1)^2e^{-t}<1/10$ for all $t\geq\lambda_0$.
		Then, for every $z\in B_{20r}(p)$, the bound $|d\lambda|\leq C_J\lambda^2$ implies
		\begin{equation}\label{eq:minvol-scale-variation}
			|\lambda(z)-\lambda(p)|\leq\tfrac1{10}.
		\end{equation}
		
		Choose $\chi\in C^\infty(\mathbb R,[0,1])$ equal to $1$ on
		$(-\infty,1]$ and to $0$ on $[2,\infty)$, and choose
		$\psi\in C_c^\infty(\mathbb R,[0,1])$ positive on $[0,1)$ and zero
		on $[1,\infty)$. Set $\sigma=\rho/8$ and define
		\begin{equation}\label{eq:minvol-cutoffs}
			\begin{split}
				w_\gamma&=\chi(b_\gamma/\rho),\qquad
				K(y,z)=\frac{\psi(d(y,z)^2/\sigma(y)^2)}{Z(y)},\\
				Z(y)&=\int_Y\psi(d(y,z)^2/\sigma(y)^2)\,d\vol_g(z),\qquad
				f_\gamma(y)=\int_YK(y,z)w_\gamma(z)\,d\vol_g(z).
			\end{split}
		\end{equation}
		The functions $f_\gamma$ are smooth and satisfy
		$f_{\alpha\gamma\alpha^{-1}}\circ\alpha=f_\gamma$ for $\alpha\in\Gamma$.
		If $x\in\Min(\gamma)$ and $d(x,z)<\sigma(x)$, then
		\eqref{eq:minvol-scale-variation}, applied with $p$ replaced by $x$, gives
		\begin{align}
			b_\gamma(z)<\sigma(x)<e^{-1/10}\rho(x)\leq \rho(z).
		\end{align}
		Thus $f_\gamma\equiv 1$ on $\Min(\gamma)$.
		
		If $f_\gamma(p)>0$, there is $z\in B_{\sigma(p)}(p)$ with
		$b_\gamma(z)<2\rho(z)$. By \eqref{eq:minvol-scale-variation},
		\begin{align}
			b_\gamma(p)\leq d(p,z)+b_\gamma(z)
			<r/8 +2e^{1/10}r<3r.
		\end{align}
		If $f_\gamma(q)>0$ for some $q\in B_r(p)$, the same estimate
		at $q$ yields
		\begin{align}
			b_\gamma(p)\leq d(p,q)+b_\gamma(q)
			<r+3\rho(q)\leq(1+3e^{1/10})r<6r.
		\end{align}
		By (a) and (c), at most $\lambda(p)$ elements $\gamma\in\mathcal S$
		have minimum sets meeting $B_{6r}(p)$, and these elements commute.
		Thus $\{f_\gamma\}$ is locally finite.
		Since the minimum sets cover $Y$, we have $I(p)\ne\emptyset$.
		Condition (a) also gives $|V_\gamma(p)|\leq\lambda(p)$ for
		$\gamma\in I(p)$. This proves (2) and (3).
		
		To prove (4), fix $y\in B_r(p)$. Since $\psi$ and all its derivatives vanish on $[1,\infty)$, we only need to consider $d(y,z)\leq \sigma(y)$, where $|d_y(d(y,z)^2)|=2d(y,z)\leq 2\sigma(y)$. Together with (b) and \eqref{eq:minvol-scale}--\eqref{eq:minvol-scale-variation}, the chain rule gives
		\[
		\bigl|\nabla_y^j\psi\bigl(d(y,z)^2/\sigma(y)^2\bigr)\bigr|
		\leq P(t)\sigma(y)^{-j}, \qquad 1\leq j\leq 3,
		\]
		for a polynomial $P$ depending only on $n$ and $J$. Since $-t\leq\sec_g\leq0$ on $B_{\sigma(y)}(y)$ and $t\sigma(y)^2\leq1$ by \eqref{eq:minvol-scale-variation}, volume comparison on $Y$ gives $c_n\sigma(y)^n\leq Z(y)\leq C_n\sigma(y)^n$.
		Differentiating $Z$ and $K$ and using $0\leq w_\gamma\leq 1$, we get
		\[
		|\nabla^j f_\gamma|(y)
		\leq \int_Y |\nabla_y^j K(y,z)|\,d\vol_g(z)
		\leq P(t)\sigma(y)^{-j}, \qquad 1\leq j\leq 3,
		\]
		for a possibly larger polynomial $P$. Taking $y=p$ gives the derivative bounds in (4) for $\lambda_0$ large enough.
		
		Now suppose $f_\gamma(p)=0$. Since $w_\gamma\geq 0$ and $K(p,z)>0$ on $B_{\sigma(p)}(p)$, we must have $w_\gamma=0$ almost everywhere on this ball. On the other hand, whenever $d(p,z)\geq \sigma(p)$, all $y$-derivatives of $K(y,z)$ vanish at $y=p$. Differentiating under the integral sign therefore gives $df_\gamma(p)=\nabla^2 f_\gamma(p)=0$.
		
		For (5), we first estimate the fields $V_\delta$.
		If $\Min(\delta)\cap B_{6r}(p)\neq\varnothing$, then on $B_{4r}(p)$,
		\begin{equation}\label{eq:minvol-taylor-bounds}
			|\nabla V_\delta|+|\nabla^2V_\delta|+|V_\delta+V_\delta^-|
			+|V_\delta\lambda|+|d(V_\delta\lambda)|
			\leq e^{-(J-1)t}.
		\end{equation}
		Indeed, these tensors vanish to infinite order on $\Min(\delta)$ by
		Lemma~\ref{lem:minvol-displacement-fields}.
		The segment from the nearest point in $\Min(\delta)$ to
		$y\in B_{4r}(p)$ has length at most $10r$ and lies in $B_{14r}(p)$.
		By the choice of $H_0$ and
		\eqref{eq:minvol-scale}--\eqref{eq:minvol-scale-variation},
		the $J$th derivatives of the tensors along this segment are bounded
		by $C_Jt^{J+4}$. Taylor's formula in a parallel frame bounds their
		sum by $C_J(10r)^Jt^{J+4}/J!\leq e^{-(J-1)t}$.
		
		Fix $\gamma,\delta\in I(p)$ and write
		$V=V_\delta$, $w=w_\gamma$ and $f=f_\gamma$.
		For $y\in B_r(p)$, integration by parts for the locally Lipschitz
		function $w$ gives
		\begin{equation}\label{eq:minvol-kernel-derivative}
			\begin{split}
				Vf(y)={}&\int_Y(V_y+V_z)K(y,z)w(z)\,d\vol_g(z)\\
				&+\int_YK(y,z)\bigl(Vw+(\operatorname{div}V)w\bigr)(z)
				\,d\vol_g(z).
			\end{split}
		\end{equation}
		The integrals involve only $z\in B_{\sigma(y)}(y)\subset B_{2r}(p)$,
		where \eqref{eq:minvol-taylor-bounds} applies.
		For the geodesic $c:[0,1]\to Y$ from $y$ to $z$, first variation gives
		\begin{align}
			(V_y+V_z)d(y,z)^2
			=2\int_0^1\langle\nabla_{\dot c}V,\dot c\rangle\,ds.
		\end{align}
		Together with $V(\sigma^{-2})=2\sigma^{-2}V\lambda$, this bounds
		$(V_y+V_z)\psi(d(y,z)^2/\sigma(y)^2)$ by
		$Ce^{-(J-1)t}$.
		Applying the same integration by parts to $Z$, we obtain
		\begin{align}
			\frac{|VZ|}{Z}\leq P(t)e^{-(J-1)t}.
		\end{align}
		Thus the first integral in \eqref{eq:minvol-kernel-derivative}
		is bounded by $P(t)e^{-(J-1)t}$.
		For the second integral, we use the identity
		\begin{align}
			Vw=\chi'(b_\gamma/\rho)
			\bigl(\rho^{-1}Vb_\gamma+(b_\gamma/\rho)V\lambda\bigr),
		\end{align}
		which holds almost everywhere.
		Since $\gamma$ and $\delta$ commute,
		$|Vb_\gamma|\leq|V+V_\delta^-|$
		by Lemma~\ref{lem:minvol-displacement-fields}.
		Using \eqref{eq:minvol-taylor-bounds} and the bound
		$b_\gamma/\rho\leq2$ wherever $\chi'(b_\gamma/\rho)\ne0$, we obtain
		\begin{equation}\label{eq:minvol-directional-cutoff}
			|Vf|\leq e^{-(J-3)t}\qquad\text{on }B_r(p).
		\end{equation}
		
		Put $G=Vf$. Using the derivative bounds above, we estimate
		\begin{align}
			|\nabla^2G|\leq|\nabla^2V|\,|df|
			+2|\nabla V|\,|\nabla^2f|+|V|\,|\nabla^3f|
			\leq e^{5t}\qquad\text{on }B_r(p).
		\end{align}
		Taylor's formula along unit-speed geodesics from $p$, with
		$s_0=e^{-Jt/2}\leq r$, gives
		\begin{equation}\label{eq:minvol-directional-cutoff-gradient}
			|dG|(p)\leq\frac{2\sup_{B_r(p)}|G|}{s_0}
			+\frac{s_0}{2}\sup_{B_r(p)}|\nabla^2G|
			\leq3e^{-(J/2-5)t}.
		\end{equation}
		Since $J>2A_0+16$, \eqref{eq:minvol-taylor-bounds},
		\eqref{eq:minvol-directional-cutoff} and \eqref{eq:minvol-directional-cutoff-gradient}
		prove (5) after increasing $\lambda_0$.
	\end{proof}

	\subsubsection{Construction of the collapsing metrics}
	
	Based on the above preparations, we are now ready to construct a continuous family of collapsing metrics. 
	
	\medskip

	Using $\lambda$ and the cutoffs $f_\gamma$ from Lemma~\ref{lem:minvol-cutoff-estimates}, we define
	\begin{equation}\label{eq:minvol-direct-metrics}
		h^{-1} = g^{-1} + \sum_{\gamma\in\mathcal S}
		(e^{12n\lambda f_\gamma}-1)V_\gamma\otimes V_\gamma,
		\qquad \widehat h = e^{10\lambda}h.
	\end{equation}
	Both $h$ and $\widehat h$ are smooth, $\Gamma$-invariant metrics on $Y$, and hence descend to $M$.
	
	Below, unmarked norms and covariant derivatives are taken with respect to $g$, and curvature tensors are of type $(1,3)$. Throughout, $C$ denotes a constant and $P$ a polynomial with nonnegative coefficients; both depend only on $n$ and may change from line to line.

	\begin{lemma}\label{lem:minvol-metric-estimate}
		There exists a constant $a_0=a_0(n)\geq1$, such that
		if $\lambda\geq a_0$, then $\widehat h$ is complete and satisfies
		\[
		|\sec_{\widehat h}|\leq1,\qquad d\vol_{\widehat h}\leq e^{-n\lambda}\,d\vol_g.
		\]
	\end{lemma}
	
	\begin{proof}
		Fix $p\in Y$ and write $t=\lambda(p)$.
		All computations below are at $p$.
		By Lemma~\ref{lem:minvol-cutoff-estimates}(4), $f_\gamma$ with $\gamma\notin I(p)$
		and their first two covariant derivatives vanish at $p$.
		Enumerate $I(p)=\{\gamma_1,\ldots,\gamma_m\}$ and put
		$X_i=V_{\gamma_i}$, $\varphi_i=6n\lambda f_{\gamma_i}$ and
		$\mu_i=e^{2\varphi_i}-1$.
		We may therefore use
		\begin{align}
			A=I+\sum_{i=1}^m\mu_iX_i\otimes X_i^\flat,
			\qquad h=g(A^{-1}\cdot,\cdot).
		\end{align}
		
		For $a_0$ sufficiently large, Lemma~\ref{lem:minvol-cutoff-estimates}
		and the definition of $\varphi_i$ give
		\begin{align}\label{eq:minvol-metric-input-bounds}
			\begin{gathered}
				m\leq t,\qquad |X_i|\leq t,\qquad
				|\operatorname{Rm}_g|\leq t,\qquad 0\leq\varphi_i\leq6nt,\\
				|d\varphi_i|+|\nabla^2\varphi_i|\leq e^{4t},\\
				|\nabla X_i|+|\nabla^2X_i|+|X_j\varphi_i|
				+|d(X_j\varphi_i)|\leq e^{-(A_0-3)t}.
			\end{gathered}
		\end{align}
		The last two bounds also hold with $\varphi_i$ replaced by $\lambda$.
		The inequalities $I\leq A\leq(1+t^3e^{12nt})I$ and
		$(1+\mu_i)X_i\otimes X_i^\flat\leq(1+t^2)A$ imply
		\begin{align}\label{eq:minvol-metric-norm-comparison}
			|v|\leq P(t)e^{6nt}|v|_h,\qquad
			(1+\mu_i)|A^{-1/2}X_i|^2\leq1+t^2.
		\end{align}
		In a dual $g$-orthonormal frame, $h^{-1}$ has matrix $A$.
		Thus, for a covector $\alpha:T_pY\to\dR$ and a symmetric bilinear form
		$\beta:T_pY\times T_pY\to\dR$,
		\begin{align}\label{eq:minvol-dual-norms}
			\begin{aligned}
				|\alpha|_h^2&=|\alpha|^2+\sum_i\mu_i\alpha(X_i)^2,\\
				|\beta|_h&\leq|\beta|+P(t)e^{12nt}\max_i|\beta(X_i,\cdot)|.
			\end{aligned}
		\end{align}
		The identity
		$\nabla^2\varphi_i(X_j,\cdot)
		=d(X_j\varphi_i)-d\varphi_i\circ\nabla X_j$
		also holds with $\varphi_i$ replaced by $\lambda$.
		For $A_0$ sufficiently large,
		\eqref{eq:minvol-metric-input-bounds} and \eqref{eq:minvol-dual-norms} imply
		\begin{align}\label{eq:minvol-weight-derivatives}
			|d\varphi_i|_h+|\nabla^2\varphi_i|_h
			+|d\lambda|_h+|\nabla^2\lambda|_h\leq P(t)e^{4t}.
		\end{align}
		
		The coefficients satisfy
		\begin{align}
			\begin{aligned}
				d\mu_i&=2(1+\mu_i)\,d\varphi_i,\\
				\nabla^2\mu_i&=2(1+\mu_i)
				\bigl(\nabla^2\varphi_i+2\,d\varphi_i\otimes d\varphi_i\bigr).
			\end{aligned}
		\end{align}
		For $j=1,2$, take $|v_1|_h,\ldots,|v_j|_h\leq1$ and consider
		$A^{-1/2}(\nabla^jA)(v_1,\ldots,v_j)A^{-1/2}$.
		Terms with all derivatives on $\mu_i$ are controlled by
		\eqref{eq:minvol-metric-norm-comparison} and \eqref{eq:minvol-weight-derivatives}.
		Every other term contains a derivative of $X_i$ and is bounded by
		$P(t)e^{(C-A_0)t}$, using \eqref{eq:minvol-metric-input-bounds}.
		Increasing $A_0$ if necessary, we obtain
		\begin{align}\label{eq:minvol-normalized-A-derivatives}
			\bigl|A^{-1/2}(\nabla^jA)(v_1,\ldots,v_j)A^{-1/2}\bigr|
			\leq P(t)e^{4jt}.
		\end{align}
		Differentiating $A^{-1}A=I$ once and twice, and using
		\eqref{eq:minvol-normalized-A-derivatives} together with $h=g(A^{-1}\cdot,\cdot)$, we get
		\begin{align}\label{eq:minvol-metric-derivatives}
			|\nabla h|_h\leq P(t)e^{4t},\qquad
			|\nabla^2h|_h\leq P(t)e^{8t}.
		\end{align}
		
		From the identity
		\begin{align}
			\operatorname{Rm}_g(u,v)X_i=\nabla^2_{u,v}X_i-\nabla^2_{v,u}X_i,
		\end{align}
		together with the symmetries of $\operatorname{Rm}_g$ and
		\eqref{eq:minvol-metric-input-bounds}, it follows that
		\begin{align}\label{eq:minvol-curvature-directions}
			|\operatorname{Rm}_g(u,v)X_i|+|\operatorname{Rm}_g(X_i,u)v|
			\leq4e^{-(A_0-3)t}|u||v|.
		\end{align}
		Let $e_1,\ldots,e_n$ be a $g$-orthonormal basis at $p$.
		Using $h\leq g$ and $h^{-1}=g^{-1}+\sum_i\mu_iX_i\otimes X_i$, we obtain
		\begin{align}
			\begin{aligned}
				|\operatorname{Rm}_g|_h^2 -|\operatorname{Rm}_g|^2 \leq
				&\sum_i\mu_i\sum_{a,b}
				\bigl(2|\operatorname{Rm}_g(X_i,e_a)e_b|^2
				+|\operatorname{Rm}_g(e_a,e_b)X_i|^2\bigr)\\
				&+\sum_{i,j}\mu_i\mu_j\sum_a
				\bigl(|\operatorname{Rm}_g(X_i,X_j)e_a|^2
				+2|\operatorname{Rm}_g(X_i,e_a)X_j|^2\bigr)\\
				&+\sum_{i,j,\ell}\mu_i\mu_j\mu_\ell
				|\operatorname{Rm}_g(X_i,X_j)X_\ell|^2.
			\end{aligned}
		\end{align}
		Using \eqref{eq:minvol-metric-input-bounds} and \eqref{eq:minvol-curvature-directions}, we obtain
		\begin{align}\label{eq:minvol-background-curvature}
			|\operatorname{Rm}_g|_h^2
			\leq t^2+P(t)e^{(C-2A_0)t}\leq P(t).
		\end{align}
		Using the connection and curvature formulas together with
		\eqref{eq:minvol-metric-derivatives} and \eqref{eq:minvol-background-curvature}, we find
		\begin{align}\label{eq:minvol-metric-curvature}
			|\operatorname{Rm}_h|_h
			\leq|\operatorname{Rm}_g|_h
			+c_n\bigl(|\nabla^2h|_h+|\nabla h|_h^2\bigr)
			\leq P(t)e^{8t}.
		\end{align}
		
		The connection formula, together with \eqref{eq:minvol-weight-derivatives}
		and \eqref{eq:minvol-metric-derivatives}, gives
		\begin{align}\label{eq:minvol-scale-hessian}
			|\nabla_h^2\lambda|_h
			\leq|\nabla^2\lambda|_h+c_n|d\lambda|_h|\nabla h|_h
			\leq P(t)e^{8t}.
		\end{align}
		
		The conformal curvature formula, \eqref{eq:minvol-weight-derivatives} and
		\eqref{eq:minvol-metric-curvature}--\eqref{eq:minvol-scale-hessian} yield
		\begin{equation}\label{eq:minvol-metric-bounds}
			\begin{aligned}
				|\sec_{\widehat h}|&\leq C_ne^{-10t}
				\bigl(|\operatorname{Rm}_h|_h+|\nabla_h^2\lambda|_h+|d\lambda|_h^2\bigr)\\
				&\leq P(t)e^{-2t}\leq1,
			\end{aligned}
		\end{equation}
		for $a_0$ sufficiently large.
		By \eqref{eq:minvol-weight-derivatives},
		$|d\lambda|_{\widehat h}=e^{-5t}|d\lambda|_h\leq P(t)e^{-t}\leq1$
		after increasing $a_0$ if necessary.
		Since $\lambda$ is proper on $M$, closed $\widehat h$-balls lie in compact
		sublevel sets of $\lambda$, and $\widehat h$ is complete.
		
		Choose $i$ with $p\in\Min(\gamma_i)$.
		Then $f_{\gamma_i}(p)=1$ and $|X_i(p)|=1$, so
		\begin{align}
			\det A\geq\det(I+\mu_iX_i\otimes X_i^\flat)
			=1+\mu_i|X_i|^2=e^{12nt}.
		\end{align}
		It follows that $d\vol_{\widehat h}=e^{5nt}(\det A)^{-1/2}\,d\vol_g\leq e^{-nt}\,d\vol_g$.
	\end{proof}
	
	\begin{proof}[Proof of Theorem~\ref{thm:smooth-abelian-minvol}]
		Fix $v>0$, and let $a_0$ be the constant from
		Lemma~\ref{lem:minvol-metric-estimate}.
		Choose a continuous function $a:M\to[a_0,\infty)$ such that
		\begin{align}
			\int_M e^{-na}\,d\vol_g<v.
		\end{align}
		Apply Lemma~\ref{lem:minvol-cutoff-estimates}
		with $a$ to obtain $\lambda\geq a$ and the cutoffs $f_\gamma$.
		Lemma~\ref{lem:minvol-metric-estimate} gives a complete smooth metric
		$\widehat h$ with $|\sec_{\widehat h}|\leq1$ and
		\begin{align}
			\Vol_{\widehat h}(M)\leq\int_M e^{-n\lambda}\,d\vol_g
			\leq\int_M e^{-na}\,d\vol_g<v.
		\end{align}
		Since $v>0$ was arbitrary, $\MinVol(M)=0$.
	\end{proof}

	\subsection{\texorpdfstring{$L^2$}{L2}-Betti numbers}\label{subsec:abelian-l2-betti}

	We now use the minimum-set cover of an abelian structure to show that
	the $L^2$-Betti numbers of the fundamental group vanish. Following
	Cheeger and Gromov, we start with a countable group $G$ acting on a
	space $Z$. The $p$th $L^2$-Betti number of the action, denoted here
	by $b_p^{(2)}(Z:G)$, is the von Neumann $G$-dimension of its singular
	$L^2$-cohomology in degree $p$ \cite[(0.3)]{cheeger1986l2}.
	
	To obtain the group invariant, choose a contractible CW complex $EG$
	on which $G$ acts cellularly and freely permutes the open cells.
	Such a free $G$-CW complex exists for every $G$
	\cite[Example~1B.7]{hatcher2002algebraic}.  Cheeger and Gromov define
	the $p$th $L^2$-Betti number of $G$ by
	$b_p^{(2)}(G):=b_p^{(2)}(EG:G)$ \cite[(0.7)]{cheeger1986l2}.
	If $Z$ is contractible, then $Z\times EG$ is contractible as well and carries a free diagonal $G$-action. Hence $Z\times EG$ is another model for $EG$, and \cite[Proposition~2.2]{cheeger1986l2} gives
	$b_p^{(2)}(Z:G)=b_p^{(2)}(Z\times EG:G)=b_p^{(2)}(G)$.
	
	\begin{theorem}\label{thm:abelian-l2-betti}
		Let $X=Y/\Gamma$, where $Y$ is a proper $\CAT(0)$ space and $\Gamma$
		acts freely and properly discontinuously by isometries.
		If $X$ admits an abelian structure in the sense of
		Definition~\ref{def:abelian-structure}, then
		$b_p^{(2)}(\pi_1(X))=0$ for every $p\geq0$.
	\end{theorem}
	
	\begin{remark}\label{rem:minset-cover-abelian-structure}
		In particular, Theorem~\ref{thm:abelian-l2-betti} applies to the
		$\RCD(K,N)$ spaces of Theorem~\ref{thm:rcd-abelian-local-splitting},
		which admit an abelian structure.
	\end{remark}
	
	In Theorem~\ref{thm:abelian-l2-betti}, $Y$ is the contractible universal
	cover of $X$, and its deck group $\Gamma\cong\pi_1(X)$ is countable by
	properness. Thus $b_p^{(2)}(Y:\Gamma)=b_p^{(2)}(\pi_1(X))$.
	
	Fix an abelian structure $\mathcal S$ on $X$.
	The family $\{\Min(g)\}_{g\in\mathcal S}$ is a locally finite cover of $Y$.
	Let $\mathcal K$ be the \emph{labelled nerve} of this closed convex cover.
	Each $g\in\mathcal S$ has its own vertex, even if two elements have the same minimum set.
	Distinct vertices $g_0,\ldots,g_k$ span a simplex if and only if their minimum sets
	have a common point. For such a simplex $\sigma=\{g_0,\ldots,g_k\}$, write
	$Z_\sigma:=\bigcap_{i=0}^k\Min(g_i)$.
	Conjugation on the vertices defines a simplicial action of $\Gamma$ on $\mathcal K$,
	with $a\sigma=\{ag_0a^{-1},\ldots,ag_ka^{-1}\}$ and $Z_{a\sigma}=aZ_\sigma$ for each $a\in\Gamma$.
	
	\begin{lemma}\label{lem:abelian-nerve-contractible}
		The geometric realization $|\mathcal K|$, with its CW topology,
		is contractible.
	\end{lemma}
	
	\begin{proof}
		Let $\mathcal L\subseteq\mathcal K$ be a finite subcomplex.
		Picking one point in $Z_\sigma$ for each nonempty simplex $\sigma\in\mathcal L$, we can choose a closed ball $B\subset Y$ containing all of them.
		Since $\{\Min(g)\}_{g\in\mathcal S}$ is locally finite in $Y$ and $B$ is compact, $B$ meets only finitely many of the sets $\Min(g)$, and their intersections with $B$ form a finite closed convex cover of $B$.
		Let $\mathcal K_B$ be the labelled nerve of this cover; its nonempty simplices are precisely those $\sigma\in\mathcal K$ with $B\cap Z_\sigma\ne\emptyset$, so $\mathcal L\subseteq\mathcal K_B\subseteq\mathcal K$ by our choice of $B$.
		Since each nonempty $B\cap Z_\sigma$ is a compact convex subset of $Y$, it is a complete $\CAT(0)$ space and thus an absolute retract by \cite[Lemma~1.1]{ontaneda2005cocompact}.
		By \cite[Theorem~8.2.1]{borel1973corners}, $|\mathcal K_B|$ is homotopy equivalent to $B$ and hence contractible.
		
		Now the image of any continuous map from a sphere into $|\mathcal K|$ is compact, hence lies in $|\mathcal L|$ for some finite subcomplex $\mathcal L\subseteq\mathcal K$.
		Since $\mathcal L$ is contained in some $\mathcal K_B$ with
		$|\mathcal K_B|$ contractible, the map is null-homotopic.
		Whitehead's theorem then implies that $|\mathcal K|$ is contractible.
	\end{proof}
	
	\begin{proof}[Proof of Theorem~\ref{thm:abelian-l2-betti}]
		Let $\Gamma_\sigma$ be the setwise stabilizer of a nonempty simplex
		$\sigma=\{g_0,\ldots,g_k\}$ of $\mathcal K$.
		The elements $g_0,\ldots,g_k$ commute because their minimum sets have a common point.
		They therefore fix $\sigma$ pointwise and generate an infinite abelian
		subgroup $A_\sigma=\langle g_0,\ldots,g_k\rangle$ of $\Gamma_\sigma$.
		Conjugation by $\Gamma_\sigma$
		permutes these generators, so $A_\sigma$ is normal in $\Gamma_\sigma$.
		The Cheeger--Gromov vanishing theorem
		\cite[Theorem~0.3(3) and the proof of Corollary~0.6]{cheeger1986l2}
		therefore gives $b_q^{(2)}(\Gamma_\sigma)=0$ for all $q\geq0$.
		
		By Lemma~\ref{lem:abelian-nerve-contractible}, $|\mathcal K|$ is contractible,
		so $b_p^{(2)}(|\mathcal K|:\Gamma)=b_p^{(2)}(\Gamma)$.
		The Cheeger--Gromov stabilizer estimate
		\cite[Theorem~0.1, (0.10)]{cheeger1986l2} gives
		\begin{align}
			\sum_{p\geq0} b_p^{(2)}(\Gamma)
			\leq \sum_{[\sigma]}\sum_{q\geq0} b_q^{(2)}(\Gamma_\sigma)=0,
		\end{align}
		where $[\sigma]$ runs over the orbits of nonempty simplices.
		Hence $b_p^{(2)}(\Gamma)=0$ for every $p\geq0$.
	\end{proof}

	We use the constants $\mu(P_0)$ and $m=I(P_0)!$ from Section~\ref{sec:proof1.1}.
	
	\begin{corollary}\label{cor:thin-cat0-betti}
		Let $Y$ be a proper, geodesically complete, non-branching, $P_0$-packed
		$\CAT(0)$ space, and let $\Gamma$ act freely and properly discontinuously on $Y$
		by isometries. If $\inj_X(x)<\mu(P_0)/(2m)$ for every $x\in X=Y/\Gamma$,
		then $b_p^{(2)}(\Gamma)=0$ for every $p\geq0$.
	\end{corollary}
	
	\begin{proof}
		By Theorem~\ref{thm:nonbranching-abelian-structure}, $Y/\Gamma$ admits
		a stable abelian structure. The conclusion follows from
		Theorem~\ref{thm:abelian-l2-betti}.
	\end{proof}

	For the remaining corollaries, let $X=Y/\Gamma$ under the hypotheses of
	Theorem~\ref{thm:abelian-l2-betti} or Corollary~\ref{cor:thin-cat0-betti}.
	The quotient $X$ is $\CBA(0)$, so it has the homotopy type of a
	CW complex \cite[\S2.2]{lytchak2022topological}. Since its universal
	cover $Y$ is contractible, $X$ is a $K(\Gamma,1)$.
	
	\begin{corollary}[Euler characteristic]\label{cor:noncompact-euler}
		If $X$ has the homotopy type of a finite CW complex, then $\chi(X)=0$.
		In particular, if $X$ is homeomorphic to the interior of a compact manifold
		$W$ with boundary, then $\chi(W)=0$.
	\end{corollary}
	
	\begin{proof}
		A finite CW model for $X$ is a classifying space for $\Gamma$. Thus
		Theorem~\ref{thm:abelian-l2-betti} and the Euler--Poincar\'e formula
		\cite[(1.12)]{cheeger1986l2} give
		$\chi(X)=\sum_{p\geq0}(-1)^p b_p^{(2)}(\Gamma)=0$.
		
		The last assertion follows because $W$ has finite CW homotopy type
		and the inclusion of its interior is a homotopy equivalence.
	\end{proof}

	\begin{corollary}\label{cor:no-free-product}
		The group $\Gamma$ cannot be written as a free product of two nontrivial groups.
	\end{corollary}
	
	\begin{proof}
		The group $\Gamma$ is infinite, and it is torsion-free by
		Proposition~\ref{prop:cat0-circumcenter}(2).
		By Theorem~\ref{thm:abelian-l2-betti}, $b_1^{(2)}(\Gamma)=0$.
		If $\Gamma=A*B$ with both factors nontrivial, then $A$ and $B$
		are infinite, and the free-product formula
		\cite[Theorem~A.1]{brown2008free} gives
		$b_1^{(2)}(\Gamma)=1+b_1^{(2)}(A)+b_1^{(2)}(B)\geq1$,
		a contradiction.
	\end{proof}
	
	\begin{corollary}\label{cor:ends-deficiency}
		\begin{enumerate}[(1)]
			\item If $\Gamma$ is finitely generated, then either
			$\Gamma\cong\mathbb Z$ or $\Gamma$ has exactly one end.
			\item If $\Gamma$ is finitely presented, then every finite presentation
			with $d$ generators and $r$ relators satisfies $d-r\leq1$.
			If equality holds, then $X$ is homotopy equivalent to a finite
			aspherical CW complex of dimension at most two.
		\end{enumerate}
	\end{corollary}
	
	\begin{proof}
		For~(1), since $\Gamma$ is infinite and finitely generated, it has
		one, two, or infinitely many ends \cite[p.~45]{stallings1971group}.
		Corollary~\ref{cor:no-free-product} and \cite[5.B.1]{stallings1971group}
		exclude infinitely many ends and give $\Gamma\cong\mathbb Z$ in the two-ended case.
		
		For~(2), let $K$ be the presentation complex, with one vertex,
		$d$ edges and $r$ two-cells. Theorem~\ref{thm:abelian-l2-betti}
		gives $b_1^{(2)}(\Gamma)=0$.
		Since $\Gamma$ is infinite, Hillman's theorem
		\cite[Theorem~2 and its proof]{hillman1997asphericity} gives
		$d-r\leq 1+b_1^{(2)}(\Gamma)=1$, with equality only if $K$ is aspherical.
		In that case $X\simeq K$, since both are $K(\Gamma,1)$ spaces.
	\end{proof}

	\section{Non-positive curvature and diameter estimate}
	\label{s:diameter estimate}

	In this section, we prove a quantitative diameter estimate for $\RCD(K,N)$ spaces with nonpositive curvature estimate. Under the assumption that the universal cover has flat rank one, the main result of this section states that the diameter of the space is {\it quadratically} 
	bounded by the volume from the above. In the smooth setting, the dependence in the cubic power was obtained in  \cite{gromov1978manifolds}  for generic dimensions.
	Our main result, Theorem \ref{t:diameter-estimate}, is novel even in the smooth setting. First, strictly negative curvature is {\it not needed} in the proof. Second, in generic dimension we managed to obtain a sharper exponent in the diameter estimate.

	\begin{theorem}\label{t:diameter-estimate}
		Given $K\in\dR$ and $N\in [4,\infty)$, there exists  		$C=C(K,N)>0$ such that the following holds. Let $(X,d,\fm)$
		be a compact $\RCD(K,N)$ space with $\dim_{\ess}(X) = n \in [4, N]$, whose
		metric structure is $\CBA(0)$ without boundary. 
		\begin{enumerate}
			\item 		If $\rank_{\#}(\widetilde X)=1$, then
			\begin{equation}\label{eq:main}
				\diam (X)\leq  
				\begin{cases}
					C \cdot \cH^n(X)^2,& n=4,5,\\
					C \cdot \cH^n(X),& n\geq6.
				\end{cases}
			\end{equation}
			\item If the metric
			structure of $X$ is $\CBA(-1)$ without boundary, then
			\begin{equation}\label{eq:negative-linear}
				\diam (X) \leq C\cdot \cH^n(X).
			\end{equation}
		\end{enumerate}

	\end{theorem}

	The main arguments combine the Generalized Margulis Lemma and Heintze-Margulis type injectivity radius estimate from the preceding sections. A crucially new ingredient is an application of the Lipschitz regularity of the induced Riemannian metric recently obtained in \cite{HZ1} in the setting of metric measure spaces with mixed curvature bounds.

	\subsection{Non-positive curvature and Margulis tubes}

	Let $(X,d,\fm)$ be a compact $\RCD(K,N)$ space of essential dimension $n$,
	whose metric structure is $\CBA(0)$ without boundary. Assume that
	$\rank_{\#}(\widetilde X)=1$ and set $\Gamma=\pi_1(X)$.
	By Remark~\ref{rem:compact-visibility}, $\widetilde X$ is a visibility space.
	Since $\Gamma$ acts freely, properly and cocompactly on $\widetilde X$,
	its nontrivial elements are hyperbolic by \cite[Proposition~II.6.10(2)]{bridson2013metric}.
	Since $\widetilde X$ contains no Euclidean plane, the flat torus theorem
	(Theorem~\ref{t:flat-torus-theorem}) implies that $\Gamma$ contains no
	subgroup isomorphic to $\mathbb Z^2$.
	
	Let $\mu=\mu(K,N)>0$ be the Margulis constant given by Theorem~\ref{margulislem}.
	Each Margulis group $\Gamma_\mu(p)$ is virtually nilpotent, hence finitely generated
	and virtually abelian by the Solvable Subgroup Theorem
	\cite[Theorem~II.7.8]{bridson2013metric}.
	Since $\Gamma$ is torsion-free and contains no $\mathbb Z^2$,
	each $\Gamma_\mu(p)$ is either trivial or infinite cyclic.
	
	The following lemma will be used frequently in the later subsections.

	\begin{lemma} \label{lem:maximal-cyclic}
		Every nontrivial cyclic subgroup $\sC$ of $\Gamma$ is contained in a unique maximal cyclic subgroup. Furthermore, if $\sC_0 <\Gamma$ is maximal cyclic, then the normalizer $  N_{\Gamma}(\sC_0)$ coincides with $\sC_0$ itself.
	\end{lemma}

	\begin{proof}
		Let $\sC=\langle\gamma\rangle<\Gamma$ be a cyclic group and let
		$F$ be the endpoint pair of an axis of $\gamma$. By Theorem \ref{thm:parallel-set-splitting},
		$P(F) \equiv B_F\times\R$. Since $\widetilde{X}$ is a visibility space,  $B_F$ is bounded.
		Otherwise, 
		there exists a ray in $B_F$, which gives a flat
		half-plane in 
		$B_F \times \dR$. Let $\alpha$ and $\beta$	be two perpendicular rays in this half plane such that $d(\alpha(t), \beta(t)) = \sqrt{2}t$.
		By the visibility condition, there exists a line connecting their ideal endpoints  		so that its two half-rays has a bounded distance from 
		$\alpha,\beta$. Therefore, there is a constant $C > 0$ that satisfies 
		$2t \leq \sqrt{2} t + C$. Contradiction arises when $t$ is sufficiently large.

		Notice that the stabilizer $\Stab(F)$ of $F$ preserves the circumcenter $b_F$ of the bounded set $B_F$
		and hence the axis $\{b_F\} \times \dR$. Since $\Stab(F)$ acts  on $\widetilde{X}$ freely and properly, its restriction
		to that axis is a discrete group of translations, so it
		is infinite cyclic.

		Notice that	any cyclic group of a hyperbolic element $\gamma$ preserves its endpoint pair $F$. Therefore, $\Stab(F)$ is the unique maximal cyclic group that contains $\gamma$. In particular, two maximal cyclic groups with a nontrivial common element must coincide.

		Finally,
		let $\sC_0$ be a maximal cyclic group. Then normalizer $N_{\Gamma}(\sC_0)$ also preserves the endpoint pair,
		and hence belongs to the maximal cyclic group itself.
	\end{proof}

	We fix a constant \begin{equation}\label{eq:epsilon}
		\epsilon \equiv \min\left\{\frac\mu{20},\frac12\right\}.
	\end{equation}
	In particular, $\epsilon=\epsilon(K,N)$. Since $\Gamma$ is countable, after multiplying $\epsilon$ by a
	suitable factor in $[1/2,1]$, we may assume that $\epsilon\neq\tau(\gamma)$ for every $\gamma\in\Gamma$.
	For a maximal infinite cyclic subgroup $\sC =\langle\gamma\rangle<\Gamma$, we define
	\begin{align}
		\delta_{\sC}(x) \equiv \min_{k\in\dZ\setminus\{0\}}d(x,\gamma^kx),\qquad
		\cA_{\sC} \equiv \{x\in\widetilde{X}:\delta_{\sC}(x)\le\epsilon\}.
	\end{align}
	We consider only subgroups $\sC < \Gamma$ for which $\cA_{\sC}\neq\emptyset$.
	Fix an axis $c$ of $\gamma$ and put $\ell_{\sC}:=\tau(\gamma)>0$.
	Since $d(x,\gamma^kx)\geq |k|\ell_{\sC}$, only finitely many $k$ contribute to the following union
	\begin{align}\label{eq:union-of-tube}
		\cA_{\sC}
		=\bigcup_{\substack{k\in\dZ\setminus\{0\}}}
		\{x\in\widetilde X:d(x,\gamma^kx)\leq\epsilon\}.
	\end{align}
	Thus $\cA_{\sC}$ is closed, and its nonemptiness implies $\ell_{\sC}<\epsilon$ and $c\subset\cA_{\sC}$.

	We denote by $\cT_{\sC}\equiv\cA_{\sC}/\sC$
	the corresponding {\it Margulis tube}.

	\begin{lemma}\label{lem:boundary}
		Let $\cT_{\sC}$ be a Margulis tube for a maximal cyclic subgroup
		$\sC<\Gamma$ and $n\geq 3$. Then $\cT_{\sC}$ is compact, and its boundary in
		$\widetilde X/\sC$ is nonempty and path-connected.
	\end{lemma}

	\begin{proof}
		We first show that $\cT_{\sC}=\cA_{\sC}/\sC$ is compact. Indeed, given a sequence
		$x_j\in\cA_{\sC}$, pass to a subsequence for which
		$d(x_j,\gamma^kx_j)\leq\epsilon$ with a fixed $k\ne0$.
		By cocompactness of $\Gamma$, after a further subsequence, choose $h_j\in\Gamma$
		such that $y_j:=h_jx_j\to y$. Set $g_j:=h_j\gamma^kh_j^{-1}$. Then
		\begin{align*}
			d(y_j,g_jy_j)=d(h_jx_j,h_j\gamma^kx_j)
			=d(x_j,\gamma^kx_j)\leq\epsilon.
		\end{align*}
		Therefore we may assume, up to a subsequence, that $g_j$ is constant. Hence $h_1^{-1}h_j$ centralizes $\gamma^k$ and normalizes its unique maximal cyclic overgroup $\sC$.
		Lemma~\ref{lem:maximal-cyclic} gives $h_1^{-1}h_j\in\sC$, so
		$h_1^{-1}h_jx_j\to h_1^{-1}y\in\cA_{\sC}$, proving compactness.
		Since distance to the axis $c$ is continuous and $\sC$-invariant,
		$\cA_{\sC}$ is contained in a bounded neighborhood of $c$.

		Fix $p\in c$. For $x\in\widetilde X\setminus c$, let $\alpha_x$ be
		the unique ray starting at $p$ and passing through $x$. By convexity of distance to $c$, $\alpha_x$ eventually leaves $\cA_{\sC}$.

		For each nonzero integer $k$ with $|k|\ell_{\sC}<\epsilon$, the convex function
		$t\mapsto d(\alpha_x(t),\gamma^k\alpha_x(t))$ starts at
		$|k|\ell_{\sC}<\epsilon$ and eventually exceeds $\epsilon$, so it reaches $\epsilon$ at a unique time $s_k(x)>0$.
		The rays $\alpha_x$ and the crossing times $s_k(x)$ depend continuously on $x$. Thus
		$s(x):=\max_k s_k(x)$ is continuous and
		$\alpha_x^{-1}(\cA_{\sC})=[0,s(x)]$.

		Since $c\subset\operatorname{Int}(\cA_{\sC})$, the map
		\[
		P:\widetilde X\setminus c\longrightarrow\partial\cA_{\sC},
		\qquad P(x):=\alpha_x(s(x)),
		\]
		is a continuous retraction. Its domain is nonempty and path-connected
		when $n\geq3$, so the same holds for $\partial\cA_{\sC}$ and its quotient
		$\partial\cT_{\sC}=(\partial\cA_{\sC})/\sC$.
	\end{proof}

	One can also obtain a simple separation lemma.

	\begin{lemma}\label{lem:tube-separation}
		Let $\sC_1 , \sC_2<\Gamma$ be two maximal cyclic subgroups. Let  $r_0 \in (0,\frac{\mu-2\epsilon}{8})$. 
		Then either $\sC_1 = \sC_2$ or  $d(\cA_{\sC_1}, \cA_{\sC_2})\ge 2r_0$. In particular, $\cA_{\sC_1} \cap  \cA_{\sC_2} = \emptyset$ in the latter case. 
	\end{lemma}

	\begin{proof}
		Let us take $x\in \cA_{\sC_1}$, $y\in \cA_{\sC_2}$, and $d(x,y)<2r_0$. Choose nontrivial $\alpha\in \sC_1$ and $\beta\in \sC_2$ with
		$d(x,\alpha \cdot x)\leq\epsilon$ and $d(y,\beta \cdot y)\leq\epsilon$.
		By triangle inequality, we have that
		$d(x,\beta \cdot x)\le\epsilon+2d(x,y)<\epsilon+4r_0<\mu$.
		Since $d(x,\alpha \cdot x)\le\epsilon<\mu$, by Lemma \ref{lem:maximal-cyclic}, it follows that $\alpha$ and $\beta$ belong to the same maximal cyclic subgroup, which implies that $\sC_1 = \sC_2$.
	\end{proof}

	Let $\sC < \Gamma$ be a maximal cyclic subgroup.
	By the above separation lemma, 
	if $\eta \cA_{\sC} \cap \cA_{\sC} \neq \emptyset$ for some $\eta \in \Gamma$, then $\eta \sC\eta^{-1}=\sC$. Lemma~\ref{lem:maximal-cyclic} gives $\eta\in \sC$, and thus the quotient tube $\cT_{\sC}$ embeds in $X$. Let us take a set $\mathfrak{C}$ such that
	\begin{enumerate}
		\item any maximal cyclic subgroup $\mathscr{D}$ with $\cA_{\mathscr{D}} \neq \emptyset$ is conjugate to some element $\sC \in \mathfrak{C}$;
		\item two distinct elements of $\mathfrak{C}$ are never conjugate in $\Gamma$.
	\end{enumerate}  
	It follows that the projected tubes can be indexed by $\sC\in\mathfrak{C}$, and we write
	\[
	J \equiv \#\mathfrak{C}.
	\]

	\begin{lemma} \label{lem:tube-boundary}
		If $p\in\partial \cT_{\sC}$ for some maximal cyclic group $\sC < \Gamma$, then
		$\Injrad_X(p)=\frac{\epsilon}{2}$.

	\end{lemma}

	\begin{proof}
		Let $\tilde{p}\in\partial \cA_{\sC}$ be a lift of $p$. By continuity, $\delta_{\sC}(\tilde{p})=\epsilon$, which implies $d(\tilde{p},\alpha \cdot \tilde{p})=\epsilon$ for some $\alpha \in \sC$. If some nontrivial element $\beta\in\Gamma$ satisfies $d(\tilde{p}, \beta \cdot \tilde{p}) < \epsilon$, then by Lemma \ref{lem:maximal-cyclic}, $\beta \in \sC$, a contradiction. Therefore, $\inf_{\beta\in\Gamma\setminus\{e\}}d(\tilde{p},\beta \cdot \tilde{p})=\epsilon$,
		which completes the proof. \end{proof}

	We choose two constants
	\begin{equation}\label{eq:r0-v0}
		r_0 \equiv \frac\epsilon{100},\qquad v_0 \equiv \omega_n r_0^n>0,
	\end{equation}
	which depend only on $K$ and $N$.
	Since $\epsilon\le\mu/20$, this choice satisfies $r_0<(\mu-2\epsilon)/8$, as required above.
	By Lemma~\ref{lem:tube-boundary}, every $r_0$-ball centered on a tube
	boundary lifts isometrically to $\widetilde X$ and hence has
	$\cH^n$-measure at least $v_0$ by Theorem~\ref{volumecompare}.
	\begin{corollary} \label{cor:tube-count}
		The number $J=\#\mathfrak{C}$ of projected Margulis tubes satisfies
		\begin{equation}\label{eq:tube-count}
			J\le\frac{\cH^n(X)}{v_0}.
		\end{equation}
	\end{corollary}

	\begin{proof}
		Let $\sC_1,\sC_2\in\mathfrak{C}$ be distinct maximal cyclic groups. Then for every $\eta\in\Gamma$, we have $\eta \sC_2 \eta^{-1}\neq \sC_1$. By Lemma \ref{lem:tube-separation}, 
		$d(\partial \cA_{\sC_1},\eta\partial \cA_{\sC_2})\ge 2r_0$  for every $\eta\in\Gamma$.
		Therefore, the chosen points are $2r_0$-separated in $X$. Therefore, one can take disjoint $r_0$-balls and each of them is centered at boundaries of the Margulis tubes. Then by Lemma~\ref{lem:tube-boundary} and the above discussions, $Jv_0\le\cH^n(X)$.
	\end{proof}

	For fixed $\epsilon > 0$, 
	the $\epsilon/2$-thick part of $X$ is defined as \begin{align}
		X_{\mathrm{thick}}(\epsilon)\equiv X\setminus\bigcup_{\sC\in\mathfrak{C}} \cT_{\sC}.
	\end{align}
	By definition,   $\Injrad(p) \geq \epsilon/2$ for every point $p \in X_{\mathrm{thick}}(\epsilon)$.

	\begin{lemma} \label{lem:thick-length}
		Let $\sigma:[0,L]\to X$ be a minimizing unit-speed geodesic, and define
		\begin{align}
			\mathcal{I}_{\sigma} \equiv \{t\in[0,L]:\sigma(t)\in X_{\mathrm{thick}}(\epsilon)\}.
		\end{align}
		Then
		$\mathcal{L}^1(\mathcal{I}_{\sigma})\le\frac{4r_0}{v_0}\,\cH^n(X)$.
	\end{lemma}

	\begin{proof}
		Choose a maximal $2r_0$-separated subset $\{t_1,\ldots,t_Q\}\subset 	\mathcal{I}_{\sigma}$. Since $\sigma$ is minimizing, $d(\sigma(t_i),\sigma(t_j))=|t_i-t_j|$. The $r_0$-balls centered at $\sigma(t_i)$'s are therefore disjoint. They lift isometrically and have volume at least $v_0$ by Theorem \ref{volumecompare}, which implies that $Q \cdot  v_0\le\cH^n(X)$. By maximality, the intervals $(t_j-2r_0,t_j+2r_0)$ cover $\mathcal{I}_{\sigma}$. Therefore, $\mathcal{L}^1(\mathcal{I}_{\sigma}) \leq \frac{4r_0}{v_0}\mathcal{H}^n(X)$.
	\end{proof}

	\subsection{Lipschitz regularity and holonomy estimate}

	\begin{lemma}\label{lem:hessian}
		Let $(M,d_M,\fm_M)$ be an $n$-dimensional
		$\RCD(K,N)$ space, whose metric structure is $\CAT(0)$ without boundary.
		Then for $z\in M$, the distance function $d_z=d_M(z,\cdot)$ is locally
		$C^{1,1}$ in distance charts on $M\setminus \{z\}$, and there exists a constant $H=H(K,N)>0$ such that
		\begin{equation}\label{eq:hessian}
			0\leq\Hess d_z\leq Hg
			\qquad\text{a.e. on }\{d_z\geq1\}.
		\end{equation}
	\end{lemma}
	
	\begin{proof}
		The local $C^{1,1}$ regularity in distance charts follows from the argument
		of \cite[proof of Theorem~1.2]{HZ1}. Write
		$\fm_M=\theta\,\mathcal H^n$. The density comparison in
		\cite[Proposition~6.8 and Corollary~6.10]{kapovitch2022structure}
		implies that $\log\theta$ is $C(K,N)$-Lipschitz along every geodesic line.
		By \cite[Propositions~2.35 and~3.31]{HZ1}, we have
		$\operatorname{tr}_g\Hess d_z\le C(K,N)$ almost everywhere on $\{d_z\ge1\}$.
		Since $d_z$ is convex, $\Hess d_z\ge0$ almost everywhere,
		and this gives \eqref{eq:hessian}.
	\end{proof}

	We henceforth apply Lemma~\ref{lem:hessian} to $M=\widetilde X$.
	Distance-coordinate transitions are
	consequently locally $C^{1,1}$. Isometries are also locally
	$C^{1,1}$ in these coordinates: their coordinate components are
	distance functions to the inverse images of the coordinate poles.
	Their differentials preserve the continuous metric tensor $g$ at
	every point. For $x\ne z$, the gradient $\nabla d_z(x)$ agrees with
	the negative initial unit direction toward $z$, by first variation.

	We compare normal directions using orthonormal frames along an axis.
	In the following, we denote by $T(t) \equiv c'(t)$ the
	tangent vector field of a unit-speed geodesic $c: \dR \to \widetilde{X}$.
	Since $c$ is locally $C^{1,1}$ by Lemma \ref{l:axis-regularity}, the tangent field $T$ is locally Lipschitz. We also denote by $T(t)^{\perp}$ the normal vector space of the geodesic $c$ at $c(t) \in \widetilde{X}$.

	\begin{proposition}\label{p:frame}
		Let $\gamma\in\Gamma$ be axial, and let $c:\dR\to \tilde{X}$ be a unit-speed
		axis with $\gamma \cdot c(t)=c(t+\ell)$, where $\ell>0$. Then there exist a locally Lipschitz orthonormal frame $\cF$ of $T(t)^{\perp}$, such that for each $t\in \dR$,
		$\cF (t) = (F_1(t),\ldots, F_{n - 1}(t)):\R^{n-1}\longrightarrow T(t)^\perp$ is Lipschitz,
		and a matrix $U\in O(n-1)$ such that for any $t\in \dR$,
		\begin{equation}\label{eq:frame-equivariance}
			\cF(t + \ell) = D\gamma_{c(t)} \circ \cF(t) \circ U^{-1}.
		\end{equation}
	\end{proposition}

	\begin{proof}
		In the smooth setting, the construction of $\cF$ can be achieved naturally by the parallel transport. In the current non-smooth setting, we will provide a replacement of the parallel transport.

		Let $g$ be the induced Riemannian metric on $\widetilde X$. By Theorem~\ref{rcd-cba-reg}, $g$ is locally Lipschitz in distance charts.
		Let $J \subset \dR$ be open and sufficiently small, and let $J\times B_{r_*}(0^{n-1})$ be a coordinate cylinder so that the axis $c$ is given by $c(t)=(t,0)$.
		By Lemma~\ref{l:axis-regularity}, this can be achieved by a $C^{1,1}$ coordinate change, and $g$ remains Lipschitz in these coordinates.

		Since $|c'| \equiv 1$, $g_{11}(t,0)=1$. Using the Gram-Schmidt process, one can obtain a local Lipschitz orthonormal frame $\mathcal{E}=(e_1,\ldots,e_n)$
		with $e_1 =\partial_t/\sqrt{g_{11}}$. Then $e_1 = T$ at every point $c(t)$. We denote
		$\Omega = (\Omega_{ij})_{1 \leq i , j \leq n}$, where $\Omega_{ij} \equiv g(\nabla_{\p_t} e_j, e_i)$ and $\nabla$ is defined in terms of the $L^{\infty}$-Christoffel symbols; see \cite[Section 3]{HZ1}.
		Since $g$ and $\mathcal E$ are Lipschitz, $\Omega \in L^{\infty}$ in these coordinates.
		By direct computations, one can also check that
		$\Omega^T=-\Omega$ almost everywhere.

		Since $\Omega$ exists only almost everywhere in the distance chart, we need a modification of $\Omega$ that exists almost everywhere along the axis $c$. This can be done through 
		the averaging process described below. Consider the coordinate cylinder $\mathcal{C}_{r_*} (J) \equiv J\times B_{r_*}(0^{n-1})$ which is diffeomorphic to a normal disc bundle over the geodesic segment $c(J)$. 
		For any $L^{\infty}$ matrix-valued
		function $f$ defined on $\mathcal{C}_{r_*} (J)$, we define its $\epsilon$-vertical average by
		\begin{align}
			\bar{f}_{\epsilon}(t) \equiv \frac{1}{\Vol(B_{\epsilon}(0^{n-1}))}
			\int_{B_{\epsilon} (0^{n-1})} f(t,\xi)\,d\xi,
			\qquad 0<\epsilon <r_*,
		\end{align}
		for almost every $t\in J$.
		Since $\Omega \in L^{\infty}$, its vertical average $\overline{\Omega}_{\epsilon} \in L^\infty(J)$. By Banach-Alaoglu theorem, there exists $\overline{\Omega} \in L^{\infty}(J)$ such that $\overline\Omega_{\epsilon}\stackrel{*}{\rightharpoonup} \bO
		$ as $\epsilon \to 0$, and  $\bO^T = - \bO$ a.e. on $J$.

		By straightforward calculations on the Chritoffel symbols and the above convergence argument, one can check that the matrix $\bO$ admits the block  decomposition 
		\begin{align*}
			\bO = \begin{pmatrix}
				0 & 0 \\
				0 & \bO_{\perp}
			\end{pmatrix}
		\end{align*} 
		almost everywhere on $J$. We now consider the ODE system $Q'(t) = - \bO_\perp Q(t)$ of a matrix-valued function $Q(t)$ with $Q(t_0)=\Id$. Since $(\bO_{\perp})^T = - \bO_{\perp}$ almost everywhere on $J$ and $\bO_{\perp} \in L^{\infty}$,  the above ODE has a Lipschitz solution that satisfies  $Q^TQ = \Id$. Therefore, for every $t \in J$, we define the frame $\cF(t): \dR^{n - 1} \to T(t)^{\perp}$ as
		\begin{align}
			\cF(t) \equiv (e_2(t,0),\ldots, e_n(t,0)) Q(t).
		\end{align}
		Next, we will divide $[0,\ell]$ into finitely many intervals so that for each subinterval  we can apply the construction of the frame. Multiplying each
		successive frame by a constant $O(n - 1)$-matrix, we may arrange
		that the frames coincide at their common endpoints.
		This gives a Lipschitz frame on $[0,\ell]$.
		We define $U\in O(n-1)$ by
		\begin{align}
			D\gamma_{c(0)} \circ \cF(0) = \cF(\ell) \circ U,
		\end{align}
		and extend the frame by
		\begin{equation}\label{eq:frame-extension}
			\cF(t+k\ell) = D\gamma^k_{c(t)} \circ \cF(t) \circ
			U^{-k},
			\qquad 0\leq t\leq\ell,\quad k\in\Z.
		\end{equation}
		The choice of $U$ guarantees that the definition of $\cF$ is compatible at the endpoints $t = k\ell$ for all $k\in\dZ$.
		Since any isometry is
		$C^{1,1}$ in the distance chart, the frame $\cF$ is locally
		Lipschitz and satisfies \eqref{eq:frame-equivariance}. This completes the proof of the proposition.	\end{proof}

	For a point $y\notin c$, let $t_y \in \dR$ be chosen such that $c(t_y)$ is the point in $c$ that is the closest to $y$, and let
	$v_y \in T(t_y)^{\perp}$ be the unit vector that is tangential to the normal geodesic segment $\overline{c(t_y) y}$. In terms of the frame $\cF$, $v_y$ can be written as $\sum\limits_{i = 1}^{n - 1} \nu_i(y) F_i(t_y)$, and thus the {\it normal coordinates of $y$} can be defined as
	$\nu(y) \equiv \cF^{-1}(t_y) v_y$. By the uniqueness of projection and \eqref{eq:frame-equivariance}, we have
	\begin{equation}\label{eq:direction-equivariance}
		\nu(\gamma^k y)=U^k\nu(y)\qquad \text{for every}\ k\in\dZ.
	\end{equation}

	Proposition \ref{p:frame} has an immediate corollary that  gives an angle estimate that will be used for the later packing arguments. Let $H=H(K,N)>0$ be the constant given by Lemma~\ref{lem:hessian}.

	\begin{corollary}
		\label{c:angle}
		In the above notations,	given $R > 2$ and $\delta < 1$,	let $y,z\in \widetilde{X}$ be two points outside an axis $c: \dR \to \widetilde{X}$ that satisfy
		\begin{align}
			d(y,c),d(z,c)\geq R, \qquad d(y,z) = \delta.
		\end{align}
		Then in terms of the normal coordinates $\nu$, we have 
		\begin{align} \label{e:angle-estimate}
			|\nu(y)-\nu(z)| \leq (\sqrt H + 1)\cdot \frac{\delta}{\sqrt R}.
		\end{align}
	\end{corollary}

	\begin{proof}
		For simplicity, there is no harm to assume $t_y=0$ and $t_z=s\geq0$. Since the projection to a closed convex set is
		$1$-Lipschitz, by assumption, we have $s\leq\delta$. Let $u=d_y \circ c$.
		Then $u'(0)=0$. At $q=c(s)$, the angle comparison in the $\CAT(0)$ context gives
		\begin{equation}\label{eq:hinge} 
			|\nabla d_y(q)-\nabla d_z(q)|\leq \frac{\delta}{R}.
		\end{equation}
		Since $g(\nabla d_z, c') = 0$ at $q$ and the function
		$u$ is convex, we have $0\leq u'(s)\leq\delta/R$.
		Next we analyze the normal component of $\nabla d_z$. For any point $w$ in a distance chart and for any $t \in \dR$,  we define 
		\begin{align}
			\bm{b}_w (t) \equiv \left( g(\nabla d_w (t), F_1(t)), \ldots, g(\nabla d_w (t), F_{n - 1} (t)) \right) \in \dR^{n - 1},
		\end{align}
		where $\mathcal{F}(t) = (F_1(t), \ldots, F_{n - 1}(t))$ is the frame provided in Proposition \ref{p:frame}.
		Then by definition, 
		$\nu(y)= - \bm{b}_y(0)$ and $\nu(z)= - \bm{b}_z(s)$.
		By \eqref{eq:hinge}, 
		\begin{align}
			|\bm{b}_y (s) - \bm{b}_z (s)| \leq \frac{\delta}{R}.
		\end{align}
		Next, we estimate $|\bm{b}_y(s) - \bm{b}_y(0)|$.
		By Cauchy-Schwarz inequality, we obtain 
		\begin{align}
			|\bm{b}_y(s) - \bm{b}_y(0)|^2
			\leq s\int_0^s|\bm{b}_y'(t)|^2 dt 
		\end{align}
		To estimate the right hand side, we need Hessian comparison for $d_y$. Notice that the following holds almost everywhere in the coordinate cylinder,
		\begin{align}\label{e:comparison-sq}
			\sum_{i=1}^{n-1}
			\bigl|\Hess (d_y) (\partial_t, F_i)\bigr|^2
			\leq   H\cdot \Hess (d_y) (\partial_t,\partial_t),
		\end{align}
		where we extend $\cF$ to each coordinate cylinder by $ \cF(t,\xi)=(e_2(t,\xi),\ldots,e_n(t,\xi))Q(t)$.
		The desired estimate along the geodesic $c$ follows from the same averaging process as in the proof of Proposition \ref{p:frame}. For any sufficiently small $\epsilon > 0$, we take 
		\begin{align}
			\begin{split}
				\overline{(\bm{H}_y)}_{\epsilon} (t)
				\equiv &\ 	\frac{1}{\Vol(B_{\epsilon}(0^{n-1}))}
				\int_{B_{\epsilon}(0^{n-1})}
				\left(
				\Hess(d_y)(\p_t, F_i)(t,\xi)
				\right)_{i=1}^{n-1}\,d\xi,
				\\
				\overline{(\bm{U}_y)}_{\epsilon} (t)
				\equiv 	&\ \frac{1}{\Vol(B_{\epsilon}(0^{n-1}))}
				\int_{B_{\epsilon}(0^{n-1})}
				\Hess(d_y)(\p_t,\p_t)(t,\xi)
				\,d\xi.
			\end{split}
		\end{align}
		Then the $L^{\infty}$-boundedness of $\overline{(\bm{H}_y)}_{\epsilon} (t)$ and $\overline{(\bm{U}_y)}_{\epsilon} (t)
		$ implies the convergence $\overline{(\bm{H}_y)}_{\epsilon} \stackrel{*}{\rightharpoonup}  \bm{b}_y'(t)$ and $\overline{(\bm{U}_y)}_{\epsilon} \stackrel{*}{\rightharpoonup}  u''(t)$ as $\epsilon \to 0$.
		Therefore, by \eqref{e:comparison-sq} and Jensen's inequality, 
		\begin{align}
			|\bm{b}_y'(t)|^2\leq H\cdot u''(t)
		\end{align}
		for almost every $t$.
		Then \begin{align}
			|\bm{b}_y(s) - \bm{b}_y(0)|^2
			\leq s\int_0^s|\bm{b}_y'(t)|^2 dt \leq H \cdot \frac{\delta^2}{R}
		\end{align}
		Finally, the desired estimate \eqref{e:angle-estimate}
		follows from triangle inequality.
	\end{proof}

	\subsection{The radius of a Margulis tube}
	Given a maximal cyclic subgroup $\sC < \Gamma$,
	let $c_{\sC}$ be the axis of a primitive generator $\gamma$ of $\sC$ and let $\ell_{\sC} \equiv \tau(\gamma)$. We denote by $\sigma_{\sC} \equiv c_{\sC} / \sC$ the core circle.

	To study the length of a Margulis tube, we define the following outer and inner radii:
	\begin{align}
		R^+(\cT_{\sC}) \equiv \sup_{x\in \partial\cA_{\sC}} d(x,c_{\sC}(\dR)),\qquad
		R^-(\cT_{\sC}) \equiv \inf_{x\in\partial \cA_{\sC}} d(x,c_{\sC}(\dR)).
	\end{align}

	Let $d_{\sC}$ denote the restriction to $\cT_{\sC}$ of the
	distance on $\widetilde X/\sC$.
	Since $4r_0<(\mu-2\epsilon)/8$, Lemma \ref{lem:tube-separation}, together with
	$N_\Gamma(\sC)=\sC$, gives
	\[
	d(\cA_{\sC},\eta\cA_{\sC})
	\ge 8r_0
	\qquad(\eta\in\Gamma\setminus\sC),
	\]
	where we used $\eta\cA_{\sC}=\cA_{\eta\sC\eta^{-1}}$.
	Consequently, for $p,q\in\cT_{\sC}\subset (X,d)$,
	\begin{equation}\label{eq:tube-local-distance}
		d(p,q)<8r_0
		\quad\Longrightarrow\quad
		d_{\sC}(p,q)=d(p,q).
	\end{equation}
	Thus, for distances less than $8r_0$ within $\cT_{\sC}$, we may use either $d$ or $d_{\sC}$.

	For each Margulis tube $\cT_{\sC}$, choose a family $\{B_{r_0}(p_\ell)\}_{\ell=1}^{m_{\sC}}$ of pairwise disjoint metric balls in $X$ of maximum cardinality, with each $p_\ell\in\partial\cT_{\sC}$. Then we have a simple lemma, which gives a uniform bound on the number of such disjoint balls and provides an estimate for the radii in terms of the packing number.

	\begin{lemma}\label{lem:boundary-net}
		The following estimates hold:
		\begin{enumerate}
			\item $\sum\limits_{\sC \in  \mathfrak{C}} m_{\sC}\leq \frac{\cH^n(X)}{v_0}$.

			\item For every maximal cyclic subgroup $\sC \in \mathfrak{C}$, we have $R^+ (\cT_{\sC}) - R^- (\cT_{\sC})\leq 6r_0 \cdot m_{\sC}$.

		\end{enumerate}
	\end{lemma}

	\begin{proof}
		The proof of item (1) follows immediately from volume comparison and the separation property given by Lemma \ref{lem:tube-separation}.

		To prove item (2), we note that $\{B_{3r_0}(p_{\ell})\}_{\ell = 1}^{m_{\sC}}$ is a finite cover of  $\p \cT_{\sC}$. By Lemma \ref{lem:boundary}, $\p \cT_{\sC}$ is path-connected, and hence $\diam_{d_{\sC}} (\p  \cT_{\sC} ) \leq 6r_0 \cdot m_{\sC}$.
		Since the distance function to the core $\sigma_{\sC}$ is $1$-Lipschitz on $\widetilde X/\sC$, the conclusion follows.
	\end{proof}

	The next packing estimate is standard.
	\begin{lemma}\label{lem:orthogonal}
		For any positive integer $n \geq 4$, there exist dimensional constants 
		$c_n,\eta_n>0$ such that the following holds.
		For	every $U\in O(n-1)$ and $0<\eta<\eta_n$, there exist 
		unit vectors $v_i\in \mathbb{S}^{n-2}$ of number at least
		$c_n \cdot \eta^{-d_n}$, 
		such that for any $i \neq j$ and $k \in \dZ$,
		\begin{equation}\label{eq:orbit-separation}
			|v_i-U^kv_j|\geq\eta,
		\end{equation}
		where 
		\begin{align}
			d_n=\left\lceil\frac{n-1}{2}\right\rceil-1.
		\end{align}
	\end{lemma}

	\begin{proof}
		Notice that $\dR^{n-1}$ can be decomposed into
		$b  \equiv \left\lceil\frac{n-1}{2}\right\rceil$ orthogonal $U$-invariant subspaces $E_j$ of dimension either $1$ or $2$; one can also pair real eigenspaces (with eigenvalues $1$ and $-1$) when necessary.

		Now unit vectors $v_j$'s in the lemma can be chosen through the following process. For each $1 \leq j \leq b$, we pick a unit vector $e_j\in E_j$. 
		Let us denote 
		\begin{align}S^{b-1}_+ \equiv \left\{\bm{a} = (a_1,\ldots, a_b) \in \dR^b: a_j \geq 0, \ \sum\limits_{j = 1}^b a_j^2 = 1\right\},\end{align}
		and define $v (\bm{a}) \equiv \sum\limits_{j = 1}^b a_je_j$ for any $b$-tuple
		$\bm{a}=(a_1,\ldots,a_b)\in S^{b-1}_+$. 
		Given two $b$-tuples $\bm{a}$ and $\bm{a}'$ in $S^{b-1}_+$ and any $k\in \dZ$, we have
		\begin{align*}
			|v(\bm{a})-U^kv(\bm{a}')|^2
			= 
			\left|\sum\limits_{j = 1}^b (a_j \cdot e_j - a_j' \cdot U^k e_j)\right|^2
			= \sum\limits_{j = 1}^b |a_j \cdot e_j - a_j' \cdot U^k e_j|^2
		\end{align*}
		where the last equality follows from the $U$-invariance of the orthogonal eigenspaces $E_j$. 
		Applying triangle inequality to each $j$, 
		we obtain that 
		\begin{align}
			|v(\bm{a})-U^kv(\bm{a}')|^2
			\geq \sum_{j=1}^b(a_j-a_j')^2.
		\end{align}

		Let $\eta > 0$ be a fixed  sufficiently small number, and let $\{\bm{a}^{(\ell)}\}_{\ell}^Q$ be a set of $b$-tuples in $S_+^{b - 1}$ that satisfies for every $\ell\neq \ell'$,
		\begin{align}
			\left| \bm{a}^{(\ell)} - \bm{a}^{(\ell')} \right| > \eta.
		\end{align}
		By a simple packing estimate, one can obtain that 
		$Q$ can be chosen larger than $c_n \cdot \eta^{-d_n}$
		for some dimensional constant $c_n > 0$. 
		This completes the proof of the lemma.
	\end{proof}

	For a Margulis tube $\cT_{\sC}$, the next proposition shows that the radius of the tube can be effectively converted to a packing estimate.

	\begin{proposition} \label{prop:depth}
		There exists a constant $C=C(K,N)>0$ such that for any Margulis tube $\cT_{\sC}$, its inner radius satisfies
		\begin{equation}			R^-(\cT_{\sC}) \leq C \cdot  (m_{\sC})^{2/d_n}.
		\end{equation}
	\end{proposition}

	\begin{proof}
		Apply Proposition \ref{p:frame} to the axis $c_{\sC}$, with
		$\gamma_{\sC}\cdot c_{\sC}(t)=c_{\sC}(t+\ell_{\sC})$, and use its frame $F$, matrix $U$,
		and normal coordinates $\nu$.

		Write $R=R^-(\cT_{\sC})$ and $B=\sqrt H+1$. First assume
		$R\geq R_0$, where $R_0>2$ is a uniform constant 
		such that $\eta = 4Br_0/\sqrt R<\eta_n$.
		Let $\{v_i\}_{i = 1}^Q$ with 
		$Q \geq c_n \cdot \eta^{-d_n}$
		be unit vectors given by Lemma \ref{lem:orthogonal}. For each $1\leq i\leq Q$, let $\rho_i$ be the normal ray from $c_{\sC}(0)$ with
		initial direction $F(0)v_i$, and we pick a point $y_i = \rho_i (s_i)\in  \p \mathcal{A}_{\sC}$ such that $s_i$ is defined by
		\begin{align}
			s_i \equiv \sup \{t > 0 : \rho_i(t) \in \mathcal{A}_{\sC} \} .\end{align}
		Therefore, $\nu(y_i)=v_i$.

		Suppose the images of $y_i,y_j$ in $\cT_{\sC}$
		have distance smaller than $2r_0$. Then for some $k\in\Z$,
		\begin{align}
			d(y_i,\gamma_{\sC}^k \cdot y_j)<2r_0<1.
		\end{align}
		By assumption, $d(y_i, c_{\sC})\geq R$ and $d(\gamma_{\sC}^k \cdot y_j, c_{\sC})\geq R \geq R_0$, and the initial points of the corresponding normal rays
		are $c_{\sC}(0)$ and $c_{\sC}(k\cdot \ell_{\sC})$, respectively. By Corollary \ref{c:angle}
		and \eqref{eq:direction-equivariance}, 
		we have
		\begin{align}
			|v_i-U^kv_j|\leq\frac{2Br_0}{\sqrt R}<\eta,
		\end{align}
		which contradicts \eqref{eq:orbit-separation}. Therefore, the projected points $\{[y_i]\}_{i = 1}^Q \subset \p \cT_{\sC}$ are $2r_0$-separated, and maximal cardinality satisfies
		$m_{\sC} \geq Q \geq c(K,N) R^{d_n/2}$. This proves the proposition when
		$R\geq R_0$. For $R<R_0$, the conclusion follows if enlarging the constant $C$ and taking $m_{\sC} \geq 1$.
	\end{proof}

	\subsection{The global diameter estimate}
	\begin{lemma}\label{lem:global}
		Let $(X, d, \fm)$ be the space 
		in Theorem \ref{t:diameter-estimate}. Then there exists a uniform constant $C = C (K, N) > 0$ such that
		\begin{equation}\label{eq:global-diameter}
			\diam (X) \leq C \cdot \cH^n (X) + 2\sum_{\sC\in \mathfrak{C}} R^-(\cT_{\sC}).
		\end{equation}
	\end{lemma}

	\begin{proof}
		Let $X_{\thick}(\epsilon)$ be the $\epsilon$-thick part and $\sigma:[0,L]\to X$ a minimizing unit-speed geodesic. Then by Lemma \ref{lem:thick-length}, 
		$\mathcal{L}^1(\mathcal{I}_{\sigma}) < C \cdot \mathcal{H}^n(X)$
		for some uniform constant $C = C (K, N)$.

		Now we estimate the length of the thin part via the Maruglis tubes. Since $X$ is covered by $X_{\thick}(\epsilon)$	and the Margulis tubes 
		$\{\cT_{\sC}\}_{\sC \in \mathfrak{C}}$.
		Then\begin{align}
			\diam (X)\leq C \cdot \cH^n(X) + \sum_{\sC\in \mathfrak{C}} \diam(\cT_{\sC}). 
		\end{align}
		Since for every $\sC \in \mathfrak{C}$, we have  
		$\diam( \cT_{\sC} ) \leq 2 R^+ (\cT_{\sC})  + \ell_{\sC} / 2$.
		Note that $\ell_{\sC}\leq\epsilon$. Applying Lemma \ref{lem:boundary-net},
		\begin{align}
			\diam (X) \leq C \cdot \cH^n (X) + 2\sum_{\sC\in \mathfrak{C}} R^- (\cT_{\sC}) + C \sum_{\sC\in \mathfrak{C}} m_{\sC}
			\leq C \cdot  \cH^n (X) + 2\sum_{\sC\in \mathfrak{C}} R^- (\cT_{\sC}).
		\end{align}
		Here $C = C (K, N) > 0$	is a uniform constant. \end{proof}

	\begin{proof}[Proof of Theorem \ref{t:diameter-estimate}(1)]
		If $n\geq6$, then $d_n\geq2$. Since $m_{\sC}
		\geq 1$,
		Proposition \ref{prop:depth} implies that $R^- (\cT_{\sC}) \leq C \cdot m_{\sC}$.
		Applying Lemma \ref{lem:global} and Lemma \ref{lem:boundary-net}, $\diam (X) \leq C \cdot \cH^n (X)$, where $C = C (K, N) > 0$.

		If $n=4$ or $5$, then $d_n=1$, and it follows that 
		\begin{align}\begin{split}
				\diam (X)
				&\leq C\cdot \cH^n (X) + C\sum_{\sC\in \mathfrak{C}} (m_{\sC})^2
				\\
				&\leq C \cdot \cH^n (X)+C\left(\sum_{\sC\in \mathfrak{C}}  m_{\sC}\right)^2
				\leq C\cdot (\cH^n (X) + (\cH^n (X))^2 ),
			\end{split}
		\end{align}
		where $C = C (K, N) > 0$.  By Theorem \ref{thm:generalized-heintze-margulis}, $\cH^n(X)$ has a uniform lower bound, and thus the conclusion follows.
	\end{proof}

	We will conclude this section by completing the proof of   Theorem \ref{t:diameter-estimate}(2). From now, let us assume $(X, d , \fm)$
	is a compact $\RCD (K, N)$ space whose metric structure is $\CBA(-1)$
	without boundary. 
	In this special $\CBA(-1)$ setting, we will provide a uniform diameter bound of $X$ that linearly depends on the volume $\mathcal{H}^n(X)$.

	As always, we denote by $\widetilde{X}$ the universal cover of $X$.

	\begin{lemma}[Projection estimate in negative curvature]
		\label{lem:negative-projection}
		Let $c: \dR \to \widetilde{X}$ be a geodesic line in $\widetilde{X}$. Given $R \geq 2$ and $\delta \in (0,1)$, let $y,z\in \widetilde{X}$ be two points such that 
		$d(y,c),d(z,c)\geq R$ and $\delta=d(y,z)\leq1$. Let $p,q$
		be orthogonal projections of 
		$y,z$
		onto the geodesic line $c$, respectively. 
		Then there exists a universal constant $C > 0$ such that
		\begin{equation}\label{eq:negative-projection}
			d(p,q)\leq C \cdot \delta \cdot e^{-R}.
		\end{equation}
	\end{lemma}

	\begin{proof}
		Let $\theta=\angle ypz$.
		Since $d(p,y) \geq R$ and $d(p,z) \geq R$, by triangle
		comparison and the law of cosine, we have \begin{align}
			\sin\frac\theta2
			\leq\frac{\sinh(\delta/2)}{\sinh R}.
		\end{align}
		So it follows that $\theta\leq C\delta e^{-R}$.
		Let $\alpha_p,\alpha_q,\alpha_z$ be the angles at $p,q,z$, respectively,
		in the hyperbolic comparison triangle $\triangle_{-1}(\tilde{p}\ \tilde{q}\ \tilde{z})$.
		By the angle comparison, we have 
		\begin{align}
			\alpha_p\geq\frac\pi2-\theta,\qquad
			\alpha_q\geq\frac\pi2.
		\end{align}
		Since $\alpha_p + \alpha_q + \alpha_z < \pi$, we also have
		$\alpha_p < \pi/2$ and $\alpha_q < \pi/2+\theta$.
		We denote $\sigma=d(p,q)$. By the law of cosine for angles, we 
		obtain 
		\begin{align}
			\cosh\sigma =\frac{\cos\alpha_z + \cos\alpha_p \cos\alpha_q}
			{\sin\alpha_p \sin\alpha_q}
			\leq\sec^2\theta.
		\end{align}
		For $0\leq\theta<1/2$, this implies $\sigma\leq C\theta$, which completes the proof.
	\end{proof}

	The above distance estimate gives an exponential improvement of the angle estimate in Corollary \ref{c:angle} in the $\CBA(-1)$ setting. 
	\begin{lemma} 		\label{lem:negative-angle}
		Under the same notations as Corollary \ref{c:angle}, we have		\begin{equation}\label{eq:negative-angle}
			|\nu(y)-\nu(z)|\leq C\cdot \delta e^{-R},
		\end{equation}
		for some uniform constant $C = C (K, N) > 0$.
	\end{lemma}

	\begin{proof}
		The argument is the same as in the proof of Corollary \ref{c:angle}, so we omit it.	\end{proof}

	\begin{proof}[Proof of Theorem \ref{t:diameter-estimate} (2)] The overall argument is the same as in the proof of Theorem \ref{t:diameter-estimate} (1). The only difference 
		here is the improved packing estimate, 
		\begin{align}
			\label{eq:negative-tube-packing}
			m_{\sC} \geq c\exp\left(d_n\cdot R^-(\cT_{\sC})\right),
		\end{align}
		which is due to the improved angle estimate \eqref{eq:negative-angle}. 
		Then  
		\begin{align}
			\begin{split}
				\diam (X)
				&\leq C \cdot \mathcal{H}^n (X) + C \sum_{\sC}\log(1+m_{\sC})\\
				&\leq C \cdot \mathcal{H}^n (X) + C\sum_{\sC\in \mathfrak{C}}m_{\sC} \leq C \cdot \mathcal{H}^n(X),
			\end{split}
		\end{align}
		which completes the proof.
	\end{proof}

	\section{Fibrations and finiteness}\label{sec:fibration thm}

	In this section, we prove the Fibration Theorem (Theorem~\ref{fibration}) and establish diffeomorphism finiteness for manifolds and limit orbifolds. We also prove a uniform finiteness theorem for affine bundles over these orbifolds.

	\subsection{Orbifold limits and fibrations}\label{subsec:orbifold-fibrations}

	Honda and the second named author \cite[Theorems~1.7 and~1.9]{HZ1} established a general
	fibration theorem for spaces with mixed curvature bounds,
	extending Kapovitch's result \cite{kapovitch2021mixed} in the smooth
	weighted setting. In particular, if a sequence of boundaryless
	$\RCD(K,N)\cap\CBA(\kappa)$ spaces $M_i^n$ converges in the GH sense
	to a closed smooth Riemannian manifold $B^m$, then for all sufficiently
	large $i$, there are smooth fiber bundles $\pi_i\co M_i\to B$
	with fibers diffeomorphic to $(n-m)$-dimensional infranilmanifolds.

	We next consider possibly singular limits when the upper curvature bounds
	tend to zero. In the smooth bounded-curvature setting, Fukaya--Yamaguchi
	\cite{fukaya1991almost} proved that such limits are orbifolds $X/\Gamma$,
	with $X$ diffeomorphic to a Euclidean space, and established the corresponding
	fibration theorem. We extend both results to the present setting,
	beginning with the orbifold structure.

	\begin{theorem}\label{thm: limit orbifold}
		Let $(M_i^n,d_i,\fm_i)$ be a sequence of $n$-dimensional
		$\RCD(K,N)\cap\CBA(\epsilon_i)$ spaces without boundary, where
		$\epsilon_i\to0$. Suppose that $\diam(M_i)\leq D$ and
		\begin{align*}
			(M_i^n,d_i,\fm_i)\xrightarrow{mGH}(X_\infty,d_\infty,\fm_\infty).
		\end{align*}
		Set $m=\dim_{\ess}(X_\infty)$. Then there exist an $m$-dimensional
		$\RCD(K,N)\cap\CAT(0)$ space $(X,d_X,\mathfrak m_X)$ without
		boundary and a discrete group $\Gamma$ acting properly and
		cocompactly by measure-preserving isometries on $X$ such that
		\[
		(X_\infty,d_\infty)\cong X/\Gamma.
		\]
		In particular, $X$ is diffeomorphic to $\R^m$, and $X_{\infty}$ is isometric to a
		compact developable $C^{0,1}$-Riemannian orbifold with orbifold
		universal cover $X$.
	\end{theorem}

	\begin{proof}
		Choose $x_i\in M_i$ converging to $x_\infty\in X_\infty$.
		Replacing $\eps_i$ by $\max\{\eps_i,0\}$ and passing to a subsequence,
		we may assume that $0\leq\eps_i<1/i^2$.

		Let $(\bar B_i(0_i),\tilde G_i)$ be the pseudo-cover at $x_i$
		and its pseudo-group from Appendix~\ref{sec:pseudo cover}.
		For $i>4D$, Remark~\ref{rk:pseudo-cover-quotient-matric} gives
		$B_{i/2}(0_i)/\tilde G_i\cong M_i$.
		By Theorem~\ref{pseudo cover}, the closed balls $\bar B_i(0_i)$ are
		$\RCD(K,N)\cap\CAT(\eps_i)$ spaces. Using the equivariant convergence theory of
		\cite{fukaya1994isometry}, we may pass to a subsequence such that
		\begin{equation}\label{eq:pseudo-cover-equivariant-limit}
			(B_{i/2}(0_i),\tilde d_i,0_i,\tilde G_i)\xrightarrow{eqGH}
			(\tilde X,\tilde{d},\tilde x,\tilde G),
		\end{equation}
		where $X_\infty=\tilde X/\tilde G$ and $\tilde G\leq\isom(\tilde X)$ is closed.
		After normalizing the lifted measures and passing to a subsequence,
		we obtain a pmGH limit $(\tilde X,\tilde d,\widetilde{\mathfrak m})$.
		By \cite[Theorem~4.4 and Proposition~A.1]{HZ1} and
		Theorem~\ref{thm:rcd-pmgh-stability}, $\tilde X$ is an $n$-dimensional
		$\RCD(K,N)\cap\CAT(0)$ manifold without boundary.
		Its Riemannian metric is locally Lipschitz in distance charts by
		Theorem~\ref{rcd-cba-reg}.
		Since the pseudo-actions preserve the lifted measures, equivariant
		convergence gives $g_\#\widetilde{\mathfrak m}=\widetilde{\mathfrak m}$
		for every $g\in\tilde G$. Note that
		$\tilde G$ is a Lie group by Theorem~\ref{thm:rcd-isometry-lie}.

		Let $\tilde G_0$ denote the identity component of $\tilde G$.
		Fix a smoothing parameter and pull back the smoothing metrics of
		Theorem~\ref{thm:hz-smoothing} from $M_i$ to the pseudo-covers $B_i(0_i)$.
		After passing to a subsequence, the smoothed pseudo-covers admit a
		noncollapsed smooth equivariant limit, whose limiting group has
		nilpotent identity component by the local argument of
		\cite[Lemma~4.1]{fukaya1988boundary}.
		The uniformly bi-Lipschitz identity maps commute with the pseudo-actions,
		so their limit is a homeomorphism conjugating the two limit actions.
		Hence $\tilde G_0$ is a connected nilpotent Lie group.

		\medskip
		\noindent\textbf{Claim.}\enspace\emph{$\tilde G$ is unimodular, i.e., it admits a bi-invariant Haar measure.}
		\par\nobreak
		\begin{proof}[Proof of Claim]
			For fixed $R>0$ and all sufficiently large $i$, set
			\[
			S_i(R)=\{g\in\tilde G_i:d(0_i,g0_i)\leq R\}.
			\]
			These sets are finite and contain the identity. By Bishop--Gromov comparison,
			$\bar B_R(0_i)$ can be covered by at most $P_R$ balls
			$B_{1/2}(x_{i,j})$, where $P_R$ is independent of $i$.
			For each ball meeting $S_i(R)0_i$, choose
			$h_{i,j}0_i\in B_{1/2}(x_{i,j})\cap S_i(R)0_i$.
			If $g0_i$ lies in the same ball, then $h_{i,j}^{-1}g\in S_i(1)$.
			Hence each ball $B_{1/2}(x_{i,j})$ contains at most $\#S_i(1)$ points of $S_i(R)0_i$,
			and therefore 
			\[\#S_i(R)\leq P_R\,\#S_i(1).\]

			Let $\nu_i$ be the counting measure on $\tilde G_i$ normalized by
			$\nu_i(S_i(1))=1$. The preceding estimate gives $\nu_i(S_i(R))\leq P_R$
			for each fixed $R$. Using equivariant convergence and passing
			to a subsequence, we obtain weak convergence of $\nu_i$ to a nonzero Radon measure $\nu$ on $\tilde{G}$.

			Fix $h\in\tilde G$ and choose $h_i\in\tilde G_i$ converging to $h$.
			For each fixed $R$ and all sufficiently large $i$, left and right
			multiplication by $h_i$ are defined on $S_i(R)$ and preserve $\nu_i$.
			Passing to the limit under equivariant convergence, we find that
			left and right multiplication by $h$ preserve $\nu$.
			Thus $\nu$ is a bi-invariant Haar measure, and $\tilde G$ is unimodular.
		\end{proof}

		Since $\tilde X$ is geodesically complete and $\tilde X/\tilde G$
		is compact, the $\tilde G$-action is minimal: the only nonempty closed convex
		$\tilde G$-invariant subset of $\tilde X$ is $\tilde X$ itself.
		By \cite[Proposition~6.1]{caprace2010infinity},
		there is a canonical $\tilde G$-invariant splitting
		\begin{equation}\label{de-Rham-splitting}
			\tilde X\cong E\times Y,
		\end{equation}
		where $E$ is Euclidean and $Y$ has no Euclidean factor.
		The induced $\tilde G$-action on $Y$ is minimal and, by the Claim
		and \cite[Theorem~M]{caprace2013amenability}, has no fixed point
		in $Y(\infty)$.
		Since $\tilde G_0$ is a closed nilpotent normal subgroup of $\tilde G$,
		\cite[Corollary~1.10]{caprace2010infinity} implies that it acts
		trivially on $Y$.
		
		Thus $\tilde G_0$ is a connected nilpotent Lie subgroup of
		$\isom(E)$, hence abelian. If $\tilde G_0$ is nontrivial, then
		by \cite[Proposition~4.2.4]{thurston1997three} there is a unique maximal
		$\tilde G_0$-invariant affine subspace $E_0\subset E$ on which
		$\tilde G_0$ acts by translations.
		By normality of $\tilde G_0$, $E_0\times Y$ is $\tilde G$-invariant, which implies that $E_0=E$ and $\tilde G_0$ acts on $E$ by translations.
		Since $\tilde G_0$ is closed and connected, it is the full translation group
		along a $k$-dimensional linear subspace of $E$.
		By normality, this induces a $\tilde G$-invariant isometric splitting
		\begin{equation}\label{eq:FY splitting}
			\tilde G_0\cong(\R^k,+),
			\qquad
			\tilde X\cong\R^k\times X,
		\end{equation}
		where $0\leq k\leq n$, and $\tilde G_0$ acts by all translations
		on $\R^k$ and trivially on $X$.

		The factor $X$ is $\CAT(0)$ and geodesically complete.
		Moreover, the discrete group $\Gamma:=\tilde G/\tilde G_0$
		acts properly and cocompactly on $X$, with finite ineffective kernel, and
		\[
		X_\infty=\tilde X/\tilde G=X/\Gamma.
		\]
		It remains to construct a $\Gamma$-invariant measure on $X$
		satisfying the $\mathrm{RCD}(K,N)$ condition. Recall that $(\widetilde X,\widetilde d,\widetilde{\mathfrak m})$
		is an $\mathrm{RCD}(K,N)$ space and the $\tilde{G}$-action preserves $\widetilde{\mathfrak m}$.

		For $k=0$, set $\mathfrak m_X=\widetilde{\mathfrak m}$.
		For $k>0$, define $\mathfrak m_X(B):=\widetilde{\mathfrak m}([0,1]^k\times B)$
		for Borel sets $B\subset X$.
		For a bounded Borel set $B\subset X$, the measure $\mu_B(A):=\tilde{\mathfrak m}(A\times B)$ on $\mathbb R^k$ is locally finite and invariant under translations, since $\tilde G_0$ acts by all translations on $\mathbb R^k$. By uniqueness of Haar
		measure, $\mu_B=\mathfrak m_X(B)\mathcal L^k$. Hence
		\[
		\widetilde{\mathfrak m}=\mathcal L^k\otimes\mathfrak m_X.
		\]
		The measure $\mathfrak m_X$ is Radon with full support on $X$. Notice that every $g\in\widetilde G$ acts on $\tilde X= \R^k\times X$ as $g(u,x)=(A_gu+a_g,\bar g x)$, where $A_g\in O(k)$.
		Since $g$ preserves $\widetilde{\mathfrak m}$ and its Euclidean component preserves $\mathcal L^k$, we have $\bar g_\#\mathfrak m_X=\mathfrak m_X$.
		Thus, $\mathfrak m_X$ is $\Gamma$-invariant.

		For $k>0$ and $\varepsilon>0$, equip
		$Z_\varepsilon=[-\varepsilon,\varepsilon]^k\times X$ with the induced
		metric $d_{Z_\varepsilon}$ and the rescaled measure
		$\mathfrak m_\varepsilon=(2\varepsilon)^{-k}\widetilde{\mathfrak m}|_{Z_\varepsilon}$.
		As a closed convex subset of $\widetilde X$, $Z_\varepsilon$ inherits
		both the $\mathrm{CAT}(0)$ and $\mathrm{CD}(K,N)$ conditions.
		Theorem~\ref{CD+CBA implies RCD} then implies that $Z_\varepsilon$
		is an $\mathrm{RCD}(K,N)$ space.
		Since $(\operatorname{pr}_X)_*\mathfrak m_\varepsilon=\mathfrak m_X$
		and the Euclidean factor collapses as $\varepsilon\to0$,
		\[
		(Z_\varepsilon,d_{Z_\varepsilon},\mathfrak m_\varepsilon,(0,x_0))
		\xrightarrow{\mathrm{pmGH}}(X,d_X,\mathfrak m_X,x_0).
		\]
		By Theorem~\ref{thm:rcd-pmgh-stability}, $(X,d_X,\mathfrak m_X)$
		is an $\mathrm{RCD}(K,N)$ space.

		By Theorem \ref{rcd-cba-reg} and Theorem~\ref{pseudo cover euclidean}, $X$ is a
		$C^{0,1}$-Riemannian manifold without boundary, diffeomorphic to
		$\R^{n-k}$. Hence $X_\infty=X/\Gamma$ is a compact developable
		$C^{0,1}$-Riemannian orbifold with orbifold universal cover $X$,
		and $m=n-k$.
	\end{proof}

	\begin{remark}[An ineffective action arising from collapse]
		The $\Gamma$-action in Theorem~\ref{thm: limit orbifold} need not
		be effective. For instance, let
		$K=\R^2/\langle a,b\rangle$ be the flat Klein bottle, where
		$a(u,v)=(u+1,v)$ and $b(u,v)=(-u,v+1)$.
		Then $M_i=S^1\times(K,\eps_i^2g_K)$ converges to $S^1$ as
		$\eps_i\to0$. The deck-transformation groups of the universal covers converge
		equivariantly to
		\[
		\widetilde G\cong\Z\times(\R^2\rtimes\Z_2).
		\]
		The translation subgroups $\langle a,b^2\rangle\cong\Z^2$,
		acting on the rescaled universal covers, converge to
		$\widetilde G_0\cong\R^2$. Thus $X=\R$ and
		\[
		\Gamma=\widetilde G/\widetilde G_0\cong\Z\times\Z_2,
		\qquad
		K_0=\ker\bigl(\Gamma\to\Isom(X)\bigr)\cong\Z_2,
		\]
		while $X/\Gamma\cong S^1$.
	\end{remark}

	For our purposes, we only consider fiber bundles over smooth developable
	orbifolds, as defined below; see \cite[Section~2.1]{kleiner2014geometrization}
	for the general definition in the effective case.

	\begin{definition}\label{def:smooth-orbifold-fibration}
		Let $\Gamma$ be a discrete group acting smoothly and properly on a
		smooth manifold $X$. A \emph{smooth fiber bundle with fiber $F$}
		over $X/\Gamma$ is given by a smooth $\Gamma$-equivariant fiber bundle
		$p:E\to X$ with fiber $F$ and the induced map
		\[
		f:\mathcal M=E/\Gamma \longrightarrow X/\Gamma.
		\]
		All quotients carry their specified orbifold structures; neither action
		is required to be effective. We call $f$ a \emph{smooth affine bundle}
		if $p$ is an affine bundle and $\Gamma$ acts affinely between fibers.
	\end{definition}

	If $\Gamma$ acts freely on $E$, then $M=E/\Gamma$ is a smooth manifold,
	and $E\to M$ is a normal covering with deck
	transformation group $\Gamma$.

	We now extend the Fukaya--Yamaguchi fibration theorem \cite{fukaya1991almost} to the present setting,
	obtaining smooth affine bundles over the limit orbifold $X/\Gamma$.
	This implies Theorem~\ref{fibration}.

	\begin{theorem}[Fibration Theorem]\label{thm:affine-seifert-fibration}
		Under the hypotheses and notation of Theorem~\ref{thm: limit orbifold},
		after passing to a subsequence, the following hold for all
		sufficiently large $i$.
		\begin{enumerate}[(1)]
			\item There exist smooth affine bundles
			\[
			f_i:M_i\longrightarrow X/\Gamma
			\]
			with $(n-m)$-dimensional infranilmanifold fibers $F_i$.
			Moreover, the maps $f_i$ can be chosen to be $\tau_i$-GH approximations
			with $\tau_i\to0$.
			\item There is an exact sequence
			\[
			1\longrightarrow\pi_1(F_i)
			\longrightarrow\pi_1(M_i)
			\longrightarrow\Gamma\longrightarrow1,
			\]
			and the universal cover $\widetilde M_i$ is diffeomorphic to $\R^n$.
			\item If the $M_i$ are $\CBA(0)$, then each $F_i$ is affinely diffeomorphic
			to a closed flat manifold.
			\item Let $K_0$ be the ineffective kernel of the $\Gamma$-action
			on $X$. Then (1)--(3) also hold with $\Gamma$ and $F_i$
			replaced by $\Gamma/K_0$ and $F_i/K_0$, respectively.
		\end{enumerate}
	\end{theorem}

	\begin{proof}
		\textit{(1)}
		Let $g_i$ be the locally Lipschitz Riemannian metric on $M_i$. Fix a sufficiently small $\epsilon_0>0$ and choose smoothing metrics
		$h_i$ as in Theorem~\ref{thm:hz-smoothing}, with
		$e^{-\epsilon_0}g_i\leq h_i\leq e^{\epsilon_0}g_i$. We first construct the affine fibrations on the frame bundles $F(M_i):=F_{h_i}(M_i)$.

		Following \cite[proof of Theorem~1.7]{HZ1}, define $\bar g_i$ and
		$\bar h_i$ on $F(M_i)$ using the connection
		$\nabla^{h_i}$, horizontal metrics $g_i$ and $h_i$, respectively,
		and a fixed bi-invariant vertical metric, making the horizontal
		and vertical spaces orthogonal.
		Then $\bar g_i$ is a locally Lipschitz metric and
		$(F(M_i),\bar g_i)/O(n)=(M_i,g_i)$.
		By the frame-bundle construction in
		\cite[proof of Theorem~1.7]{HZ1}, after passing to a
		subsequence, we have
		\begin{equation}\label{eq:frame-equivariant-limits}
			\begin{aligned}
				(F(M_i),\bar g_i,O(n))
				&\xrightarrow{\mathrm{eqGH}}(Y,\bar g,O(n)),\\
				(F(M_i),\bar h_i,O(n))
				&\xrightarrow{\mathrm{eqGH}}(Y_h,h_Y,O(n)),
			\end{aligned}
		\end{equation}
		and $(Y,\bar g)/O(n)\cong (X/\Gamma,d_\infty)$.
		Here $Y$ and $Y_h$ are smooth $O(n)$-manifolds, with $\bar g$ of
		class $C^{0,1}$ and $h_Y$ smooth. The identity maps from $(F(M_i),\bar h_i)$ to
		$(F(M_i),\bar g_i)$ are $e^{\epsilon_0/2}$-bi-Lipschitz.
		After passing to a further subsequence, the identity maps
		converge to an $O(n)$-equivariant $e^{\epsilon_0/2}$-bi-Lipschitz homeomorphism
		$J:(Y_h,h_Y)\longrightarrow(Y,\bar g)$.

		Choose a smooth $O(n)$-invariant metric on $Y$ sufficiently close
		to $\bar g$. For sufficiently small $\epsilon_0$, center-of-mass smoothing
		\cite[Theorem~5.1 and Section~5.2]{karcher1977riemannian}
		yields smooth $O(n)$-equivariant diffeomorphisms
		$\psi_i:Y_h\to Y$ converging uniformly to $J$.

		By the joint convergence in \eqref{eq:frame-equivariant-limits},
		we may choose continuous $O(n)$-equivariant GH approximations
		$a_i:(F(M_i),\bar h_i)\to(Y_h,h_Y)$ such that
		$J\circ a_i:(F(M_i),\bar g_i)\to(Y,\bar g)$ are also GH approximations.
		Applying \cite[Theorem~2.6 and Proposition~3.6]{cheeger1992nilpotent}
		to $a_i$ yields smooth $O(n)$-equivariant affine fibrations
		$\widehat\Pi_i:F(M_i)\to Y_h$ with infranil fibers, satisfying
		\[\sup_{u\in F(M_i)} d_{h_Y}(\widehat\Pi_i(u),a_i(u))\to0\]
		by \cite[(2.6.7)]{cheeger1992nilpotent}.
		Since $\psi_i\to J$ uniformly, the maps $\Pi_i:=\psi_i\circ\widehat\Pi_i$ are GH approximations from
		$(F(M_i),\bar g_i)$ to $(Y,\bar g)$. Their $O(n)$-quotients $f_i:M_i\to X/\Gamma$ are $\tau_i$-GH approximations with $\tau_i\to0$.

		To construct the associated bundle over $X$, we use the
		equivariant limit of the pseudo-covers $B_{i/2}(0_i)$ in \eqref{eq:pseudo-cover-equivariant-limit}
		to identify $Y$ as a quotient of $F(\widetilde X)$.
		By \cite[proof of Theorem~1.7]{HZ1}, after passing to a further
		subsequence, the frame bundles $F(B_{i/2}(0_i))$ with the lifts of
		$\bar g_i$ and $\bar h_i$ converge to
		$(F(\widetilde X),\widetilde{\bar g})$ and
		$(F(\widetilde X_h),\widetilde{\bar h})$
		in $C^{0,1/2}_{\mathrm{loc}}$ and
		$C^\infty_{\mathrm{loc}}$, respectively. Here $(\widetilde X_h,\tilde h)$ is the
		smooth limit of $(B_{i/2}(0_i),\tilde{h}_i)$.

		Notice that $(Y,\bar g)=(F(\widetilde X),\widetilde{\bar g})/\tilde G$.
		The identity maps on $F(B_{i/2}(0_i))$ between the two lifted frame
		metrics are uniformly bi-Lipschitz and commute with the
		pseudo-actions. Their limits conjugate the two limiting actions,
		identifying the auxiliary limit group with $\tilde G$. Hence
		$(Y_h,h_Y)=(F(\widetilde X_h),\widetilde{\bar h})/\tilde G$.
		As a closed subgroup of $\isom(\widetilde X_h,\tilde h)$, $\tilde G$ acts properly
		and freely on $F(\widetilde X_h)$, and hence also on $F(\widetilde X)$.
		Both $\tilde{G}$-actions commute with $O(n)$-actions.
		Since $\dim\tilde G=n-m$, the fibers of $\Pi_i$ have dimension $n-m$.

		Let $Q:=F(\widetilde X)/\tilde G_0$.
		The proper, free $\tilde G$-action gives a principal $\Gamma$-cover
		$\rho:Q\to Y$, while \eqref{eq:FY splitting} shows that the right
		$O(n)$-action on $Q$ is free. The following diagram commutes:
		\[
		\begin{tikzcd}
			F(\widetilde X)
			\arrow[r,"/\tilde G_0"] \arrow[d,"/O(n)"']
			& Q \arrow[r,"/\Gamma"] \arrow[d,"/O(n)"']
			& Y \arrow[d,"/O(n)"]
			\\
			\widetilde X \arrow[r,"/\tilde G_0"']
			& X \arrow[r,"/\Gamma"']
			& X/\Gamma.
		\end{tikzcd}
		\]
		Lift the smooth structure and metric $\bar g$ from $Y$ to $Q$, and give
		$X$ the quotient smooth structure.
		Then $Q\to X$ is a smooth principal $O(n)$-bundle,
		which is trivial since $X$ is contractible.
		By \cite[Theorem~2.2]{matveev2017regularity}, this smooth structure is
		$C^{1,1}$-compatible with the one in Theorem~\ref{thm: limit orbifold},
		since the quotient metric is $C^{0,1}$ and induces the distance on $X$.

		Denote the infranil fiber of $\Pi_i$ by
		$F_i=\widehat\Lambda_i\backslash H_i$.
		The pullback space $F(M_i)\times_Y Q:=\{(u,q)\in F(M_i)\times Q:
		\Pi_i(u)=\rho(q)\}$ fits into the commutative diagram
		\[
		\begin{tikzcd}
			F(M_i)\times_Y Q
			\arrow[r,"\operatorname{pr}_1"] \arrow[d,"\operatorname{pr}_2"']
			& F(M_i) \arrow[d,"\Pi_i"] \\
			Q \arrow[r,"\rho"] & Y,
		\end{tikzcd}
		\]
		whose vertical maps are smooth affine bundles with fiber $F_i$.
		The actions
		$(u,q)A=(uA,qA)$ for $A\in O(n)$ and
		$\gamma(u,q)=(u,\gamma q)$ for $\gamma\in\Gamma$ commute and are
		affine between the fibers. Taking the diagonal $O(n)$-quotient
		gives a smooth $\Gamma$-equivariant affine bundle
		\[
		\begin{aligned}
			p_i:E_i\equiv\bigl(F(M_i)\times_YQ\bigr)/O(n)
			&\longrightarrow X\equiv Q/O(n),\\
			[u,q]&\longmapsto[q],
		\end{aligned}
		\]
		with fiber $F_i$. The projection
		$F(M_i)\times_YQ\to F(M_i)$ is the $O(n)$-equivariant pullback of
		$\rho$. Taking $O(n)$-quotients gives a normal $\Gamma$-cover $E_i\to M_i$.
		Hence $f_i$ is induced by $p_i$.

		\medskip
		\noindent\textit{(2)} Since $X\cong\R^m$ is contractible, the bundle $p_i$ is trivial.
		Thus $\pi_1(E_i)\cong\pi_1(F_i)$, and the normal $\Gamma$-covering
		$E_i\to M_i$ gives the required exact sequence.
		Since $H_i$ is the universal cover of $F_i$ and is diffeomorphic to
		$\R^{n-m}$, we also have
		$\widetilde M_i\cong X\times H_i\cong\R^n$.

		\medskip
		\noindent\textit{(3)} Suppose that the $M_i$ are $\CBA(0)$.
		The universal cover $\widetilde M_i$ is a proper $\CAT(0)$ space
		on which $\pi_1(M_i)$ acts freely, properly and cocompactly. By (2) and the solvable subgroup theorem \cite[Theorem~II.7.8]{bridson2013metric},
		$\pi_1(F_i)$ is virtually abelian. Thus the lattice $\widehat\Lambda_i\cap H_i$ has an abelian subgroup of finite index. It follows that $H_i$ is abelian, and isomorphic to $\R^{n-m}$ as a Lie group. Hence $F_i$ is affinely diffeomorphic to a closed flat manifold.

		\medskip
		\noindent\textit{(4)} Since $K_0$ acts freely and affinely along the fibers, $p_i$
		descends to a $\Gamma/K_0$-equivariant affine bundle
		$E_i/K_0\to X$ with infranil fiber $F_i/K_0$.
		The map $E_i/K_0\to M_i$ is a normal $\Gamma/K_0$-cover, so
		the remaining conclusions follow from the arguments in (1)--(3).
	\end{proof}

	For each $x\in X$, we have
	\[
	f_i^{-1}([x])\cong p_i^{-1}(x)/\Gamma_x.
	\]
	Since $\Gamma$ acts freely on $E_i$, the finite stabilizer $\Gamma_x$
	acts freely and affinely on $p_i^{-1}(x)$. Hence each point fiber is an
	infranilmanifold and, in the $\CBA(0)$ case, is diffeomorphic to a
	closed flat manifold. Theorem~\ref{fibration} then follows, since otherwise
	we could choose a subsequence of fixed dimension contradicting
	Theorem~\ref{thm:affine-seifert-fibration}.

	For smooth limits, we obtain the following conclusion.

	\begin{corollary}\label{flat-fibers}
		Let $(M_i^n,d_i,\fm_i)$ be compact $n$-dimensional
		$\RCD(K,N)\cap\CBA(0)$ spaces without boundary converging in the
		GH sense to a closed smooth Riemannian manifold $(B^m,g)$.
		Then, for all sufficiently large $i$, there exist smooth affine bundles
		$f_i:M_i\to B$ with fibers diffeomorphic to closed flat
		$(n-m)$-manifolds. Moreover, the maps $f_i$ can be chosen to be
		$\varepsilon_i$-GH approximations with $\varepsilon_i\to0$.
	\end{corollary}

	\begin{proof}
		After normalizing the measures, this follows from
		Theorem~\ref{thm:affine-seifert-fibration}(1), (3) and (4).
	\end{proof}

	Theorem~\ref{thm:affine-seifert-fibration} also gives the following corollary.

	\begin{corollary}
		There exists $\varepsilon=\varepsilon(K,N,D)>0$ such that every $n$-dimensional compact $\RCD(K,N)\cap\CBA(\varepsilon)$ space without boundary and of diameter at
		most $D$ has a universal cover diffeomorphic to $\R^n$.
	\end{corollary}

	\subsection{Affine bundles and manifold finiteness} \label{sec:diffeomorphism-finiteness}

	We consider affine bundles over developable orbifolds as in
	Definition~\ref{def:smooth-orbifold-fibration}.
	We write $[X/L]$ for the quotient orbifold and $X/L$ for its underlying space.

	\begin{definition}[Affine isomorphism]\label{def:affine-fibration-isomorphism}
		An \emph{affine isomorphism} between smooth affine bundles
		$f_j:\mathcal M_j\to[X_j/L_j]$, $j=1,2$, over smooth developable
		orbifolds is a pair of orbifold diffeomorphisms
		\[
		\Phi:\mathcal M_1\longrightarrow\mathcal M_2,\qquad
		h:[X_1/L_1]\longrightarrow[X_2/L_2]
		\]
		such that $f_2\circ\Phi=h\circ f_1$ and the local lifts of $\Phi$
		are affine on each fiber. If the bundles have the same base
		$[X/L]$ and $h=\mathrm{id}_{[X/L]}$, we call $\Phi$
		an \emph{affine isomorphism over $[X/L]$}.
	\end{definition}
	
	Let $f:\mathcal M\to[X/L]$ be a smooth affine bundle given by an
	$L$-equivariant bundle $p:E\to X$ as in Definition~\ref{def:smooth-orbifold-fibration}.
	We say that $f$ has \emph{closed flat fiber} if the model fiber of $p$
	is affinely diffeomorphic to $\R^k/\Pi$ with its standard affine structure,
	where $\Pi$ is a Bieberbach group.

	Recall that a $\CAT(0)$ group is a group acting properly and
	cocompactly by isometries on a proper $\CAT(0)$ space.

	We next prove a uniform finiteness theorem for affine bundles with closed
	flat fibers over a fixed orbifold $[X/L]$.
	The proof uses the following algebraic fact.
	Fix a finitely presented group $S=\langle x_1,\ldots,x_a\mid R_1,\ldots,R_b\rangle$.
	Given an extension $1\to K\to E\to S\to1$, choose a lift $y_j\in E$
	of each $x_j$. Let $\alpha_j\in\operatorname{Aut}(K)$ be conjugation action on $K$
	by $y_j$, and put $c_\ell=R_\ell(y_1,\ldots,y_a)\in K$.
	These data determine the extension up to an isomorphism inducing the
	identity on both $K$ and $S$.

	Indeed, let $P$ be the group obtained by adjoining generators
	$t_1,\ldots,t_a$ to $K$ with the relations
	\[
	t_j u t_j^{-1}=\alpha_j(u)\quad(u\in K),\qquad
	R_\ell(t_1,\ldots,t_a)=c_\ell.
	\]
	Sending $t_j$ to $y_j$ and each $u\in K$ to itself defines a surjection
	$\varphi:P\to E$. The conjugation relations make $K$ normal in $P$,
	and the quotient $P/K$ has the chosen presentation of $S$.
	The induced map $P/K\to E/K$ is therefore an isomorphism. It follows
	that $\ker\varphi\subset K$, and $\varphi(u)=u$ for $u\in K$ shows
	that $\ker\varphi$ is trivial.

	In particular, if $K$ is finite, then $E$ is finitely presented and
	there are at most $|\operatorname{Aut}(K)|^a|K|^b$ equivalence classes
	of extensions of $S$ by $K$.

	\begin{theorem}\label{thm:fixed-base-affine-finiteness}
		Let $L$ be a finitely presented group and $k\geq0$. Then there exists a
		constant $A(L,k)$ with the following property. For every
		proper cocompact smooth action of $L$ on a contractible manifold
		$X$, there are at most $A(L,k)$ smooth affine bundles
		$f:\mathcal M\to[X/L]$ with $k$-dimensional closed flat fiber $F$,
		compact orbifold total space $\mathcal M$, and $\CAT(0)$ orbifold
		fundamental group $\pi_1^{\mathrm{orb}}(\mathcal M)$, up to affine
		isomorphisms over $[X/L]$.
	\end{theorem}

	\begin{proof}
		When $k=0$, take $A(L,0)=1$. Assume $k\geq1$.
		Let $G=\pi_1^{\mathrm{orb}}(\mathcal M)$ and $\Pi=\pi_1(F)$, and let
		$\Lambda\cong\Z^k$ be the translation lattice of $\Pi$.
		Since $X$ is contractible, the associated bundle $E\to X$ has
		$\pi_1(E)\cong\Pi$. The orbifold covering $E\to[E/L]=\mathcal M$
		therefore gives
		$1\longrightarrow\Pi\longrightarrow G\longrightarrow L\longrightarrow1$.
		The subgroup $\Lambda$ is characteristic in $\Pi$, hence normal in $G$.
		Set $H=\Pi/\Lambda$ and $Q=G/\Lambda$.
		Then
		\begin{equation}\label{eq:affine-fibration-extensions}
			\begin{split}
				1&\longrightarrow H\longrightarrow Q\longrightarrow L
				\longrightarrow1,\\
				1&\longrightarrow\Lambda\longrightarrow G\longrightarrow Q
				\longrightarrow1.
			\end{split}
		\end{equation}
		We first show that for fixed $L$ and $k$, only finitely many such pairs
		of extensions can occur.

		Since the holonomy group $H$ of the $k$-dimensional Bieberbach group
		$\Pi$ has order at most $C(k)$,
		the argument preceding the theorem leads to only finitely many
		possibilities for the first extension.
		Fix one such extension and choose a finite presentation
		\[
		Q=\langle q_1,\ldots,q_a\mid R_1,\ldots,R_b\rangle.
		\]

		Since $\Lambda$ is abelian, conjugation defines a homomorphism
		\[
		\rho:Q\longrightarrow\mathrm{GL}(k,\Z),\qquad
		\rho(g\Lambda)(\lambda)=g\lambda g^{-1}.
		\]
		Choose a proper cocompact isometric action of $G$ on a proper $\CAT(0)$ space.
		Every element of $G$ is semisimple by \cite[Proposition~II.6.10(2)]{bridson2013metric}.
		Since $G$ normalizes $\Lambda$, Theorem~\ref{t:flat-torus-theorem}
		gives an isometric action of $G$ on the $\R^k$ factor of $\Min(\Lambda)$,
		where $\Lambda$ acts as a full lattice of translations.
		In a lattice basis, the linear part of each $g\in G$ on $\R^k$ is
		$\rho(g\Lambda)$. By \cite[Theorem~II.7.1(5)]{bridson2013metric},
		$C_G(\Lambda)$ has finite index in $G$, hence
		$\rho(Q)\cong G/C_G(\Lambda)$ is finite.

		By the Jordan--Zassenhaus theorem \cite[Theorem~2.6]{Reiner1970},
		$\mathrm{GL}(k,\Z)$ has only finitely many conjugacy classes of finite
		subgroups. After a change of basis in $\Lambda$, the image of $\rho$
		is therefore one of finitely many fixed subgroups of $\mathrm{GL}(k,\Z)$. For each such subgroup, there are only finitely many choices for the images of
		$q_1,\ldots,q_a$, and these determine $\rho$.

		Fix one such $\rho$ and use the chosen lattice basis as coordinates
		on the $\R^k$ factor of $\Min(\Lambda)$. After multiplying a lift of $q_j$
		on the left by a suitable element of $\Lambda$, we may choose lifts $g_j\in G$ acting on $\R^k$ by
		\[
		g_j(u)=\rho(q_j)u+t_j,\qquad t_j\in[0,1)^k.
		\]
		For each relator $R_\ell$, the element $R_\ell(g_1,\ldots,g_a)$
		belongs to $\Lambda$ and has translation vector $n_\ell\in\Z^k$.
		Composing the affine maps in the word $R_\ell$ expresses $n_\ell$
		as a linear function of $t_1,\ldots,t_a$ determined by $\rho$ and
		$R_\ell$. Since the $t_j$ lie in the unit cube, each $n_\ell$ lies
		in a bounded subset of $\Z^k$ and takes only finitely many values.

		By the presentation preceding the theorem, $\rho$ and the tuple
		$(n_1,\ldots,n_b)$ determine the extension $1\to\Lambda\to G\to Q\to1$.
		Thus, for fixed $L$ and $k$, only finitely many pairs of extensions
		can occur in \eqref{eq:affine-fibration-extensions}.

		To finish the proof, we construct an affine isomorphism over $[X/L]$
		between any two bundles $f_j:\mathcal M_j\to[X/L]$, $j=1,2$, with
		the same extension data in \eqref{eq:affine-fibration-extensions}.
		We identify their groups $\Lambda$, $G$, and $Q$, as well as their
		quotient maps $Q\to L$. We let $Q$ act on $X$ through its image in $L$.
		
		Since $X$ is contractible, the pullback bundles $E_j\to X$ are affinely
		trivial. Lifting an affine trivialization for each $j$ identifies the
		orbifold universal cover $\widetilde{\mathcal M}_j$ with $\R^k\times X$.
		Choose coordinates on both $\R^k$ factors in which
		$\lambda\in\Lambda\cong\Z^k$ acts by $u\mapsto u+\lambda$.
		Let $g\in G$ have images $q\in Q$ and $\ell\in L$. On
		$\widetilde{\mathcal M}_j$, $g$ lifts the action of $\ell$ on $E_j$
		and hence maps the fiber over $x$ affinely onto the fiber over $qx=\ell x$.
		As above, the linear part of the $g$-action on $\R^k$ is $\rho(q)$. Thus
		\begin{equation}\label{eq:affine-bundle-actions}
			g\cdot_j(u,x)=\bigl(\rho(q)u+a_g^{(j)}(x),qx\bigr),
			\qquad j=1,2,
		\end{equation}
		where $a_g^{(j)}:X\to\R^k$ is the smooth translation term.

		Since $a_{\lambda g}^{(j)}=a_g^{(j)}+\lambda$ for $\lambda\in\Lambda$,
		the difference $v_q:=a_g^{(2)}-a_g^{(1)}$ depends only on $q$.
		For $q,r\in Q$, direct calculation gives
		\begin{align}\label{eq:cocycle}
			v_{qr}(x)=v_q(rx)+\rho(q)v_r(x).
		\end{align}
		Since $Q\to L$ has finite kernel $H$, the $Q$-action on $X$ is proper
		and cocompact. Choose a nonnegative $\chi\in C_c^\infty(X)$ with
		$\sum_{r\in Q}\chi(r^{-1}x)=1$ and define a smooth map $\beta:X\to\R^k$ by
		\[
		\beta(x):=\sum_{r\in Q}\chi(r^{-1}x)v_r(r^{-1}x).
		\]
		Applying \eqref{eq:cocycle}, we obtain
		\begin{align}
			\beta(qx)
			&=\sum_{r\in Q}\chi(r^{-1}x)v_{qr}(r^{-1}x) \notag\\
			&=\sum_{r\in Q}\chi(r^{-1}x)
			\bigl(v_q(x)+\rho(q)v_r(r^{-1}x)\bigr) \notag\\
			&=v_q(x)+\rho(q)\beta(x).\label{eq:translation-equivariance}
		\end{align}
		By \eqref{eq:affine-bundle-actions} and \eqref{eq:translation-equivariance},
		the fiberwise translation
		\[
		\widetilde{\mathcal M}_1\longrightarrow\widetilde{\mathcal M}_2,
		\qquad (u,x)\longmapsto(u+\beta(x),x)
		\]
		is $G$-equivariant and descends to an affine isomorphism
		$\mathcal M_1\to\mathcal M_2$ over $[X/L]$.
	\end{proof}

	Recall that $\Neg^0(K,N,D)$ consists of all compact
	$\RCD(K,N)\cap\CBA(0)$ spaces without boundary of diameter at most $D$.
	For the rest of this section, we normalize the reference measure on
	each compact space to have total mass one.

	\begin{theorem}[Diffeomorphism finiteness]\label{thm:manifold-finiteness}
		Given $K\in\R$, $N>1$ and $D>0$, there exists a constant
		$Q=Q(K,N,D)$ such that $\Neg^0(K,N,D)$ contains at most
		$Q$ diffeomorphism types.
	\end{theorem}

	\begin{proof}
		Suppose that $\Neg^0(K,N,D)$ contains a sequence of pairwise non-diffeomorphic manifolds $M_i$. 
		Pass to a subsequence of fixed dimension converging in the mGH sense.
		Theorems~\ref{thm: limit orbifold} and~\ref{thm:affine-seifert-fibration} give smooth affine bundles
		$M_i\to[X/L]$ with closed flat fibers over a fixed smooth developable orbifold, where $X$ is a proper $\CAT(0)$ manifold.
		Since $L$ acts properly and cocompactly on $X$, it is finitely presented \cite[Corollary~I.8.11]{bridson2013metric}.
		Since each $\pi_1(M_i)$ is a $\CAT(0)$ group by Theorem~\ref{Hadamard}, Theorem~\ref{thm:fixed-base-affine-finiteness} gives two
		affinely isomorphic bundles, hence diffeomorphic total spaces, a contradiction.
	\end{proof}

	\subsection{Limit orbifolds and uniform finiteness}\label{subsec:limit-orbifold-finiteness}

	Fix $K\in\R$, $N>1$ and $D>0$ throughout this subsection.

	For a sequence $(M_i,d_i,\fm_i)\in\Neg^0(K,N,D)$ converging in the
	mGH sense to $X_\infty$, consider an equivariant subsequential limit
	of its universal covers
	\begin{equation}\label{eq:base-equivariant-limit}
		(\widetilde M_i,\pi_1(M_i))
		\xrightarrow{\mathrm{eqGH}}(\tilde X,\tilde G).
	\end{equation}
	Let $\tilde G_0$ be the identity component of $\tilde G$, and put
	\begin{equation}\label{eq:limit-orbifold-data}
		X=\tilde X/\tilde G_0,\qquad
		\Gamma=\tilde G/\tilde G_0,\qquad
		K_0=\ker\bigl(\Gamma\longrightarrow\Isom(X)\bigr).
	\end{equation}
	By Theorem~\ref{thm: limit orbifold}, $X_\infty=X/\Gamma$, where
	$\Gamma$ acts properly and cocompactly by isometries on the
	geodesically complete $\CAT(0)$ manifold $X$. We give $X$ the
	quotient smooth structure constructed in the proof of
	Theorem~\ref{thm:affine-seifert-fibration}.

	Let $\mathcal O(K,N,D)$ consist of all quotient orbifolds
	$[X/\Gamma]$ arising in this way and their effective reductions
	$[X/(\Gamma/K_0)]$.

	\begin{theorem}[Affine bundle finiteness]
		\label{thm:uniform-affine-finiteness}
		There are at most $C=C(K,N,D)$ affine isomorphism classes of smooth
		affine bundles
		\[
		f:\mathcal M\longrightarrow\mathcal O,\qquad
		\mathcal O\in\mathcal O(K,N,D),
		\]
		with compact orbifold total space $\mathcal M$, $\CAT(0)$ orbifold fundamental
		group $\pi_1^{\mathrm{orb}}(\mathcal M)$, and closed flat fiber of
		dimension $0\leq k\leq\lfloor N\rfloor$. In particular, there are only finitely many orbifold diffeomorphism types in $\mathcal O(K,N,D)$.
	\end{theorem}

	To prove Theorem~\ref{thm:uniform-affine-finiteness}, we need a manifold
	cover of uniformly bounded degree for each orbifold in $\mathcal O(K,N,D)$.
	We begin by bounding the order of the ineffective kernel $K_0$.

	\begin{lemma}\label{lem:canonical-ineffective-kernel}
		There is an integer $B_N$ depending only on $N$ such that, for every
		equivariant limit as in \eqref{eq:base-equivariant-limit}, the ineffective
		kernel $K_0$ from \eqref{eq:limit-orbifold-data} satisfies $|K_0|\leq B_N$.
	\end{lemma}

	\begin{proof}
		Let $(M_i)$ be a sequence as in \eqref{eq:base-equivariant-limit} and set $G_i=\pi_1(M_i)$.
		By \cite[Theorem~4.2]{fukaya1994isometry}, there exist normal subgroups $A_i\triangleleft G_i$ such that
		\[
		(\widetilde M_i,\tilde{x}_i,A_i)\xrightarrow{eqGH}(\tilde X,\tilde{x},\tilde G_0),
		\]
		where each $A_i$ is generated by elements with sufficiently small displacement at $\tilde{x}_i$.
		It then follows from Theorem~\ref{margulislem} and the Solvable Subgroup
		Theorem \cite[Theorem~II.7.8]{bridson2013metric} that $A_i$ is finitely generated and virtually abelian. Since $G_i$ is torsion-free, $A_i$ is a Bieberbach group.
		Pass to a subsequence so that $\rank(A_i)\equiv r\leq\lfloor N\rfloor$.
		The translation lattice $\Lambda_i\cong\Z^r$ has uniformly bounded index in $A_i$, and is normal in $G_i$.
		Thus, after passing to a subsequence, the equivariant limit of $\Lambda_i$ is a closed
		finite-index subgroup of $\tilde G_0$, and equals $\tilde G_0$
		by connectedness.

		Since $G_i$ normalizes $\Lambda_i$, the centralizer $C_i=C_{G_i}(\Lambda_i)$
		has finite index in $G_i$ by \cite[Theorem~II.7.1(5)]{bridson2013metric}.
		Conjugation identifies $G_i/C_i$ with a finite subgroup of
		$\operatorname{Aut}(\Lambda_i)\cong\mathrm{GL}(r,\Z)$.
		Since $r\leq\lfloor N\rfloor$, we have $[G_i:C_i]\leq B_N$ for some
		integer $B_N$ depending only on $N$.
		After passing to a further subsequence, $C_i$ converges equivariantly to a
		closed normal subgroup $C\triangleleft\tilde G$ with
		$\tilde G_0\subset C$ and $[\tilde G:C]\leq B_N$.
		Since $C_i$ centralizes $\Lambda_i$, $C$ centralizes $\tilde G_0$.

		Since $\tilde G_0\subset C$ and $K_0\subset \Gamma=\tilde G/\tilde G_0$, we have a homomorphism
		\[
		\theta:K_0\longrightarrow\tilde G/C,\qquad g\tilde G_0\longmapsto gC.
		\]
		Suppose $g\tilde G_0\in\ker\theta$. Then $g\in C$, and
		$g$ acts trivially on the $X$ factor of \eqref{eq:FY splitting}
		because $g\tilde G_0\in K_0$. On the $\R^k$ factor, $g$ commutes
		with every translation and is therefore itself a translation.
		Thus $g\in\tilde G_0$, and $\theta$ is injective. In particular,
		$|K_0|\leq[\tilde G:C]\leq B_N$.
	\end{proof}

	\begin{proposition}[Uniform manifold covers]\label{prop:uniform-manifold-covers}
		There exists a constant $q=q(K,N,D)$ such that for every
		$[X/L]\in\mathcal O(K,N,D)$, the group $L$ contains a torsion-free
		normal subgroup $L_0$ with $[L:L_0]\leq q$. Moreover,
		the quotient $B=X/L_0$ is a closed manifold in
		$\Neg^0(K,N,qD)$.
	\end{proposition}

	\begin{proof}
		By Theorem~\ref{thm:manifold-finiteness}, the fundamental groups of
		spaces in $\Neg^0(K,N,D)$ fall into finitely many isomorphism
		classes. Let $\mathscr G$ be a set of representatives.
		For each $G\in\mathscr G$, fix a representative $M$ with $\pi_1(M)=G$.
		The group $G$ is finitely generated and torsion-free. Let
		\[
		A:=\{g\in G:x\mapsto d(x,gx)\text{ is constant on }\widetilde M\}.
		\]
		By \cite[Theorem~II.6.15 and Corollary~II.7.6]{bridson2013metric},
		$A$ is a finitely generated free abelian normal subgroup of $G$.
		By \cite[Theorem~II.7.1(5)]{bridson2013metric}, we may choose
		for each $G\in\mathscr G$ a finite-index subgroup
		\[
		G^*=A\times H\leq G,\qquad r_G\equiv [G:G^*]<\infty.
		\]

		Now fix $[X/L]\in\mathcal O(K,N,D)$.
		By Theorem~\ref{thm:affine-seifert-fibration}(2)--(4), there is an exact sequence
		\[
		1\longrightarrow\Pi\longrightarrow G
		\xrightarrow{\;p\;}L\longrightarrow1,
		\]
		where $\Pi$ is a Bieberbach group and $G\in\mathscr G$.
		The translation lattice $\Lambda$ of $\Pi$ is normal in $G$.
		By Theorem~\ref{t:flat-torus-theorem}, $\Min(\Lambda)$ is nonempty,
		closed and convex. It is $G$-invariant by normality and hence equals
		$\widetilde M$ by \cite[Lemma~II.6.20]{bridson2013metric}. 
		Thus $\Lambda\subset A$.

		Since $\Pi/\Lambda$ is finite, every $g\in\Pi\cap G^*$ has a positive
		power in $\Lambda\subset A$. The projection of $g$ to $H$ therefore has
		finite order and is trivial because $H$ is torsion-free. This proves
		$\Pi\cap G^*=\Pi\cap A$. Hence
		\[
		\Delta_0:=p(G^*)\cong\bigl(A/(\Pi\cap A)\bigr)\times H,
		\qquad [L:\Delta_0]\leq r_G.
		\]
		The torsion elements of $\Delta_0$ form a finite normal subgroup $T$.
		By Proposition~\ref{prop:cat0-circumcenter}(2) and normality,
		$\operatorname{Fix}(T)$ is nonempty, closed, convex, and $\Delta_0$-invariant.
		Since $\Delta_0$ acts cocompactly on $X$,
		\cite[Lemma~II.6.20]{bridson2013metric} implies $\operatorname{Fix}(T)=X$.
		Hence $|T|\leq B_N$ by Lemma~\ref{lem:canonical-ineffective-kernel}.

		Since $A/(\Pi\cap A)$ is finitely generated abelian,
		$\Delta_0$ contains a torsion-free subgroup $\Delta_1$ of index $|T|$.
		Thus $[L:\Delta_1]\leq r_G|T|\leq r_GB_N$.
		Let $L_0$ be the kernel of the left multiplication action
		of $L$ on $L/\Delta_1$.
		Then $L_0$ is normal in $L$ and $L_0\subset\Delta_1$.
		Thus $L_0$ is torsion-free and
		\[
		[L:L_0]\leq[L:\Delta_1]!\leq(r_GB_N)!.
		\]
		Set $q:=\max_{G\in\mathscr G}(r_GB_N)!$. In particular, $q=q(K,N,D)$.

		Since $L_0$ acts freely on $X$, the quotient $B=X/L_0$ is a compact
		$\CBA(0)$ manifold. The invariant measure from
		Theorem~\ref{thm: limit orbifold} descends to $B$.
		The local-to-global property then implies that $B$ is $\RCD(K,N)$.
		Finally,
		\[
		\diam B\leq[L:L_0]\,\diam(X/L)\leq qD,
		\]
		which completes the proof.
	\end{proof}

	\begin{proof}[Proof of Theorem~\ref{thm:uniform-affine-finiteness}]
		By Theorem~\ref{thm:fixed-base-affine-finiteness}, it suffices to show that
		$\mathcal O(K,N,D)$ has only finitely many orbifold diffeomorphism types.
		Suppose, to the contrary, that $\mathcal O(K,N,D)$ contains a sequence
		of pairwise non-diffeomorphic orbifolds $\mathcal O_i$.
		By Proposition~\ref{prop:uniform-manifold-covers}, each $\mathcal O_i$
		can be written as $[B_i/\Phi_i]$ with
		$B_i\in\Neg^0(K,N,qD)$ and $|\Phi_i|\leq q$,
		where $\Phi_i$ acts smoothly by measure-preserving isometries.
		After passing to a subsequence, we may assume that the $B_i$ have
		fixed dimension $n$ and converge in the mGH sense, with all $\Phi_i$
		identified with a fixed finite group $\Phi$.

		Let $p_i:\widetilde B_i\to B_i$ be the universal covering, and
		\[
		\widehat G_i:=\bigl\{(f,\tilde f)\in\Phi\times\Isom(\widetilde B_i)
		\bigm| p_i\circ\tilde f=f\circ p_i\bigr\}.
		\]
		Projection to $\Phi$ gives the exact sequence
		\[
		1\longrightarrow\pi_1(B_i)\longrightarrow\widehat G_i
		\longrightarrow\Phi\longrightarrow1.
		\]
		The group $\widehat G_i$ is naturally identified with
		$\pi_1^{\mathrm{orb}}(\mathcal O_i)$ and $[\widetilde{B}_i/\widehat{G}_i]=\mathcal{O}_i$.

		After passing to a subsequence, we obtain a simultaneous
		equivariant limit
		\[
		(\widetilde B_i,\pi_1(B_i),\widehat G_i)
		\xrightarrow{eqGH}(\tilde Z,\tilde G,\widehat G).
		\]
		We take this limit with the $\Phi$-factor fixed.
		Let $b_i=p_i(\tilde b_i)$, where $\tilde b_i\in\widetilde B_i$ is the chosen basepoint.
		For each $f\in\Phi$, lifting a geodesic from $b_i$ to $fb_i$ gives a lift $\tilde f_i$ of $f$ with $d(\tilde b_i,\tilde f_i\tilde b_i)=d(b_i,fb_i)\leq qD$.
		The pairs $(f,\tilde f_i)$ therefore have a subsequential limit in
		$\widehat G$ projecting to $f$.
		Thus $\widehat G\to\Phi$ is surjective with
		kernel $\tilde G$. Since $\Phi$ is finite, $\widehat G_0=\tilde G_0$. Set
		\[
		Z=\tilde Z/\tilde G_0,\qquad \Gamma=\tilde G/\tilde G_0,\qquad
		L=\widehat G/\tilde G_0.
		\]
		The projection to $\Phi$ induces the exact sequence
		\begin{align*}
			1\to\Gamma\to L\to\Phi\to1.
		\end{align*}
		By Theorem~\ref{thm: limit orbifold}, $Z$ is a $\CAT(0)$ manifold
		on which $\Gamma$, and hence $L$, acts properly and cocompactly.

		By Theorem~\ref{thm:hz-smoothing}, we may choose $\Phi$-invariant
		smoothing metrics on the $B_i$ at a common small scale.
		As in the proof of Theorem~\ref{thm:affine-seifert-fibration},
		we apply \cite[Theorem~2.6 and Proposition~3.6(3)]{cheeger1992nilpotent}
		to obtain an $O(n)\times\Phi$-equivariant affine fibration
		$F(B_i)\to Y=F(\tilde Z)/\tilde G$.
		Let $Q=F(\tilde Z)/\tilde G_0$, so that $Q\to Y$ is a principal
		$\Gamma$-cover. The group $L$ acts on the pullback space $P_i:=F(B_i)\times_Y Q$ by $\ell\cdot(u,v)=(\bar\ell u,\ell v)$, where $\bar\ell=\ell\Gamma\in\Phi$.
		The group $O(n)$ acts diagonally on $P_i$, and the projection
		$P_i\to Q$ induces a smooth $L$-equivariant affine bundle
		\[
		E_i=P_i/O(n)\longrightarrow Q/O(n)=Z.
		\]
		Also, the projection $P_i\to F(B_i)$ is the pullback of the principal
		$\Gamma$-cover $Q\to Y$ and hence induces a diffeomorphism
		$P_i/\Gamma\to F(B_i)$. On taking the $O(n)$-quotients, we obtain a
		$\Phi$-equivariant diffeomorphism $E_i/\Gamma\to B_i$.
		Thus the quotient of $E_i\to Z$ by $L$ is an affine orbifold bundle
		$\mathcal O_i=[B_i/\Phi]\to[Z/L]$. Its model fiber is affinely
		diffeomorphic to a closed flat manifold by the argument in the proof of
		Theorem~\ref{thm:affine-seifert-fibration}(3).

		The group $L$ is finitely presented because the action on $Z$ is
		proper and cocompact. Each $\widehat G_i$ acts properly and
		cocompactly on the proper $\CAT(0)$ space $\widetilde B_i$.
		By Theorem~\ref{thm:fixed-base-affine-finiteness}, two of these bundles
		are affinely isomorphic, and hence their total orbifolds are
		diffeomorphic. This contradicts the choice of the $\mathcal O_i$.
	\end{proof}
	
	Theorems~\ref{thm:manifold-finiteness} and~\ref{thm:uniform-affine-finiteness}
	together imply Theorem~\ref{t:diffeomorphism-finiteness-CBA(0)}.

	Proposition~\ref{prop:uniform-manifold-covers} also gives the following corollary.
	We equip $X_\infty$ with the full orbifold structure $[X/\Gamma]$, where
	$X$ and $\Gamma$ are defined by \eqref{eq:limit-orbifold-data} for the chosen
	equivariant limit.

	\begin{corollary}[Finite covers with a manifold limit]
		\label{thm:finite-covers-manifold-limit}
		There is a constant $q=q(K,N,D)$ with the following property.
		Let $(M_i,d_i,\fm_i)\in\Neg^0(K,N,D)$ be a sequence
		converging in the mGH sense to $X_\infty$.
		Then, after passing to a subsequence, there exist finite normal
		covers $\pi_i:N_i\to M_i$ of a common degree $r\leq q$ such that
		\[
		(N_i,\hat d_i,\hat{\fm}_i)
		\xrightarrow{\mathrm{mGH}}(B,d_B,\fm_B),
		\]
		where $B\in\Neg^0(K,N,qD)$ is a closed manifold
		admitting a normal orbifold covering
		$B\to X_\infty$ of degree $r$.
		Moreover, for all sufficiently large $i$, there exist smooth affine fiber
		bundle maps $f_i:N_i\to B$ whose fibers are diffeomorphic to closed
		flat manifolds. These maps can be chosen to be $\tau_i$-GH approximations
		with $\tau_i\to0$.
	\end{corollary}

	\begin{proof}
		After passing to a subsequence, we may assume that the $M_i$ have the
		same dimension and that their universal covers converge equivariantly
		as in \eqref{eq:base-equivariant-limit}. By
		Proposition~\ref{prop:uniform-manifold-covers} applied to $[X/\Gamma]$,
		we can choose a torsion-free normal subgroup $\Gamma_0\triangleleft\Gamma$
		of index $r\leq q$ such that $B:=X/\Gamma_0$ is a closed manifold
		of diameter at most $qD$.

		Let $H$ be the inverse image of $\Gamma_0$ under $\tilde G\to\Gamma$.
		Since $\tilde X/H=B$ is compact, $H$ is generated by elements that
		move a fixed basepoint by a uniformly bounded distance.
		By \cite[Theorem~4.2]{fukaya1994isometry}, after passing to a further
		subsequence we obtain normal subgroups $H_i\triangleleft\pi_1(M_i)$
		such that
		\[
		(\widetilde M_i,H_i)\xrightarrow{\mathrm{eqGH}}(\tilde X,H),
		\qquad
		\pi_1(M_i)/H_i\cong\Gamma/\Gamma_0.
		\]
		Thus $N_i:=\widetilde M_i/H_i$ is a normal cover of $M_i$ of degree
		$r$, and quotient convergence gives
		\[
		N_i\xrightarrow{\mathrm{GH}}\tilde X/H=X/\Gamma_0=B.
		\]
		Since $N_i\in\Neg^0(K,N,qD)$, a further subsequence
		converges in the mGH sense to $(B,d_B,\fm_B)$ for some
		measure $\fm_B$ on $B$. By Theorem~\ref{thm:rcd-pmgh-stability}
		and the fact that $B$ is a closed $\mathrm{CBA}(0)$
		manifold, we have
		$(B,d_B,\fm_B)\in\Neg^0(K,N,qD)$.
		The projection $B\to X_\infty$ is a normal orbifold cover of degree $r$.
		Since $H/\tilde G_0=\Gamma_0$ is discrete and $\tilde G_0$ is connected,
		$H_0=\tilde G_0$. Thus $H/H_0=\Gamma_0$ acts freely on $X$.
		Applying Theorem~\ref{thm:affine-seifert-fibration}(1) and~(3) to
		$(N_i)$ gives the asserted affine bundles $f_i:N_i\to B$ and the
		$\tau_i$-GH approximation property.
	\end{proof}

	\appendix

	\section{Exponential map and pseudo cover}\label{sec:pseudo cover}

	We introduce an analogue of the exponential map for geodesic metric spaces and use it to construct a pseudo-cover over an $\RCD+\CBA$ space following Gromov’s idea (see \cite{zbMATH03719944,kapovitch2021mixed}).
	These constructions are used in the fibration arguments of Section~\ref{sec:fibration thm} and the proof of the generalized Cheeger lemma in Appendix~\ref{sec:cheeger lemma}.

	\begin{definition}\label{def of exp}
		Let \(X\) be a geodesic space and \(p \in X\). We define \(\tilde{X}_p\) to be the set of all (linearly reparameterized) local geodesics \(c \colon [0,1] \to X\) issuing from \(p\), together with the constant map \(0_p\) at \(p\). The \emph{exponential map} at \(p\) is the endpoint map
		\[
		\exp_p \colon \tilde{X}_p \to X, \quad c \mapsto c(1).
		\]
	\end{definition}

	The space \(\tilde{X}_p\) generalizes the Riemannian tangent space, though it typically differs from the tangent space \(T_pX\) defined in Definition~\ref{def tangent cone}.

	Let $(X,d,p)$ be a complete pointed $\CBA(k)$ space, and let
	$\mathcal G_p\subset\tilde X_p$ be the set of all local geodesics
	in $X$ issuing from $p$ with length less than $\pi_k$.
	Following \cite{alexander2019alexandrov}, we define a pull-back
	metric on $\mathcal G_p$.

	Equip $\mathcal G_p$ with the uniform topology inherited from
	$C([0,1],X)$. For $\alpha,\beta\in\mathcal G_p$, define
	\begin{equation}\label{eq:pullback metric}
		\hat d(\alpha,\beta):=\inf_\Gamma L(\exp_p\circ\Gamma),
	\end{equation}
	where $\Gamma:[0,1]\to\mathcal G_p$ ranges over continuous paths
	joining $\alpha$ to $\beta$.

	Then $\hat d$ is a length metric on $\mathcal G_p$, and
	$\exp_p:\mathcal G_p\to X$ is a local isometry. In particular,
	$\mathcal G_p$ is locally $\CAT(k)$.
	Every curve $c:[0,1]\to X$ with $c(0)=p$ and $L(c)<\pi_k$
	has a unique lift $\hat c:[0,1]\to\mathcal G_p$ satisfying
	$\hat c(0)=0_p$ and $\exp_p\circ\hat c=c$.
	For each $c\in\mathcal G_p$, we have $\hat d(0_p,c)=L(c)$,
	and the radial path $s\mapsto r_s(c)$, where $r_s(c)(t)=c(st)$,
	is the unique geodesic from $0_p$ to $c$ and depends continuously
	on $c$.
	Applying Lemma \ref{radial lemma} and then passing
	to the completion, we conclude that $\bar B_{\pi_k/2}(0_p)$
	is $\CAT(k)$. See \cite[Theorem~9.50]{alexander2019alexandrov} for more details.

	\begin{theorem}\label{thm: local isometry}
		Let $(X,d)$ be a $\CBA(k)$ space with $p\in X$.\ Then $\exp_p: (\mathcal{G}_p,\hat{d}) \to (X,d)$ is a local isometry.\ Moreover, $\bar{B}_{\pi_k/2}(0_p)$ is a $\CAT(k)$ space.
	\end{theorem}

	\begin{remark}
		By definition, $\exp_p:\mathcal G_p\to X$ is $1$-Lipschitz.
		If $k\leq0$, then $\pi_k=\infty$ and $\exp_p:\tilde{X}_p\to X$
		is a universal covering map \cite[Chapter II.4]{bridson2013metric}.
	\end{remark}

	Let $(X,d,\fm,p)$ be a pointed $\RCD(K,N)\cap\CBA(k)$ space
	with empty boundary, where $K,k\in\R$ and $N\in(1,\infty)$.
	Fix a smooth structure on $X$ compatible with its distance-coordinate
	$C^{1,1}$-structure and pull it back via $\exp_p$, making
	$\exp_p:\mathcal G_p\to X$ a local diffeomorphism.
	The lifted distance charts have the same transition maps, so the
	pullback structure is also compatible with distance coordinates.

	The local pull-backs of $\fm$ under $\exp_p$ agree on overlaps
	and define a Radon measure $\hat{\fm}$ on $\mathcal G_p$, characterized by
	\[
	\hat{\fm}(A)=\fm\bigl(\exp_p(A)\bigr)
	\]
	for every Borel subset $A$ of a local isometry chart.
	Thus $\exp_p$ is a local metric-measure isomorphism.
	For $0<R\leq\pi_k/2$, we use the same notation for the
	restriction of $\hat{\fm}$ to $\bar B_R(0_p)$.

	Define
	\[
	G_R:=
	\left\{
	\gamma \ \middle| \
	\gamma \text{ is a loop at } p \text{ of length} < R
	\right\}\big/\!\sim,
	\]
	where $\gamma\sim\gamma'$ if they are homotopic through loops
	of length at most $R$. Such a homotopy is called an
	\emph{$R$-short homotopy}.

	Every short loop $\gamma$ at $p$ has a unique lift starting at $0_p$;
	let $\hat p_\gamma$ denote its endpoint.
	More generally, every $R$-short homotopy of loops at $p$ lifts uniquely
	to a homotopy of paths in $\bar B_R(0_p)$ starting at $0_p$.
	Discreteness of the fiber $\exp_p^{-1}(p)$ implies that the endpoints
	of the lifted paths are the same. Moreover, any curve in $B_R(0_p)$ is homotopic rel endpoints to
	the unique shortest geodesic connecting its endpoints by a curve
	shortening homotopy.
	Thus two short loops represent the same $R$-short homotopy class
	if and only if their lifts have the same endpoint.
	Also, each $R$-short homotopy class $[\gamma]$ contains a unique
	local geodesic loop, equal to the projection
	of the unique geodesic from $0_p$ to $\hat p_\gamma$.

	Each point $c\in B_R(0_p)$ represents a local geodesic in $X$ starting at $p$.
	For $[\gamma]\in G_R$, let $T_{[\gamma]}(c)$ be the endpoint of the lift
	of $c$ from $\hat p_\gamma$, provided this lift exists and stays in $B_R(0_p)$.
	These maps define a pseudo-action of $G_R$ by isometries between open
	subsets of $B_R(0_p)$.
	When $\hat p_\eta$ lies in the domain of $T_{[\gamma]}$, define the partial
	product $[\gamma][\eta]$ to be the $R$-short homotopy class of loops
	whose lifts from $0_p$ end at $T_{[\gamma]}(\hat p_\eta)$.

	If $c_1,c_2\in B_{R/2}(0_p)$ have the same endpoint in $X$,
	the loop $\gamma:=c_1\cup(-c_2)$ has length less than $R$ and satisfies
	$T_{[\gamma]}(c_2)=c_1$.
	Thus $G_R$ acts transitively on each fiber of $\exp_p$ in $B_{R/2}(0_p)$,
	and $\exp_p$ induces a diffeomorphism
	\[
	B_{R/2}(0_p)/G_R \cong B_{R/2}(p),
	\]
	where the quotient inherits its smooth structure from the pseudo-action.
	The quotient metric may differ from the restriction of $d$ to $B_{R/2}(p)$.

	\begin{remark}\label{rk:pseudo-cover-quotient-matric}
		If $\diam(X)\le D$ and $4D<R\le\pi_k/2$, then $\exp_p$ induces
		an isometry
		\[
		B_{R/2}(0_p)/G_R\cong X.
		\]
		Indeed, for any $y,z\in X$, choose minimizing geodesics
		$\alpha$ from $p$ to $y$ and $\beta$ from $y$ to $z$.
		Since $L(\alpha)+L(\beta)\le 2D<R/2$, their concatenation lifts
		from $0_p$ into $B_{R/2}(0_p)$.
		Let $\hat y,\hat z$ be the endpoints of the lifted segment
		$\hat\beta$. As $\exp_p$ is $1$-Lipschitz and a local isometry,
		\[
		d(y,z)\le \hat d(\hat y,\hat z)
		\le L(\hat\beta)=L(\beta)=d(y,z).
		\]
		Therefore, the quotient metric agrees with $d$.
	\end{remark}

	We call
	\[
	\exp_p\colon
	(\bar B_R(0_p),\hat d,\hat{\fm})
	\longrightarrow (X,d,\fm)
	\]
	a \emph{pseudo-covering}. Set $Y:=(\bar B_R(0_p),\hat d,\hat{\fm})$.
	Since $\bar B_R(0_p)$ is convex in the $\CAT(k)$ space
	$\bar B_{\pi_k/2}(0_p)$, $Y$ is complete and $\CAT(k)$.
	Moreover, $\hat d$ is induced by the pullback Riemannian metric
	$\hat g=\exp_p^*g_X$, which is locally Lipschitz.

	Around each point of $Y$, there is a small closed convex neighborhood that $\exp_p$ maps isometrically onto a convex subset of $X$. By the convex restriction property, these closed neighborhoods are $\RCD(K,N)$.
	By the local-to-global property \cite[Theorem~18]{santos2023fundamental},
	$Y$ is an $\RCD(K,N)$ space.
	If $X$ has essential dimension $n$, then so does $Y$, by
	Theorem~\ref{essdim} and the local metric-measure isomorphisms
	on $B_R(0_p)$.

	\begin{theorem}\label{pseudo cover}
		Let $(X,d,\fm)$ be a boundaryless $\RCD(K,N)\cap \CBA(k)$ space of
		dimension $n$, where $k,K\in\mathbb R$ and $N\in(1,\infty)$, and let
		$p\in X$. Then for any $R\in(0,\pi_k/2]$, the pseudo cover
		$(\bar B_R(0_p),\hat d,\hat{\fm})$ is an $n$-dimensional
		$\RCD(K,N)\cap\CAT(k)$ space.
	\end{theorem}

	We next show that $B_R(0_p)$ is diffeomorphic to $\mathbb R^n$
	for every $R\in(0,\pi_k/2)$. The following theorem deals with a broader class of RCD spaces with positive injectivity radius.

	\begin{theorem}\label{pseudo cover euclidean}
		Let $(X,d,\fm)$ be an $\RCD(K,N)$ space of essential dimension $n$,
		where $K\in\R$ and $N\in(1,\infty)$.
		Let $U\subset X$ be open with $\inj(U)>0$.
		For any $x\in U$ and $R\in(0,\infty]$ satisfying
		$B_R(x)\subset U$ and $R\leq\inj(x)$,
		the ball $B_R(x)$ is diffeomorphic to $\R^n$,
		with $B_\infty(x):=X$.
		In particular, every boundaryless $\RCD(K,N)\cap\CAT(0)$
		space of essential dimension $n$ is diffeomorphic to $\R^n$.
	\end{theorem}

	\begin{proof}
		Set $M:=B_R(x)$ and $r:=d(x,\cdot)$.
		By \cite[Theorem~3.35]{HZ1}, distance charts define a
		$C^{1,1/2}$-structure on $U$, with a H\"older-continuous
		Riemannian metric $g$ inducing $d$.
		Fix a smooth structure compatible with this $C^{1,1/2}$-structure.
		Since $R\leq\inj(x)$, $M\cap \operatorname{Cut}(x)=\emptyset$.
		The angle regularity in \cite[Corollary~4.6]{HZ1}, expressed in
		distance coordinates, therefore implies that
		\[
		r\in C^1(M\setminus\{x\}),
		\qquad |\nabla^g r|_g=1.
		\]

		Choose a smooth coordinate chart $u:O\to u(O)\subset\R^n$, with $x\in O\subset M$ and $u(x)=0$.
		The uniform first-variation formula \cite[(3.77)]{HZ1} implies
		\[
		du_y(\nabla^g r(y))
		=\frac{u(y)}{r(y)}+o(1)
		\qquad\text{as }y\to x.
		\]
		Since $|u(y)|\asymp r(y)$, $\nabla^g r$ points strictly outward
		along the boundary of a sufficiently small closed coordinate
		ball $D\Subset M$ around $x$.

		Set $E:=M\setminus\operatorname{Int}D$. On $M\setminus\{x\}$,
		choose a smooth approximation $V$ of $\nabla^g r$ such that
		$dr(V)>0$ and $V$ points strictly outward along $\partial D$.
		After rescaling $V$ by a positive smooth function, its forward
		flow $\varphi_t$ exists for all $t\geq0$.

		As long as the backward trajectory from $y\in E$ stays in $E$, it lies
		in the compact set $E\cap\{r\leq r(y)\}$, where $dr(V)\geq c_y>0$.
		Since $r\geq0$ and $V$ points strictly outward along $\partial D$,
		the trajectory meets $\partial D$ at a unique finite time, which depends smoothly on $y$ by transversality.
		The flow therefore gives a diffeomorphism
		\[
		\partial D\times[0,\infty)\longrightarrow E,
		\qquad (z,t)\longmapsto\varphi_t(z),
		\]
		and it follows that $M$ is diffeomorphic to $\R^n$.
		
		Finally, if $X$ is a boundaryless $\RCD(K,N)\cap\CAT(0)$ space, then $\inj(x)=\infty$ for all $x\in X$, so taking $U=X$ and $R=\infty$ proves the last assertion.
	\end{proof}

	A similar radial argument yields the following result used in Section \ref{sec:proof1.1}.

	\begin{proposition}\label{prop:cyclic-rcd-vector-bundle}
		Let $X$ be an $n$-dimensional $\RCD(K,N)\cap\CBA(0)$ space without boundary, and suppose $\pi_1(X)=\langle\alpha\rangle\cong\mathbb Z$, where $\alpha$ acts as a hyperbolic isometry on the universal cover $\tilde X$. Then $X$ is diffeomorphic to the total space of a rank-$(n-1)$ vector bundle over $S^1$.
	\end{proposition}

	\begin{proof}
		Let $A\subset\tilde X$ be an axis of $\alpha$ and let
		$\tilde P\colon\tilde X\to A$ be the nearest-point projection.
		Then $\Sigma:=A/\langle\alpha\rangle$ is an embedded circle in $X$.
		Since $\pi^{-1}(\Sigma)=A$ for the covering map $\pi\colon\tilde X\to X$,
		$\rho:=d(\Sigma,\cdot)$ lifts to $\tilde\rho:=\tilde d(A,\cdot)$.
		
		Fix $x\in X\setminus\Sigma$ and pick a lift $\tilde x\in\tilde X$. By geodesic completeness, the minimizing segment from $\tilde P(\tilde x)$ to $\tilde x$ extends to a unit-speed ray $\gamma$.
		Since $\tilde\rho$ is convex and $1$-Lipschitz, the identity $\tilde\rho(\gamma(t))=t$ for $0\leq t\leq\rho(x)$ persists for all $t\geq 0$.
		Choose $\tilde z$ on $\gamma$ beyond $\tilde x$.
		For $\tilde y$ near $\tilde x$, we have
		\begin{equation}\label{eq:rho-squeeze}
			\tilde\rho(\tilde z)-\tilde d(\tilde z,\tilde y)
			\leq\tilde\rho(\tilde y)
			\leq\tilde d(\tilde P(\tilde x),\tilde y).
		\end{equation}
		By Lemma~\ref{lem:hessian}, both bounds in~\eqref{eq:rho-squeeze}
		are $C^{1,1}$ functions of $\tilde y$ near $\tilde x$.
		They touch at $\tilde x$ and hence have the same differential there.
		Thus $\tilde\rho$ is differentiable at $\tilde x$, and so $\rho$ is differentiable at $x$.
		Because $\rho$ is $1$-Lipschitz and $\pi\circ\gamma$ has unit speed, differentiating $\rho(\pi(\gamma(t)))=t$ at $t=\rho(x)$ yields $\nabla^g\rho(x)=(\pi\circ\gamma)'(\rho(x))$.
		By the continuity of $\tilde P$, $\CAT(0)$ comparison, and Lemma~\ref{l:axis-regularity}, this unit vector depends continuously on $x$.
		Hence $\rho\in C^1(X\setminus\Sigma)$ and $|\nabla^g\rho|_g=1$, where $g$ is the locally Lipschitz Riemannian metric inducing $d$.
		
		Lemma~\ref{l:axis-regularity} also tells us that $\Sigma$ is $C^{1,1}$ in distance coordinates, so we can fix a compatible smoothing of $(X,\Sigma)$ using \cite[Chapter~2, Theorem~3.6]{hirsch1976differential}.
		Applying \cite[(3.77)]{HZ1} in local distance coordinates with fixed poles, we find a sufficiently small closed tubular neighborhood $D$ of $\Sigma$ such that $W:=\nabla^g\rho$ points strictly outward along $\partial D$.
		Arguing as in the proof of Theorem~\ref{pseudo cover euclidean}, we approximate $W$ by a smooth vector field whose flow gives a diffeomorphism $X\setminus\operatorname{Int}D \cong_{\mathrm{diff}}\partial D\times[0,\infty)$.
		Consequently, $X$ is diffeomorphic to $\operatorname{Int}D$, and hence to the total space of the normal bundle of $\Sigma$.
	\end{proof}

	\section{Generalized Cheeger lemma and compactness}\label{sec:cheeger lemma}

	In this appendix, we prove a generalized Cheeger lemma (Theorem~\ref{main cheeeger's lemma}). Together with the volume lower bound in Theorem \ref{thm:generalized-heintze-margulis}, it yields a uniform lower bound for the injectivity radius under a diameter bound; see Remark \ref{rk:global-inj-bound}.

	Cheeger \cite{cheeger1970finiteness} showed that a closed Riemannian
	$n$-manifold $M$ with $|\sec|\leq1$, $\diam(M)\leq D$, and
	$\vol(M)\geq v>0$ satisfies $\inj(M)\geq i_0(n,D,v)>0$.
	Cheeger--Gromov--Taylor \cite{cheeger1982finite} strengthened this to
	the local estimate $\inj(p)\geq c(n)\vol(B_1(p))$, valid at every point
	of a complete Riemannian $n$-manifold with $|\sec|\leq1$.

	The following theorem gives the corresponding bounds for boundaryless
	$\RCD+\CBA$ spaces, with $\mathcal H^n$ in place of Riemannian volume.

	\begin{theorem}[Generalized Cheeger Lemma]\label{main cheeeger's lemma}
		\label{local cheeeger's lemma}
		Given $k\in\R$, $K\in\R$ and $N\in(1,\infty)$, there exists
		$c=c(K,N,k)>0$ such that if $(X,d,\fm)$ is an $n$-dimensional
		$\RCD(K,N)\cap \CBA(k)$ space without boundary, then for every $p\in X$,
		\[
		\inj(p)\geq c\,\mathcal H^n(B_1(p)).
		\]
		Furthermore, if $\diam(X)\leq D$, then there exists $C=C(K,N,k,D)>0$ such that 
		\[\inj(X)\geq C\,\mathcal H^n(X).\]
	\end{theorem}

	\subsection{Proof of the generalized Cheeger lemma}\label{local inj bound}

	We follow the method of Cheeger--Gromov--Taylor \cite{cheeger1982finite}
	to prove Theorem~\ref{main cheeeger's lemma}. Throughout this subsection,
	let $(X,d,\fm)$ satisfy its hypotheses and fix $p\in X$.
	We use the restriction $\exp_p:(B_{\pi_k/2}(0_p),\hat d)\to(X,d)$
	of the pseudo-covering constructed in Appendix~\ref{sec:pseudo cover},
	where $0_p$ is the constant path at $p$.

	\begin{lemma}\label{lem:geometric-volume-comparison}
		Let $(X,d,\fm,p)$ be as above. Then for any $0<r\leq R<\infty$, there exist constants $C_R=C(K,N,k,R)>0$ and $c_{r,R}=c(K,N,k,r,R)>0$ such that
		\begin{equation}\label{eq:geometric-relative-volume}
			\mathcal H^n(B_R(p))\leq C_R,
			\qquad
			\mathcal H^n(B_r(p))\geq c_{r,R}\mathcal H^n(B_R(p)).
		\end{equation}
		Moreover, for any $0<r_0< \pi_k/16$,
		the pseudo-cover satisfies
		\begin{equation}\label{eq:pseudo-geometric-volume-bound}
			\mathcal H^n(B_{2r_0}(0_p))\leq C(K,N,k,r_0).
		\end{equation}
	\end{lemma}

	\begin{proof}
		The conclusion follows immediately from Theorem~\ref{thm:hz-smoothing} and Bishop--Gromov volume comparison.
	\end{proof}

	For two continuous curves $c_1, c_2$ in $X$, we define
	$c_1\mathop{\sim}\limits^a c_2$ if they are homotopic rel endpoints
	through curves of length at most $a$. For a curve $c$ from $p$ with
	$L(c)<\pi_k/2$, let $\hat c$ be its lift starting at $0_p$.
	We denote by $[c]$ the local geodesic in $X$ obtained by projecting
	the radial geodesic from $0_p$ to the endpoint of $\hat c$,
	and by $[p]$ the constant loop at $p$.
	By radial shortening and homotopy lifting in Appendix~\ref{sec:pseudo cover},
	curves $c_1,c_2$ from $p$ with the same endpoint and
	$L(c_i)\leq a<\pi_k/2$ satisfy
	\[
	c_1\mathop{\sim}\limits^a c_2
	\quad\Longleftrightarrow\quad [c_1]=[c_2].
	\]
	Thus $[c]$ is the unique local geodesic representative of its
	short-homotopy class. We identify this class with the endpoint
	of $\hat c$ in $B_{\pi_k/2}(0_p)$.

	We then prove a cancellation property. Let $\theta_1,\theta_2$ be closed curves at $p$, and let $c$ be a curve starting
	from $p$ with $L(\theta_i)\leq 2\ell$ and $L(c)=s$.\ Let $\theta_i\cup c$ denote the curve from $p$ obtained by following $\theta_i$ with $c$.

	\begin{lemma}\label{lem:CGT-44}
		If $2(\ell+s)<\pi_k/2$ and $[\theta_1\cup c]=[\theta_2\cup c]$,
		then
		\[
		[\theta_1]=[\theta_2].
		\]
	\end{lemma}

	\begin{proof}
		If $[\theta_1\cup c]=[\theta_2\cup c]$, then
		$\theta_1\cup c \mathop{\sim}\limits^{2\ell+s} \theta_2\cup c$. Hence
		\[
		\theta_1
		\mathop{\sim}\limits^{2(\ell+s)} \theta_1\cup c\cup (-c)
		\mathop{\sim}\limits^{2(\ell+s)} \theta_2\cup c\cup (-c)
		\mathop{\sim}\limits^{2(\ell+s)} \theta_2,
		\]
		through curves of length $\leq2(\ell+s)$. By the characterization of short homotopy above,
		$[\theta_1]=[\theta_2]$.
	\end{proof}

	To construct distinct inverse images of $p$, we use the pseudo-group
	from Appendix~\ref{sec:pseudo cover},
	\[
	G_{\pi_k/2}
	=
	\{[\theta]:\theta \text{ is a loop at }p,\ L(\theta)<\pi_k/2\},
	\]
	with partially defined multiplication
	$[\theta_1]\cdot[\theta_2]=[\theta_1\cup\theta_2]$.
	Its local action on $B_{\pi_k/2}(0_p)$ can be described as follows.

	Let $\theta$ be a loop at $p$ with $L(\theta)=2\ell$, and choose
	$s>0$ such that $2(\ell+s)<\pi_k/2$.
	Concatenation defines a map
	\[
	T_{[\theta]}:\bar B_s(0_p)\longrightarrow\bar B_{2\ell+s}(0_p),
	\qquad
	[\sigma]\longmapsto[\theta\cup\sigma],
	\]
	where $\sigma$ is a path from $p$ with $L(\sigma)\leq s$.
	This map is well defined, depends only on $[\theta]$, and satisfies
	\[
	\exp_p\circ T_{[\theta]}=\exp_p
	\quad\text{on }\bar B_s(0_p).
	\]
	Moreover, $T_{[\theta]}$ is a local isometry on $B_s(0_p)$.
	Since this ball is convex and its geodesics have length less
	than $\pi_k$, their images are minimizing geodesics in the
	$\CAT(k)$ pseudo cover.
	Thus $T_{[\theta]}$ preserves distances on $B_s(0_p)$,
	and hence on $\bar B_s(0_p)$ by continuity.
	Finally, Lemma~\ref{lem:CGT-44} implies that $T_{[\theta]}$
	has no fixed points unless $[\theta]=[p]$.

	We now apply this action to the iterates of a short loop. For $i\geq 1$, set
	\[
	i\gamma := \underbrace{\gamma\cup\cdots\cup\gamma}_{i\text{ times}},
	\]
	and let $0\gamma$ denote the constant loop at $p$.
	
	\begin{lemma}\label{lem:distinct-multiples}
		Let $\gamma$ be a nonconstant local geodesic loop at $p$ of length $L(\gamma)=2\ell$, and let $J\geq 0$ be an integer with $2\ell J<\pi_k/16$.
		Then the classes $[i\gamma]$, $0\leq i\leq J$, are pairwise distinct.
	\end{lemma}

	\begin{proof}
		Suppose that $[(i+j)\gamma]=[j\gamma]$ for some integers
		$i\geq1$ and $j\geq0$ with $i+j\leq J$.
		Then $[i\gamma]=[p]$, directly if $j=0$ and by
		Lemma~\ref{lem:CGT-44} otherwise.

		Regard
		\[
		S:=\{[p],[\gamma],\dots,[(i-1)\gamma]\}
		\]
		as a subset of $B_{2i\ell}(0_p)$.
		The map $T_{[\gamma]}$ is defined on this ball,
		preserves distances, and permutes $S$.
		Its restriction therefore maps the compact closed convex
		hull $C$ of $S$ isometrically onto itself.
		Since $2i\ell<\pi_k/16$, the function
		\[
		z\longmapsto\sum_{a\in S}\hat d(z,a)^2
		\]
		is strictly convex on $C$ and has a unique minimizer there.
		This minimizer is fixed by $T_{[\gamma]}$, contradicting
		the fact that this map has no fixed points.
	\end{proof}

	The next lemma compares the number of inverse images of $p$ with that
	of nearby points.
	Let $\#(q,a)$ denote the number of distinct inverse images of
	$q\in B_s(p)$ in $B_a(0_p)$, $a<\pi_k/2$.

	\begin{lemma}\label{lem:even-covering}
		If $r_0+2s<\pi_k/2$ and $q\in B_s(p)$, then
		\[
		\#(q,r_0+s)\geq \#(p,r_0).
		\]
	\end{lemma}

	\begin{proof}
		Set $m=\#(p,r_0)$.\ Then there are $m$ distinct local
		geodesic loops at $p$ of length $<r_0$, denoted by $\gamma_1,\dots,\gamma_m$.
		Let $\sigma$ be a geodesic from $p$ to $q$.
		By Lemma~\ref{lem:CGT-44}, the classes $[\gamma_i\cup\sigma]$
		represent distinct inverse images of $q$ in $B_{r_0+s}(0_p)$.
	\end{proof}

	These multiplicity estimates give a lower bound
	for the length of a local geodesic loop.

	\begin{theorem}\label{thm:CGT-covering}
		Let $(X,d,\fm,p)$ be as above and $r\in (0,\pi_k/16)$.\ If $\gamma$ is a nonconstant local geodesic loop at $p$ of length $2\ell$, then
		\begin{equation}\label{eq:CGT-1}
			\ell\geq \frac r2\cdot
			\frac{\mathcal H^n(B_r(p))}{\mathcal H^n(B_{2r}(0_p))}.
		\end{equation}
		In particular, there exists a constant $C=C(K,N,k)>0$ such that
		\begin{equation}\label{eq:CGT-2}
			\ell \geq C \mathcal{H}^n(B_1(p)).
		\end{equation}
	\end{theorem}

	\begin{proof}
		Set $J=\lceil r/(2\ell)\rceil-1\geq0$. Then
		\[
		2\ell J<r,
		\qquad
		J+1\geq\frac{r}{2\ell}.
		\]
		By Lemma~\ref{lem:distinct-multiples}, $p$ has at least
		$J+1$ inverse images in $B_r(0_p)$.
		Lemma~\ref{lem:even-covering} therefore shows that every
		point in $B_r(p)$ has at least $J+1$ inverse images
		in $B_{2r}(0_p)$.
		Since $\exp_p$ is a local isometry, the area formula gives
		\[
		\frac{r}{2\ell}\,\mathcal H^n(B_r(p))
		\leq (J+1)\mathcal H^n(B_r(p))
		\leq \mathcal H^n(B_{2r}(0_p)),
		\]
		proving~\eqref{eq:CGT-1}.

		For~\eqref{eq:CGT-2}, fix $r=\min\{1,\pi_k/20\}$.
		Lemma~\ref{lem:geometric-volume-comparison} gives
		\[
		\mathcal H^n(B_r(p))
		\geq c\,\mathcal H^n(B_1(p)),
		\qquad
		\mathcal H^n(B_{2r}(0_p))\leq C,
		\]
		where $c,C>0$ depend only on $K,N,k$.
		Substituting into~\eqref{eq:CGT-1} proves the claim.
	\end{proof}

	\begin{proof}[Proof of Theorem~\ref{main cheeeger's lemma}]
		Fix $p\in X$ and set $r_0=\min\{1,\pi_k/20\}$.
		If $\inj(p)<r_0$, Lemma~\ref{lem:comparison-three-radii}
		gives $\inj(p)=\frac12\inf_\gamma L(\gamma)$,
		where the infimum is taken over all nonconstant local geodesic loops at $p$.
		Applying Theorem~\ref{thm:CGT-covering} to each such loop then yields
		\begin{align}\label{eq:inj-cheeger-lemma}
			\inj(p)\geq c\,\mathcal H^n(B_1(p)).
		\end{align}
		If $\inj(p)\geq r_0$, the uniform upper bound for
		$\mathcal H^n(B_1(p))$ in
		Lemma~\ref{lem:geometric-volume-comparison}
		gives the same conclusion after decreasing $c$.

		Now suppose $\diam(X)\leq D$.
		Set $R=D+1$. For every $p\in X$, we have $B_R(p)=X$.
		Lemma~\ref{lem:geometric-volume-comparison} gives
		\[
		\mathcal H^n(B_1(p))\geq c(K,N,D,k)\mathcal H^n(X).
		\]
		Combining this with \eqref{eq:inj-cheeger-lemma} proves the global bound.
	\end{proof}

	\begin{remark}\label{rk:global-inj-bound}
		Suppose $n\geq 2$ and $\diam(X)\leq D$. When $k=0$ and the universal cover of $X$ has flat rank one, Theorem~\ref{thm:generalized-heintze-margulis} together with the global estimate in Theorem~\ref{main cheeeger's lemma} gives $\inj(X)\geq i_0(K,N,D)>0$.
		In particular, the same bound holds whenever $k<0$.
	\end{remark}

	\subsection{Convergence and finiteness}
	\label{subsec:cheeger-compactness}

	Using Theorem~\ref{main cheeeger's lemma}, we study pGH-limits and
	prove diffeomorphism finiteness in the compact case. Once a volume lower
	bound gives a lower bound on the injectivity radius, the harmonic coordinate
	estimates of Honda and the second named author \cite[Theorem~4.4]{HZ1}
	provide uniform local $C^\alpha$ control of the metric for every $\alpha\in(0,1)$.

	Together with the smoothing results of \cite{HZ1}, these estimates
	yield the following dichotomy for pointed limits.

	\begin{theorem}[Non-collapse and collapse]
		\label{noncollapsing convergence}
		\label{volume convergence}
		Let $K,k\in\mathbb R$, $N\in(1,\infty)$, and let
		$(X_j,d_j,\fm_j,p_j)$ be a sequence of pointed
		$n$-dimensional $\RCD(K,N)\cap\CBA(k)$ spaces without
		boundary, where $1\leq n\leq N$. Assume that
		\[
		(X_j,d_j,\fm_j,p_j)
		\xrightarrow{pmGH}
		(X_\infty,d_\infty,\fm_\infty,p_\infty).
		\]
		Then
		\[
		\dim_{\mathrm{top}}X_\infty
		=\dim_{\mathcal H}X_\infty
		=\dim_{\mathrm{ess}}X_\infty=:m\leq n.
		\]
		Moreover, precisely one of the following alternatives holds:
		\begin{enumerate}
			\item
			$\liminf_{j\to\infty}\mathcal H^n(B_1(p_j))>0$.
			In this case, $m=n$, the limit is an
			$\RCD(K,N)\cap\CBA(k)$ space without boundary, and
			$(X_j,p_j)$ converges to $(X_\infty,p_\infty)$
			in the pointed $C^\alpha$-Cheeger--Gromov sense
			for every $\alpha\in(0,1)$.

			\item
			$\mathcal H^n(B_1(p_j))\to0$.
			In this case, $m\leq n-1$.
		\end{enumerate}
	\end{theorem}

	\begin{proof}
		By Theorem~\ref{thm:rcd-pmgh-stability}, $(X_\infty,d_\infty,\fm_\infty)$ is an $\RCD(K,N)$ space. The case $n=1$ is immediate since each $X_j$ is either a circle or the real line, so we assume $n\geq 2$ and set $v_j:=\mathcal H^n(B_1(p_j))$.
		
		Suppose first that $\liminf_j v_j>0$. By Lemma~\ref{lem:geometric-volume-comparison} and Theorem~\ref{main cheeeger's lemma}, for each $R>0$ there exists $c_R>0$ such that
		\[
		\inf_{q\in B_R(p_j)}\inj(q)\geq c_R
		\]
		for all sufficiently large $j$. Since bounded balls have uniformly positive $\CAT(k)$-radii, it follows from \cite[Theorem~4.4 and Proposition~A.1]{HZ1} that every subsequence admits a further subsequence converging in the pointed $C^\alpha$-Cheeger--Gromov sense to a boundaryless $n$-dimensional $\RCD(K,N)\cap\CBA(k)$ space.
		
		If $v_j\to 0$, Theorem~\ref{thm:hz-smoothing} yields complete smooth metrics $h_j$ satisfying $\frac14 g_j \leq h_j \leq 4 g_j$ and $|\sec_{h_j}| \leq C$. Every subsequential pointed limit $Y$ is a CBB space bi-Lipschitz to $X_\infty$, giving
		\[
		\dim_{\mathrm{top}} X_\infty = \dim_{\mathcal H} X_\infty = \dim_{\mathrm{ess}} X_\infty = \dim Y.
		\]
		From the metric comparison and Lemma~\ref{lem:geometric-volume-comparison}, we have $\vol_{h_j}(B_1^{h_j}(p_j)) \leq C v_j \to 0$, so the Cheeger--Colding theory \cite[Theorem~3.1]{cheeger1997structure} implies $m := \dim Y \leq n-1$.
		
		Finally, if $\liminf_j v_j = 0 < \limsup_j v_j$, passing to a collapsing and a non-collapsing subsequence would simultaneously give $\dim X_\infty \leq n-1$ and $\dim X_\infty = n$, a contradiction. Therefore exactly one of the two alternatives holds.
	\end{proof}

	Let $\mathcal{M}(K,N,D,k,v)$ be the class of compact metric spaces $(X,d)$ admitting a Radon measure $\fm$ such that $(X,d,\fm)$ is a boundaryless $\RCD(K,N)\cap\CBA(k)$ space with
	\[
	\diam(X)\le D \qquad\text{and}\qquad \mathcal{H}^n(X)\ge v,
	\]
	where $n=\dim(X)$.
	
	\begin{corollary}\label{cor:compactness}\label{main finite diffeo}
		For any $K,k\in\R$, $N\in(1,\infty)$, and $D,v>0$, the class $\mathcal{M}(K,N,D,k,v)$ is compact in the $C^\alpha$-Cheeger--Gromov topology for every $\alpha\in(0,1)$. In particular, it contains only finitely many diffeomorphism types.
	\end{corollary}

	\begin{proof}
		Let $(X_j,d_j)$ be a sequence in $\mathcal{M}(K,N,D,k,v)$, and
		choose reference measures of total mass one.
		After passing to a subsequence of fixed dimension $n$, we obtain
		a measured Gromov--Hausdorff limit $(X_\infty,d_\infty,\fm_\infty)$
		with $\diam(X_\infty)\leq D$.
		Lemma~\ref{lem:geometric-volume-comparison} gives
		$\mathcal H^n(B_1(p_j))\geq c(K,N,k,D)v>0$ for any $p_j\in X_j$.
		Theorem~\ref{noncollapsing convergence} and the diameter bound
		then yield global $C^\alpha$-Cheeger--Gromov convergence.

		This convergence also gives
		$\mathcal H^n(X_\infty)=\lim_j\mathcal H^n(X_j)\geq v$.
		Hence the limit belongs to $\mathcal{M}(K,N,D,k,v)$, proving
		compactness. Finiteness of diffeomorphism types follows.
	\end{proof}

	\bibliographystyle{amsalpha}
	\bibliography{RCD+CBA}

@article{Buyalo,
	author  = {Buyalo, Sergei V.},
	title   = {Volume and the fundamental group of a manifold
	of non-positive curvature},
	journal = {Math. USSR-Sb.},
	volume  = {50},
	number  = {1},
	year    = {1985},
	pages   = {137--150},
	doi     = {10.1070/SM1985v050n01ABEH002737}
}

@article{Bu2,
	author  = {Buyalo, S. V.},
	title   = {Collapsing manifolds of nonpositive curvature. {I}},
	journal = {Leningrad Math. J.},
	volume  = {1},
	number  = {5},
	year    = {1990},
	pages   = {1135--1155}
}

@article{Bu3,
	author  = {Buyalo, S. V.},
	title   = {Collapsing manifolds of nonpositive curvature. {II}},
	journal = {Leningrad Math. J.},
	volume  = {1},
	number  = {6},
	year    = {1990},
	pages   = {1371--1399}
}

@article{Bu4,
	author  = {Buyalo, S. V.},
	title   = {Homotopy invariance of some geometric properties of
	nonpositively curved three-manifolds},
	journal = {St. Petersburg Math. J.},
	volume  = {3},
	number  = {4},
	year    = {1992},
	pages   = {791--808}
}

@incollection{Bu5,
	author    = {Buyalo, S. V.},
	title     = {Three-dimensional manifolds with {Cr}-structure},
	booktitle = {Some Questions of Differential Geometry in the Large},
	editor    = {Shikin, E. V.},
	series    = {Amer. Math. Soc. Transl. Ser. 2},
	volume    = {176},
	publisher = {American Mathematical Society},
	address   = {Providence, RI},
	year      = {1996},
	pages     = {1--26}
}

@article{Schroeder-rigidity,
	author  = {Schroeder, Viktor},
	title   = {Rigidity of nonpositively curved graphmanifolds},
	journal = {Math. Ann.},
	volume  = {274},
	number  = {1},
	year    = {1986},
	pages   = {19--26},
	doi     = {10.1007/BF01458013}
}

@article{cheeger1982finite,
	title={Finite propagation speed, kernel estimates for functions of the Laplace operator, and the geometry of complete Riemannian manifolds},
	author={Cheeger, Jeff and Gromov, Mikhail and Taylor, Michael},
	journal={Journal of Differential Geometry},
	volume={17},
	number={1},
	pages={15--53},
	year={1982},
	publisher={Lehigh University}
}

@book{zbMATH03719944,
	author = {Buser, Peter and Karcher, Hermann},
	title = {Gromov's almost flat manifolds},
	fseries = {Ast{\'e}risque},
	series = {Ast{\'e}risque},
	issn = {0303-1179},
	volume = {81},
	year = {1981},
	publisher = {Soci{\'e}t{\'e} Math{\'e}matique de France (SMF), Paris},
	language = {English},
	zbMATH = {3719944},
	Zbl = {0459.53031}
}

@article {MR1384880,
	AUTHOR = {Alexander, Stephanie B and Bishop, Richard L},
	TITLE = {Comparison theorems for curves of bounded geodesic curvature
	in metric spaces of curvature bounded above},
	JOURNAL = {Differential Geom. Appl.},
	FJOURNAL = {Differential Geometry and its Applications},
	VOLUME = {6},
	YEAR = {1996},
	NUMBER = {1},
	PAGES = {67--86},
	ISSN = {0926-2245,1872-6984},
	MRCLASS = {53C21 (53C22)},
	MRNUMBER = {1384880},
	MRREVIEWER = {Zhongmin\ Shen},
	DOI = {10.1016/0926-2245(96)00008-3},
	URL = {https://doi.org/10.1016/0926-2245(96)00008-3},
}

@article{ambrosio2014metric,
	title={Metric measure spaces with {R}iemannian {R}icci curvature bounded from below},
	author={Ambrosio, Luigi and Gigli, Nicola and Savar{\'e}, Giuseppe},
	journal={Duke Mathematical Journal},
	volume={163},
	number={7},
	pages={1405--1490},
	year={2014},
	publisher={Duke University Press}
}

@article{ambrosio2014calculus,
	title={Calculus and heat flow in metric measure spaces and applications to spaces with {R}icci bounds from below},
	author={Ambrosio, Luigi and Gigli, Nicola and Savar{\'e}, Giuseppe},
	journal={Inventiones mathematicae},
	volume={195},
	number={2},
	pages={289--391},
	year={2014},
	publisher={Springer}
}

@book{burago2001course,
	title={A course in metric geometry},
	author={Burago, Dmitri and Burago, Yuri and Ivanov, Sergei},
	volume={33},
	year={2001},
	publisher={American Mathematical Society Providence}
}

@book{bridson2013metric,
	title={Metric spaces of non-positive curvature},
	author={Bridson, Martin R and Haefliger, Andr{\'e}},
	series={Grundlehren der Mathematischen Wissenschaften},
	volume={319},
	year={1999},
	publisher={Springer-Verlag, Berlin}
}

@book{alexander2019alexandrov,
	title={Alexandrov geometry: foundations},
	author={Alexander, Stephanie and Kapovitch, Vitali and Petrunin, Anton},
	series={Graduate Studies in Mathematics},
	volume={236},
	year={2024},
	publisher={American Mathematical Society, Providence, RI}
}

@book {BGS,
	AUTHOR = {Ballmann, Werner and Gromov, Mikhael and Schroeder, Viktor},
	TITLE = {Manifolds of nonpositive curvature},
	SERIES = {Progress in Mathematics},
	VOLUME = {61},
	PUBLISHER = {Birkh\"{a}user Boston, Inc., Boston, MA},
	YEAR = {1985},
	PAGES = {vi+263},
	ISBN = {0-8176-3181-X},
	MRCLASS = {53C20},
	MRNUMBER = {823981},
	MRREVIEWER = {Gudlaugur\ Thorbergsson},
	DOI = {10.1007/978-1-4684-9159-3},
	URL = {https://doi.org/10.1007/978-1-4684-9159-3},
}

@article{mader2023injectivity,
	title={The Injectivity Radius of Souls of {A}lexandrov Spaces},
	author={M{\"a}der-Baumdicker, Elena and Seidel, Jona},
	journal={The Journal of Geometric Analysis},
	volume={35},
	number={2},
	pages={40},
	year={2025},
	publisher={Springer}
}

@article{cao2004local,
	title={Local splitting structures on nonpositively curved manifolds and semirigidity in dimension 3},
	author={Cao, Jianguo and Cheeger, Jeff and Rong, Xiaochun},
	journal={Communications in Analysis and Geometry},
	volume={12},
	number={1},
	pages={389--415},
	year={2004},
	publisher={International Press of Boston}
}

@article{cheeger1997structure,
	title={On the structure of spaces with {R}icci curvature bounded below. {I}},
	author={Cheeger, Jeff and Colding, Tobias H},
	journal={Journal of Differential Geometry},
	volume={46},
	number={3},
	pages={406--480},
	year={1997},
	publisher={Lehigh University}
}

@article{deng2020h,
	title={H{\"o}lder continuity of tangent cones in {RCD}({K, N}) spaces and applications to nonbranching},
	author={Deng, Qin},
	journal={Geometry \& Topology},
	volume={29},
	number={2},
	pages={1037--1114},
	year={2025},
	publisher={Mathematical Sciences Publishers}
}

@article{kapovitch2020cd,
	title={C{D} meets {CAT}},
	author={Kapovitch, Vitali and Ketterer, Christian},
	journal={Journal f{\"u}r die reine und angewandte Mathematik (Crelles Journal)},
	volume={2020},
	number={766},
	pages={1--44},
	year={2020},
	publisher={De Gruyter}
}

@article{gromov1978manifolds,
	title={Manifolds of negative curvature},
	author={Gromov, Michael},
	journal={Journal of differential geometry},
	volume={13},
	number={2},
	pages={223--230},
	year={1978},
	publisher={Lehigh University}
}

@phdthesis{Heintze,
	AUTHOR = {Heintze, Ernst},
	TITLE = {Mannigfaltigkeiten negativer {K}r\"{u}mmung},
	TYPE = {Habilitationsschrift},
	SCHOOL = {Universit\"{a}t Bonn},
	ADDRESS = {Bonn},
	YEAR = {1976},
	NOTE = {Published in Bonner Mathematische Schriften, vol.~350, 2002},
}

@article{sturm2006geometry,
	title={On the geometry of metric measure spaces. {I}},
	author={Sturm, Karl-Theodor},
	journal={Acta Math},
	volume={196},
	pages={65--131},
	year={2006}
}

@article{sturm2006geometry2,
	title={On the geometry of metric measure spaces. {II}},
	author={Sturm, Karl-Theodor},
	journal={Acta Math},
	volume={196},
	pages={133--177},
	year={2006}
}

@article{lott2009ricci,
	title={Ricci curvature for metric-measure spaces via optimal transport},
	author={Lott, John and Villani, C{\'e}dric},
	journal={Annals of Mathematics},
	pages={903--991},
	year={2009},
	publisher={JSTOR}
}

@article{cheeger1970finiteness,
	title={Finiteness theorems for {R}iemannian manifolds},
	author={Cheeger, Jeff},
	journal={American Journal of Mathematics},
	volume={92},
	number={1},
	pages={61--74},
	year={1970},
	publisher={JSTOR}
}

@article{gigli2015convergence,
	title={Convergence of pointed non-compact metric measure spaces and stability of {R}icci curvature bounds and heat flows},
	author={Gigli, Nicola and Mondino, Andrea and Savar{\'e}, Giuseppe},
	journal={Proceedings of the London Mathematical Society},
	volume={111},
	number={5},
	pages={1071--1129},
	year={2015},
	publisher={Oxford University Press}
}

@article{brue2020constancy,
	title={Constancy of the dimension for {RCD}({K, N}) spaces via regularity of {L}agrangian flows},
	author={Bru{\'e}, Elia and Semola, Daniele},
	journal={Communications on Pure and Applied Mathematics},
	volume={73},
	number={6},
	pages={1141--1204},
	year={2020},
	publisher={Wiley Online Library}
}

@article{cao2001splittings,
	title={Splittings and {C}r-structures for manifolds with nonpositive sectional curvature},
	author={Cao, Jianguo and Cheeger, Jeff and Rong, Xiaochun},
	journal={Inventiones mathematicae},
	volume={144},
	pages={139--167},
	year={2001},
	publisher={Springer}
}

@article{kapovitch2022structure,
	title={On the structure of {RCD} spaces with upper curvature bounds},
	author={Kapovitch, Vitali and Kell, Martin and Ketterer, Christian},
	journal={Mathematische Zeitschrift},
	volume={301},
	number={4},
	pages={3469--3502},
	year={2022},
	publisher={Springer}
}

@article{alexander1990hadamard,
	title={The {H}adamard-{C}artan theorem in locally convex metric spaces},
	author={Alexander, Stephanie B and Bishop, Richard L},
	journal={Enseign. Math.(2)},
	volume={36},
	number={3-4},
	pages={309--320},
	year={1990}
}

@article{fukaya1992fundamental,
	title={The fundamental groups of almost nonnegatively curved manifolds},
	author={Fukaya, Kenji and Yamaguchi, Takao},
	journal={Annals of mathematics},
	volume={136},
	number={2},
	pages={253--333},
	year={1992},
	publisher={JSTOR}
}

@article{kapovitch2010nilpotency,
	title={Nilpotency, almost nonnegative curvature, and the gradient flow on {A}lexandrov spaces},
	author={Kapovitch, Vitali and Petrunin, Anton and Tuschmann, Wilderich},
	journal={Annals of Mathematics},
	pages={343--373},
	year={2010},
	publisher={JSTOR}
}

@misc{kapovitch2011structure,
	title={Structure of fundamental groups of manifolds with {R}icci curvature bounded below},
	author={Kapovitch, Vitali and Wilking, Burkhard},
	howpublished={arXiv:1105.5955},
	year={2011}
}

@article{xu2022margulis,
	title={Margulis lemma and {H}urewicz fibration theorem on {A}lexandrov spaces},
	author={Xu, Shicheng and Yao, Xuchao},
	journal={Communications in Contemporary Mathematics},
	volume={24},
	number={04},
	pages={2150048},
	year={2022},
	publisher={World Scientific}
}

@article{deng2023margulis,
	title={Margulis lemma on {RCD}({K,N}) spaces},
	author={Deng, Qin and Santos-Rodr{\'\i}guez, Jaime and Zamora, Sergio and Zhao, Xinrui},
	journal={Analysis \& PDE},
	volume={18},
	number={10},
	pages={2481--2536},
	year={2025},
	doi={10.2140/apde.2025.18.2481}
}

@article{breuillard2012structure,
	title={The structure of approximate groups},
	author={Breuillard, Emmanuel and Green, Ben and Tao, Terence},
	journal={Publications Math\'ematiques de l'Institut des Hautes \`Etudes Scientifiques},
	volume={116},
	pages={115--221},
	year={2012},
	doi={10.1007/s10240-012-0043-9}
}

@article{kapovitch2019weakly,
	title={Weakly noncollapsed {RCD} spaces with upper curvature bounds},
	author={Kapovitch, Vitali and Ketterer, Christian},
	journal={Analysis and Geometry in Metric Spaces},
	volume={7},
	number={1},
	pages={197--211},
	year={2019},
	publisher={De Gruyter Open}
}

@article{erbar2015equivalence,
	title={On the equivalence of the entropic curvature-dimension condition and {B}ochner's inequality on metric measure spaces},
	author={Erbar, Matthias and Kuwada, Kazumasa and Sturm, Karl-Theodor},
	journal={Inventiones mathematicae},
	volume={201},
	number={3},
	pages={993--1071},
	year={2015},
	publisher={Springer}
}

@article{kapovitch2021mixed,
	title={Mixed curvature almost flat manifolds},
	author={Kapovitch, Vitali},
	journal={Geometry \& Topology},
	volume={25},
	number={4},
	pages={2017--2059},
	year={2021},
	publisher={Mathematical Sciences Publishers}
}

@misc{wang2023rcd,
	title={{RCD}*({K}, {N}) spaces are semi-locally simply connected},
	author={Wang, Jikang},
	howpublished={arXiv:2211.07087},
	year={2022}
}

@article{mondino2019universal,
	title={On the universal cover and the fundamental group of an {RCD*(K, N)}-space},
	author={Mondino, Andrea and Wei, Guofang},
	journal={Journal f{\"u}r die reine und angewandte Mathematik (Crelles Journal)},
	volume={2019},
	number={753},
	pages={211--237},
	year={2019},
	publisher={De Gruyter}
}

@article{lytchak2019geodesically,
	title={Geodesically complete spaces with an upper curvature bound},
	author={Lytchak, Alexander and Nagano, Koichi},
	journal={Geometric and Functional Analysis},
	volume={29},
	number={1},
	pages={295--342},
	year={2019},
	publisher={Springer}
}

@article{lytchak2022topological,
	title={Topological regularity of spaces with an upper curvature bound},
	author={Lytchak, Alexander and Nagano, Koichi},
	journal={Journal of the European Mathematical Society},
	volume={24},
	number={1},
	pages={137--165},
	year={2022},
	doi={10.4171/JEMS/1091}
}

@article{nagano2002volume,
	title={A volume convergence theorem for {A}lexandrov spaces with curvature bounded above},
	author={Nagano, Koichi},
	journal={Mathematische Zeitschrift},
	volume={241},
	number={1},
	pages={127--163},
	year={2002},
	publisher={Springer}
}

@article{nagano2002sphere,
	title={A sphere theorem for 2-dimensional {CAT}(1)-spaces},
	author={Nagano, Koichi},
	journal={Pacific journal of mathematics},
	volume={206},
	number={2},
	pages={401--424},
	year={2002},
	publisher={Mathematical Sciences Publishers}
}

@article{fukaya1991almost,
	title={Almost nonpositively curved manifolds},
	author={Fukaya, Kenji and Yamaguchi, Takao},
	journal={Journal of Differential Geometry},
	volume={33},
	number={1},
	pages={67--90},
	year={1991},
	publisher={Lehigh University}
}

@article{fukaya1988boundary,
	title={A boundary of the set of the {R}iemannian manifolds with bounded curvatures and diameters},
	author={Fukaya, Kenji},
	journal={Journal of Differential Geometry},
	volume={28},
	number={1},
	pages={1--21},
	year={1988},
	doi={10.4310/jdg/1214442157}
}

@article{caprace2010infinity,
	title={At infinity of finite-dimensional {CAT}(0) spaces},
	author={Caprace, Pierre-Emmanuel and Lytchak, Alexander},
	journal={Mathematische Annalen},
	volume={346},
	number={1},
	pages={1--21},
	year={2010},
	doi={10.1007/s00208-009-0381-1}
}

@article{andreev2015busemann,
	title={Proof of the {Busemann} conjecture for {$G$}-spaces of nonpositive curvature},
	author={Andreev, P. D.},
	journal={St. Petersburg Math. J.},
	volume={26},
	number={2},
	pages={193--206},
	year={2015},
	doi={10.1090/S1061-0022-2015-01336-8}
}

@article{berestovskii2002busemann,
	title={Busemann spaces with upper-bounded {Aleksandrov} curvature},
	author={Berestovskii, Valerii N.},
	journal={Algebra i Analiz},
	volume={14},
	number={5},
	pages={3--18},
	year={2002}
}

@article{caprace2009structure,
	title={Isometry groups of non-positively curved spaces: structure theory},
	author={Caprace, Pierre-Emmanuel and Monod, Nicolas},
	journal={Journal of Topology},
	volume={2},
	number={4},
	pages={661--700},
	year={2009},
	doi={10.1112/jtopol/jtp026}
}

@article{caprace2013amenability,
	title={Fixed points and amenability in non-positive curvature},
	author={Caprace, Pierre-Emmanuel and Monod, Nicolas},
	journal={Mathematische Annalen},
	volume={356},
	number={4},
	pages={1303--1337},
	year={2013},
	doi={10.1007/s00208-012-0879-9}
}

@article{santos2023fundamental,
	title={On fundamental groups of {RCD} spaces},
	author={Santos-Rodriguez, Jaime and Zamora-Barrera, Sergio},
	journal={Journal f{\"u}r die reine und angewandte Mathematik (Crelles Journal)},
	volume={2023},
	number={799},
	pages={249--286},
	year={2023},
	publisher={De Gruyter}
}

@article{fukaya1994isometry,
	title={Isometry groups of singular spaces},
	author={Fukaya, Kenji and Yamaguchi, Takao},
	journal={Mathematische Zeitschrift},
	volume={216},
	number={1},
	pages={31--44},
	year={1994},
	publisher={Springer}
}

@misc{HZ1,
	title={Regularity and structure of spaces with synthetic {R}icci bounds and positive injectivity radius},
	author={Honda, Shouhei and Zhang, Ruobing},
	year={2026},
	eprint={2608.16021},
	archivePrefix={arXiv},
	primaryClass={math.DG},
	note={arXiv:2608.16021},
	url={https://arxiv.org/abs/2608.16021}
}

@article{matveev2017regularity,
	title={The {M}yers--{S}teenrod theorem for {F}insler manifolds of low regularity},
	author={Matveev, Vladimir S. and Troyanov, Marc},
	journal={Proceedings of the American Mathematical Society},
	volume={145},
	number={6},
	pages={2699--2712},
	year={2017},
	doi={10.1090/proc/13407}
}

@phdthesis{abresch1988smoothing,
	author = {Abresch, Uwe},
	title = {{\"U}ber das {Gl\"atten Riemann'scher Metriken}},
	type = {Habilitationsschrift},
	school = {Rheinische Friedrich-Wilhelms-Universit{\"a}t Bonn},
	year = {1988}
}

@article{petersen1999controlled,
	title={Controlled geometry via smoothing},
	author={Petersen, Peter and Wei, Guofang and Ye, Rugang},
	journal={Commentarii Mathematici Helvetici},
	volume={74},
	pages={345--363},
	year={1999}
}

@article{cheeger1992nilpotent,
	title={Nilpotent structures and invariant metrics on collapsed manifolds},
	author={Cheeger, Jeff and Fukaya, Kenji and Gromov, Mikhael},
	journal={Journal of the American Mathematical Society},
	volume={5},
	number={2},
	pages={327--372},
	year={1992}
}

@article{karcher1977riemannian,
	title={Riemannian center of mass and mollifier smoothing},
	author={Karcher, Hermann},
	journal={Communications on Pure and Applied Mathematics},
	volume={30},
	number={5},
	pages={509--541},
	year={1977},
	doi={10.1002/cpa.3160300502}
}

@book{hatcher2002algebraic,
	author={Hatcher, Allen},
	title={Algebraic Topology},
	publisher={Cambridge University Press},
	address={Cambridge},
	year={2002},
	url={https://pi.math.cornell.edu/~hatcher/AT/AT.pdf}
}

@article{guijarro2019isometry,
	author={Guijarro, Luis and Santos-Rodr{\'{\i}}guez, Jaime},
	title={On the isometry group of {$\mathrm{RCD}^*(K,N)$}-spaces},
	journal={Manuscripta Mathematica},
	volume={158},
	number={3--4},
	pages={441--461},
	year={2019},
	doi={10.1007/s00229-018-1010-7}
}

@article{sosa2018isometry,
	author={Sosa, Gerardo},
	title={The isometry group of an {$\mathrm{RCD}^*$}-space is {Lie}},
	journal={Potential Analysis},
	volume={49},
	number={2},
	pages={267--286},
	year={2018},
	doi={10.1007/s11118-017-9656-4}
}

@article{Reiner1970,
	author  = {Irving Reiner},
	title   = {A Survey of Integral Representation Theory},
	journal = {Bulletin of the American Mathematical Society},
	volume  = {76},
	number  = {2},
	pages   = {159--227},
	year    = {1970},
	doi     = {10.1090/S0002-9904-1970-12441-7}
}

@book{thurston1997three,
	author    = {Thurston, William P.},
	title     = {Three-Dimensional Geometry and Topology},
	volume    = {1},
	editor    = {Levy, Silvio},
	series    = {Princeton Mathematical Series},
	number    = {35},
	publisher = {Princeton University Press},
	address   = {Princeton, NJ},
	year      = {1997},
	isbn      = {978-0-691-08304-9}
}

@incollection{kleiner2014geometrization,
	author    = {Kleiner, Bruce and Lott, John},
	title     = {Geometrization of three-dimensional orbifolds via {Ricci} flow},
	booktitle = {Local collapsing, orbifolds, and geometrization},
	series    = {Ast\'erisque},
	number    = {365},
	pages     = {101--177},
	publisher = {Soci\'et\'e math\'ematique de France},
	year      = {2014},
	url       = {https://www.numdam.org/item/AST_2014__365__101_0/}
}

@article{cheeger1986collapsing,
	title={Collapsing {R}iemannian manifolds while keeping their curvature bounded. {I}},
	author={Cheeger, Jeff and Gromov, Mikhael},
	journal={Journal of Differential Geometry},
	volume={23},
	number={3},
	pages={309--346},
	year={1986},
	doi={10.4310/jdg/1214440117}
}

@article{cheeger1986l2,
	title={{$L^2$}-cohomology and group cohomology},
	author={Cheeger, Jeff and Gromov, Mikhael},
	journal={Topology},
	volume={25},
	number={2},
	pages={189--215},
	year={1986},
	doi={10.1016/0040-9383(86)90039-X}
}

@article{brown2008free,
	title={Free entropy dimension in amalgamated free products},
	author={Brown, Nathanial P. and Dykema, Kenneth J. and Jung, Kenley},
	journal={Proceedings of the London Mathematical Society},
	volume={97},
	number={2},
	pages={339--367},
	year={2008},
	note={With an appendix by Wolfgang L{\"u}ck},
	doi={10.1112/plms/pdm054}
}

@article{borel1973corners,
	title={Corners and arithmetic groups},
	author={Borel, Armand and Serre, Jean-Pierre},
	journal={Commentarii Mathematici Helvetici},
	volume={48},
	pages={436--491},
	year={1973},
	doi={10.1007/BF02566134}
}

@article{ontaneda2005cocompact,
	title={Cocompact {CAT(0)} spaces are almost geodesically complete},
	author={Ontaneda, Pedro},
	journal={Topology},
	volume={44},
	number={1},
	pages={47--62},
	year={2005},
	doi={10.1016/j.top.2004.01.010}
}

@book{stallings1971group,
	author={Stallings, John R.},
	title={Group Theory and Three-Dimensional Manifolds},
	series={Yale Mathematical Monographs},
	volume={4},
	publisher={Yale University Press},
	address={New Haven, Conn.--London},
	year={1971}
}

@book{hirsch1976differential,
	author={Hirsch, Morris W.},
	title={Differential Topology},
	series={Graduate Texts in Mathematics},
	volume={33},
	publisher={Springer-Verlag},
	address={New York},
	year={1976}
}

@incollection{ambrosio2019calculus,
	author={Ambrosio, Luigi},
	title={Calculus, heat flow and curvature-dimension bounds in metric measure spaces},
	booktitle={Proceedings of the International Congress of Mathematicians 2018. Vol. I. Plenary Lectures},
	pages={301--340},
	year={2019},
	publisher={World Scientific},
	doi={10.1142/9789813272880_0015}
}

@incollection{sturm2023metric,
	author={Sturm, Karl-Theodor},
	title={Metric measure spaces and synthetic {Ricci} bounds: Fundamental concepts and recent developments},
	booktitle={European Congress of Mathematics},
	pages={125--159},
	year={2023},
	publisher={EMS Press},
	doi={10.4171/8ECM/35}
}

@article{ambrosio2019nonlinear,
	author={Ambrosio, Luigi and Mondino, Andrea and Savar{\'e}, Giuseppe},
	title={Nonlinear diffusion equations and curvature conditions in metric measure spaces},
	journal={Memoirs of the American Mathematical Society},
	volume={262},
	number={1270},
	year={2019},
	publisher={American Mathematical Society},
	doi={10.1090/memo/1270}
}

@article{hillman1997asphericity,
	author={Hillman, Jonathan A.},
	title={On {$L^2$}-homology and asphericity},
	journal={Israel Journal of Mathematics},
	volume={99},
	pages={271--283},
	year={1997},
	doi={10.1007/BF02760686}
}

@book{tao2014hilbert,
	author={Tao, Terence},
	title={Hilbert's Fifth Problem and Related Topics},
	series={Graduate Studies in Mathematics},
	volume={153},
	publisher={American Mathematical Society},
	year={2014},
	doi={10.1090/gsm/153}
}

\end{document}